\documentclass{amsart}

\usepackage[scr=boondox]{mathalfa}
\usepackage{amsmath}
\usepackage{esint}
\usepackage{amssymb}
\usepackage{cite}
\usepackage{graphicx, epsfig}
\usepackage{hyperref}
\usepackage{soul}
\usepackage{xcolor}
\usepackage{subcaption}
\usepackage[margin=3cm]{geometry}

\newcommand{\Pu}{\mathcal M^+_{\theta,\Theta}}
\newcommand{\Pm}{\mathcal M^-_{\theta,\Theta}}

\newtheorem{theorem}{Theorem}[section]
\theoremstyle{plain}

\newtheorem{corollary}[theorem]{Corollary}

\newtheorem{definition}[theorem]{Definition}

\newtheorem{lemma}[theorem]{Lemma}

\newtheorem{remark}[theorem]{Remark}

\numberwithin{equation}{section}

\usepackage{hyperref}
\hypersetup{
    colorlinks   = true,
    urlcolor     = blue,
    citecolor    = red,
    bookmarksopen=true
}

\title[Positive solutions of singular Pucci equations]
{A priori bounds and multiplicity for singular concave convex problems involving fully nonlinear elliptic operators with superlinear gradient term}
\author{Amit Kumar Acharya}
\address[Amit Kumar Acharya]{SRM University Amaravati, Andhra Pradesh-522240, India}
\email{amitacharya.h@gmail.com, amitkumar\_acharya@srmap.edu.in}
\author{Ram Baran Verma}
\address[Ram Baran Verma]{SRM University Amaravati, Andhra Pradesh-522240, India}
\email{rambv88@gmail.com, rambaran.v@srmap.edu.in}
\date{}
\begin{document}

\begin{abstract}
This article deals with non-existence, existence and multiplicity of positive solution to
\begin{equation*}
\left\{
\begin{aligned}
-F(D^2u,Du,u,x)+b(x)|Du|^s&= \theta u^{-q}+u^r && \text{in } \Omega,\\
u &>0 && \text{in } \Omega,\\
u &=0 && \text{on } \partial\Omega,
\end{aligned}
\right.
\end{equation*}
where $0<q<1<r$, $\theta>0$,  $1<r<r_{*}$, $\Omega\subset\mathbb{R}^N$ 
is a bounded $C^2$ domain with $N\geq 2.$ Our approach is based on the uniform a prior estimate and Leary Schauder degree theory. Similar problem in the setting of Laplace operator, that is, $-F(x,u,Du,D^2u)+b(x)|Du|^s=-\Delta u$ has been considered by Haitao \cite{Haitao2003}. But Haitao approach is based on the sub and supersolution and variational methods. However, our operator is of non-variational form and contains singular nonlinearity. We have followed the Gidas-Nirengerg \cite{GS} blow-up approach combined with weak Harnack inequality (to deal with singular term) to get the limiting equation. We have proved the existence of $\theta^{*}$ such that for $0<\theta<\theta^{*}$ the above problem has at least two solution. For $\theta=\theta^{*}$ it has one positive solution while for $\theta>\theta^{*}$ has no solution.\\
A blow-up framework for singular fully nonlinear elliptic equations with superlinear gradient absorption, including the critical scaling regime, in which the singular term is controlled through truncation and weak Harnack inequalities.
\end{abstract}
\maketitle
\section{Introduction and main results}
In this article, we investigate the existence, non-existence and multiplicity of 
positive solutions to the following problem:
\begin{equation}\label{eq:sp-problem}
(P_\theta)
\left\{
\begin{aligned}
-F(D^2u,Du,u,x)+b(x)|Du|^s
    &= \theta u^{-q}+u^r && \text{in } \Omega,\\
u &>0 && \text{in } \Omega,\\
u &=0 && \text{on } \partial\Omega,
\end{aligned}
\right.
\end{equation}
where $0<q<1<r$, $\theta>0$, 
$1<s\leq \frac{2r}{1+r}$, $\Omega\subset\mathbb{R}^N$ 
is a bounded $C^2$ domain with $N\geq 2$. Our approach to 
establishing the existence of two positive solutions to 
$(P_\theta)$ relies on a priori estimates obtained through 
a blow-up argument, combined with topological degree theory. Although, our results of getting the a prior estimate relies on the rescaling and blow up argument, but it is new when it comes to the equation which has singular nonlinear term. We have dealt with singular term through truncation and weak Harnack inequality.  Our uniform a prior estimate result is new even for the operator  $-a_{ij}D_{ij}u.$ For the results concerning the nonexistence, existence and multiplicity of positive solutions of $(P_{\theta}),$ we refer to Theorem \ref{thm:sp-main-threshold}.\\ 
To place our results in the context of the existing literature, we recall several foundational developments in this direction. In the setting of semilinear elliptic equations without gradient dependence, that is, $F(D^2u,Du,u,x)=\Delta u$ and $b\equiv 0$ and the singular term $u^{-q}$ replaced by a concave nonlinearity $u^{q},$ the problem $(P_{\theta})$ reduces to the classical concave--convex problem first investigated by Ambrosetti el.\cite{Ambrosetti1994}. Under suitable growth assumptions on the convex term, they established the existence of a threshold parameter $\theta^{*}>0$ such that the problem admits at least two positive solutions for $\theta\in(0,\theta^*)$, at least one positive solution for $\theta=\theta^*,$ and no positive solutions for $\theta>\theta^*.$ Their proof combines the method of sub- and supersolutions with variational techniques, see also~\cite{GarciaAzoreroManfrediPeralAlonso2000}). Subsequently, in the context of quasilinear elliptic problem like $p$-Laplacian has been considered by de Figueiredo, Gossez and Ubilla~\cite{de2006multiplicity,de2009local} and established the similar similar results, see also\cite{COLORADO2003468}. For quasilinear equations, Ambrosetti, Garc\'ia Azorero and Peral~\cite{AmbrosettiGarciaAzoreroPeral1996} used a priori bounds and topological degree to study multiplicity for the $p$-Laplacian. For quasilinear elliptic equation with convex and concave non-linearity \cite{doi:10.1142/S0219199716500504}.  A complementary variational approach rests on the relation between Sobolev and H\"older local minimizers \cite{GarciaAzoreroManfrediPeralAlonso2000}. Carvalho, da Silva and Goulart~\cite{doi:10.1142/S0219199716500504} treated a nonhomogeneous $\Phi$-Laplacian with an indefinite reaction by the Nehari manifold method. Related questions arise for critical fractional equations~\cite{barrios2015critical} and
for equations with sign-changing weights in $\mathbb R^N$ \cite{wu2010multiple}. For general $F$, the equation need not admit a variational
formulation. Charro, Colorado and Peral~\cite{CCP} developed a degree-theoretic approach to multiplicity for uniformly elliptic fully nonlinear equations with a concave--convex right-hand side.\\
Replacing $u^{q}$ by $u^{-q}$ changes the behaviour at zero in two respects. The reaction becomes unbounded, and its derivative changes sign on $(0,\infty)$. For the Laplacian with $b\equiv0$, Yang~\cite{Haitao2003} studied precisely the reaction $\theta u^{-q}+u^r$ and obtained existence and multiplicity results
by combining sub-and supersolutions with variational methods.
Giacomoni, Schindler and Tak\'a\v{c}~\cite{GiacomoniSchindlerTakac2007}
treated the corresponding singular $p$-Laplacian problem, including
the critical Sobolev exponent. Further results on singular Dirichlet problems and multiplicity can be found in \cite{HiranoSacconShioji2008,PapageorgiouRadulescuRepovs2019}. The boundary condition also affects the admissible reaction. For the Laplacian with homogeneous Neumann data, integration over $\Omega$ precludes a strictly positive source. Ramos Quoirin and Umezu~\cite{RamosQuoirinUmezu2016} studied a
Neumann problem with indefinite concave and convex terms. Papageorgiou, R\u{a}dulescu and Repov\v{s}~\cite{PRRNeumann2022} obtained a bifurcation result for an anisotropic Neumann problem with a singular term and a parametric superlinear perturbation. For mixed Dirichlet--Neumann conditions, Colorado and
Peral~\cite{COLORADO2003468} established a priori estimates and multiplicity results for the semilinear concave--convex problem. Mukherjee et. al.\cite{MukherjeePucciSharma2024} studied the singular reaction $\theta u^{-q}+u^r$ at the critical Sobolev exponent for a fractional Laplacian with mixed data. In the context of fully nonlinear elliptic equation without superlinear term $u^{p}$ has been considered by Felmer et. al~\cite{FQS}
studied solvability and regularity of fully nonlinear Dirichlet
problems. Tyagi et. al~\cite{TyagiVerma2019} considered singular
Pucci equations with superlinear gradient dependence, and Mallick et. al~\cite{MallickVerma2025} studied boundary regularity for
singular fully nonlinear equations with natural growth in the gradient. In these articles author studied the existence and regularity of one positive solution. In the degenerate elliptic setting, Birindelli and
Galise~\cite{BirindelliGalise2019} established sharp
existence and uniqueness results for positive viscosity
solutions of fully nonlinear Dirichlet problems with
a singular zero-order term in uniformly convex domains. We have used the ideas of \cite{MallickVerma2025} to prove the global regularity after proving the uniform bound on the solution.\\
A central ingredient in the study of existence and
multiplicity of positive solutions to superlinear
elliptic equations is the derivation of uniform a priori
estimates. Among the classical approaches to this
problem, the blow-up method introduced by Gidas and
Spruck~\cite{GS} has proved particularly effective.
The underlying idea is to reduce the derivation of
a priori bounds, through a suitable rescaling and
compactness argument, to the nonexistence of nontrivial
solutions of limiting equations in the whole space
or in a half-space. An alternative approach to a priori
estimates and existence was developed by de Figueiredo,
Lions and Nussbaum~\cite{dFLN}. The connection between
Liouville-type theorems and universal estimates was
further developed by Pol\'a\v{c}ik, Quittner and
Souplet~\cite{PQS} through a rescaling argument based
on a doubling lemma. More recently, Sirakov~\cite{Sirakov2020}
introduced a different approach to a priori bounds
for superlinear elliptic equations based on global weak
Harnack inequalities and a quantitative Hopf lemma.

In the fully nonlinear setting, Quaas and Sirakov~\cite{QS}
employed the blow-up method in conjunction with
Liouville-type theorems to establish existence results
for nonproper elliptic equations involving the Pucci
extremal operator. Subsequently, Charro, Colorado and
Peral~\cite{CCP} combined a priori estimates obtained
by blow-up arguments with topological degree theory
to establish multiplicity results for uniformly elliptic
fully nonlinear equations with concave--convex
nonlinearities. In the presence of quadratic growth
in the gradient, Nornberg and Sirakov~\cite{NornbergSirakov2019}
developed an approach based on quantitative maximum
principles, weak Harnack inequalities and suitable
exponential transformations to derive a priori bounds
and multiplicity results. In the present work, we follow the blow-up approach.
However, the simultaneous presence of a singular
reaction and superlinear gradient absorption introduces
additional difficulties at several stages of the
argument. Indeed, the reaction $f_\theta(t)=\theta t^{-q}+t^r$ for $t>0,$ is singular at the origin and fails to be monotone on $(0,\infty)$. While the latter property complicates the construction of a suitable fixed-point framework,
the former presents a fundamental difficulty in the compactness analysis of the rescaled solutions. In particular, a uniform upper bound for the normalized
solutions does not provide uniform control of the singular reaction, even on compact subsets of the limiting domain. Furthermore, at the critical gradient
exponent $s=2r/(r+1)$, the gradient absorption term persists in the limiting equation, necessitating Liouville-type results that incorporate the gradient
dependence.\\
Authors are not aware of any results where existence of multiple positive solutions of $(P_{\theta})$ has been established by first proving the uniform bound on the positive solutions via rescaling and blow up argument \cite{GidasSpruck1981}, even for the equation with $-a_{ij}D_{ij}u$ in this context.
\subsection{Main results}
We first establish a uniform a priori estimate for
positive solutions of the auxiliary problem
\eqref{eq:auxiliary-problem}. This estimate plays a
crucial role in the subsequent analysis of existence,
nonexistence and multiplicity of positive solutions
of \eqref{eq:sp-problem}.

\begin{theorem}\label{thm:uniform-apriori}
Let $\Omega\subset\mathbb R^N$, $N\geq2$, be a bounded
domain with $C^2$ boundary. Suppose that $F$ satisfies
\textnormal{(F0)--(F4)}, that the standing viscosity
stability and interior regularity hypotheses hold,
and that $b\in C(\overline\Omega)$ is positive.
Assume that $0<q<1,$ $1<r<r_*$ and $1<s\leq\frac{2r}{r+1}$ where $r_*$ is defined by \eqref{eq:frozen-critical-exponent}. In the critical case $s=2r/(r+1)$, assume in addition that $b(x)<b^*_{G_x}(r)$
for every $x\in\overline\Omega,$ where $b^*_{G_x}(r)$ is defined by
\eqref{eq:critical-gradient-threshold} with $G=G_x.$ Then there exists a constant $C>0$, independent of
$\theta$, $\tau$ and $u$, such that every positive
continuous viscosity solution $u$ of
\eqref{eq:auxiliary-problem}, with $\theta>0$ and
$\tau\geq0$, satisfies
\begin{equation}\label{eq:main-uniform-apriori}
\|u\|_{L^\infty(\Omega)}+\theta+\tau\leq C.
\end{equation}
\end{theorem}
As a consequence of the preceding a priori estimate, together with suitable boundary estimates, global regularity results and a Leray--Schauder degree argument, we obtain the following existence,
nonexistence and multiplicity result. 
\begin{theorem}\label{thm:sp-main-threshold}
Let the assumptions of Theorem~\ref{thm:uniform-apriori} hold.
Then there exists an extremal parameter $\theta^*\in(0,\infty)$ such that the following
assertions hold:
\begin{enumerate}
\item If $\theta>\theta^*$, problem
\eqref{eq:sp-problem} admits no positive
solution.
\item If $\theta=\theta^*$, problem
\eqref{eq:sp-problem} admits at least one positive
 solution.
\item If $0<\theta<\theta^*$, problem
\eqref{eq:sp-problem} admits at least two distinct
positive  solutions.
\end{enumerate}
Here, the extremal parameter $\theta^*$ is given by
\eqref{theta2}.
\end{theorem}
This article consists of six sections which are organized as follows. Section 2, consists of basic definitions and results needed in our article. In section, we have established some Liouville type theorem in general set which will be used in establishing uniform bound on the set of positive solutions of $(P_{\theta}).$ Section 4 deals with the uniform bound on set of positive solution of $(P_{\theta}).$ It has been achieved by using rescaling and blow up technique. Section deals with boundary behaviour and global $C^{1,\alpha}$ estimate for the positive solutions of our problem. Section 6, deals with the existence of multiple positive solution.\\
\section{Preliminaries}\label{sec:sp-preliminaries}
In this section we have collected basic definitions and results which has been used in throughout the article. Let us start with the definition of Pucci's operator. For given $0<\lambda\le\Lambda$ the Pucci extremal operators are defined by
\begin{equation}\label{pucci}
\mathcal{M}^+_{\lambda,\Lambda}(X)
= \Lambda \sum_{e_i>0} e_i + \lambda \sum_{e_i<0} e_i,
\qquad
\mathcal{M}^-_{\lambda,\Lambda}(X)
= \lambda \sum_{e_i>0} e_i + \Lambda \sum_{e_i<0} e_i,
\end{equation}
where $e_1,\dots,e_n$ denotes the eigenvalues of a symmetric matrix $X\in S_{N}.(N).$ In order to prove the result of this article we need to impose the following structure conditions on $F$
\begin{enumerate}
\item[(F0)] $F$ is positively 1-homogeneous : $F(tS, x) = tF(S, x)$ for $t \geq 0$.
\item[(F1)] There exist $0 < \lambda\leq\Lambda$, $\gamma \geq 0$ such that for all $S, T$
\begin{align*}
\mathcal{M}_{\lambda,\Lambda}^-(M-N)-\gamma|p-q|-\gamma(u-v)^{+}\leq F(S,x)-F(T,x)\leq\mathcal{M}_{\lambda,\Lambda}^+(M-N)+\gamma|p-q|+\gamma(u-v)^{-}.
\end{align*}
\item[(F2)] $-F(T-S,x)\leq F(S,x)-F(T,x)\leq F(S-T,x)$ for all $S, T$.
\item[(F3)] The function $F(M,0,0,x)$ is continuous in $S_N \times \overline{\Omega}$.
\item[(F4)] $F(Q^{T}MQ,0,0,x)=F(M,0,0,x)$ for all  orthogonal transformation $Q$ and $M\in S_{N}.$
\end{enumerate}
\begin{equation}\label{ref}
\left\{
\begin{aligned}
-F(D^2u,Du,u,x)+b(x)|Du|^s
    &=g(x,u) && \text{in } \Omega,\\
u &=0 && \text{on } \partial\Omega,
\end{aligned}
\right.
\end{equation}
\begin{definition}[see \cite{CIL}]\label{viscosity}
A function $u\in C(\bar{\Omega})$ is called the viscosity subsolution (resp., supersolution) of \eqref{ref} if for any $\phi\in C^{2}(\Omega)$ such that $u-\phi$ has a maximum (resp., minimum) at some point $x_{0}\in \Omega$ then we have
\begin{equation*}
-F(D^{2}\phi(x_{0}),D\phi(x_{0}),u(x_{0}),x_{0})+b(x_{0})|D\phi(x_{0})|^{s}\leq g(x_{0},u(x_{0}))~~(\text{resp.,}~~\geq g(x_{0},u(x_{0}))).
\end{equation*}
$u$ is a solution if it is both subsolution and supersolution at the same time and $u=0$ on $\partial\Omega.$
\end{definition}
We recall the following interior weak Harnack inequality for nonnegative viscosity supersolutions, which will be used in the moving-plane argument, the blow-up analysis and the boundary regularity estimates. The following
formulation follows by scaling from \cite[Proposition 1.8]{N}, see also \cite[Proposition~4.4]{BuscaSirakov2004}.
\begin{theorem}\label{weakh}
Let $B,c\geq0$, $R>0$ and
$f\in C(B_{2R}(x_0))\cap L^N(B_{2R}(x_0))$.
Suppose that $u$ is a nonnegative continuous viscosity
supersolution of
\[
\mathcal M^-_{\lambda,\Lambda}(D^2u)
-B|Du|-cu\leq f
\quad\text{in }B_{2R}(x_0).
\]
Then there exist constants $p_0>0$ and $C>0$,
depending only on $N,\lambda,\Lambda,BR$ and $cR^2$,
such that
\begin{equation}\label{enarm}
\left(\fint_{B_R(x_0)}u^{p_0}\,dx\right)^{1/p_0}
\leq C\left(
\inf_{B_R(x_0)}u+
R\|f\|_{L^N(B_{2R}(x_0))}
\right).
\end{equation}
In particular, for $0<R\leq R_0$, the constants
$p_0$ and $C$ can be chosen independently of $R$.
\end{theorem}
We also recall the local maximum principle for
viscosity subsolutions, which follows from the
scalar case of
\cite[Proposition~3.1]{BuscaSirakov2004}
after scaling.
\begin{theorem}\label{thm:local-maximum-principle}
Let $B,c\geq0$, $R>0$ and
$f\in C(B_{2R}(x_0))\cap L^N(B_{2R}(x_0))$.
Suppose that $u$ is a nonnegative continuous
viscosity subsolution of
\[
\mathcal M^+_{\lambda,\Lambda}(D^2u)
+B|Du|+cu\geq-f
\quad\text{in }B_{2R}(x_0).
\]
Then, for every $p>0$, there exists a constant
$C>0$, depending only on
$N,\lambda,\Lambda,p,BR$ and $cR^2$, such that
\begin{equation}\label{eq:local-maximum-principle}
\sup_{B_{R/2}(x_0)}u
\leq C\left[
\left(\fint_{B_R(x_0)}u^p\,dx\right)^{1/p}
+R\|f^+\|_{L^N(B_R(x_0))}
\right].
\end{equation}
In particular, for $0<R\leq R_0$, the constant$C$ can be chosen independently of $R$. 
\end{theorem}
It is important to note that by combining the above two results we can get the Harnack inequality. It is easy to get it for equation which has linear growth in gradient. In the presence of superlinear gradient growth, a direct application
of these estimates is no longer possible. However, by means of a suitable exponential transformation, we derive a Harnack-type inequality for bounded
nonnegative solutions of \eqref{eq:local-problem} in Lemma~\ref{lem:local-estimate}. This result has been used in the proof of monotonicity of solution in the half space, see next section. It is crucial for establishing the a prior estimate for our problem $(P_{\theta,\tau})$ in Section \ref{uniformb}.\\
Another important ingredient in the proof of the
half-space monotonicity result is the maximum principle
in narrow domains. Although the maximum principle in
bounded domains of sufficiently small measure follows
from the Alexandrov--Bakelman--Pucci estimate
(see, for instance,
\cite[Proposition~2.3]{DaLioSirakov2007}),
the strips arising in the moving-plane argument
may have infinite measure, irrespective of their width.
Quaas and Sirakov~\cite[Lemma~2.1 and Theorem~2.2]{QS}
addressed this difficulty by combining a linear
representation of the Pucci extremal operator with
the maximum principle in narrow domains for linear
uniformly elliptic operators. Their approach requires
local $W^{2,N}$ regularity. For our purposes, we
provide a direct viscosity proof of the following
maximum principle in possibly unbounded narrow
domains, which dispenses with this regularity
requirement. For completeness, we recall the following version of the narrow-domain maximum principle.
\begin{lemma}
\label{lem:narrow-domain}
Let $B_0,C_0\geq0$. There exists a positive constant
$d_0=d_0(\lambda,\Lambda,N,B_0,C_0)$ such that the following assertion holds. Let $\mathcal{D}$ be a possibly unbounded open set
contained in a strip of width $d\leq d_0$, and let
$w\in C(\overline{\mathcal{D}})\cap L^\infty(\mathcal{D})$
satisfy~ $\mathcal{M}^-(D^2w)-B_0|Dw|+c(x)w\leq0$
in $\mathcal{D}$ in the viscosity sense, where
$0\leq c(x)\leq C_0$. If $w\geq0$ on $\partial\mathcal{D}$, then $w\geq0$ in $\mathcal{D}.$
\end{lemma}
\begin{proof}
Without loss of generality, assume that $\mathcal{D}\subset
\mathbb{R}^{N-1}\times(0,d).$ Let $x_{0}=(x_{0}^{\prime},x_{0N})\in D$ such that $w(x_{0})<0.$ Let us set $v=-w,$ then it is easy to see that $v\leq 0$ on $\partial \mathcal{D}$ and 
\begin{equation}\label{v_eq}
 \mathcal{M}^+(D^2v)+B_0|Dv|+c(x)v\geq0\quad\text{in }\mathcal{D}.    
\end{equation}
 Moreover, $v(x_{0})>0.$ Consider $\psi(x)=1+\frac{x_N(d-x_N)}{d^2}$ and observe 
\begin{equation*}
\left\{
\begin{aligned}
&1\leq\psi\leq\frac54,~~~~~|D\psi|\leq\frac1d,\\
&\mathcal{M}^+(D^2\psi)
+B_0|D\psi|+c(x)\psi
\leq
-\frac{2\lambda}{d^2}
+\frac{B_0}{d}+\frac54C_0\leq-1,
\end{aligned}
\right.
\end{equation*}
provided $d_{0}$ is sufficiently small.
Since $v$ is bounded and $\psi\geq1$, we have $m:=\sup_{\mathcal{D}}\frac{v}{\psi}\in(0,\infty).$ As the domain is unbounded so the maximum can not be achieved at some point. We introduce the penalized quantity \[m_\varepsilon:=
\sup_{x\in\overline{\mathcal{D}}}
\left(
\frac{v(x)}{\psi(x)}
-\varepsilon|x'|^2
\right),\] where $x=(x',x_N).$ It is easy to observe that for sufficiently small $\epsilon,$~~$m_{\epsilon}>0$ in view of $v(x_{0})>0$ $m_{\epsilon}$ is achieved at some point $x_{\epsilon}\in D.$ Moreover, we also have $m_{\epsilon}\to m$ as $\epsilon\to0.$ If we set $k_{\epsilon}=m_{\epsilon}+\epsilon|x^{\prime}_{\epsilon}|^{2},$ then we have $m_{\epsilon}\leq k_{\epsilon}\leq m$ and $k_{\epsilon}\to m.$ By setting $\phi_\varepsilon(x)=
\psi(x)\left(m_\varepsilon+\varepsilon|x'|^2\right)$ we observe that function touches $v$ from above at $x_{\epsilon}.$ Thus we have 
\begin{equation*}
\left\{
\begin{aligned}
0
&\leq
\mathcal{M}^+(D^2\phi_\varepsilon)
+B_0|D\phi_\varepsilon|
+c(x_\varepsilon)v(x_\varepsilon)\\
&\leq
k_\varepsilon
\left(
\mathcal{M}^+(D^2\psi)
+B_0|D\psi|
+c(x_\varepsilon)\psi
\right)+o(1)\\
&\leq-k_\varepsilon+o(1),
\end{aligned}
\right.
\end{equation*}
where we have used that $v$ satisfies \eqref{v_eq} and 
\[D\phi_\varepsilon=k_\varepsilon D\psi+o(1),\qquad
D^2\phi_\varepsilon=k_\varepsilon D^2\psi+o(1)\]
at $x_{\epsilon}\in D.$ Finally sending $\epsilon\to0$ we get $0\leq -m<0$ which is a contradiction.
\end{proof}
\section{Liouville-type theorems}\label{sec:liouville}
In this section, we establish several qualitative and
nonexistence results for fully nonlinear elliptic equations
with superlinear gradient absorption in unbounded domains.
These results play a crucial role in excluding the limiting
profiles arising in the blow-up analysis of problem
\eqref{eq:sp-problem}. In the process of limiting process, in the case where the blow up sequences lie on the boundary. We excludes this case by establishing a Liouville type theorem in half space. For this section consider $G_{x_{0}}(M)=F(M,0,0,x_{0}).$ In view of $(F0)-F(3)$ we find that 
$G_{x_{0}}$ satisfies the following conditions. 
\begin{enumerate}
\item[\textnormal{(G0)}] $G_{x_{0}}(aX)=aG_{x_{0}}(X)$ for every $a\geq0$ and $X\in\mathcal S^N$.
\item[\textnormal{(G1)}] For every $X,Y\in\mathcal S^N$,
\[
 \mathcal M^-_{\lambda,\Lambda}(X-Y)
 \leq G_{x_{0}}(X)-G_{x_{0}}(Y)
 \leq\mathcal M^+_{\lambda,\Lambda}(X-Y).
\]

\item[\textnormal{(G2)}] $G_{x_{0}}$ is convex.
\item[\textnormal{(G3)}] For every orthogonal matrix $Q$ and 
$X\in\mathcal S^N$, $G(Q^TXQ)=G(X).$
\end{enumerate}
\subsection{Monotonicity in the half-space}\label{subsec:half-space}
We begin by establishing a monotonicity result for bounded
nonnegative solutions of fully nonlinear elliptic equations
with superlinear gradient absorption in a half-space.
As a consequence, we obtain a nonexistence result for
bounded positive solutions attaining their maximum at an
interior point. This result will be used subsequently to
exclude the half-space limit in the blow-up analysis of
problem \eqref{eq:sp-problem}. In the case of Laplace operator without gradient term has been studied in \cite{Dancer1992} later a simplified proof of this result appears in \cite{Berestycki1997}. In the context where $G$ is Pucci's operator and $b_{0}=0$ this problem has been studied in \cite{QuaasSirakov2006,rathore2026weighted}
\[\mathbb{R}^N_+=\{x=(x',x_N)\in\mathbb{R}^N:x_N>0\}.\]
We consider the problem
\begin{equation}\label{eq:half-space-problem}
 \left\{
\begin{aligned}
-G(D^2U)+b_0|DU|^s&=U^r~~~\text{in}~~~\mathbb{R}^N_+,\\
U&\geq0~~~\text{in}~~~\mathbb{R}^N_+,\\
U&= 0~~\text{on} ~~\partial\mathbb{R}^N_+,
\end{aligned}
\right.
\end{equation}
where $b_0\geq0$, $1<s\leq2$ and $r>1$. Our main result in this subsection is the following.
\begin{theorem}\label{thm:half-space-monotonicity}
Suppose that $G$ satisfies {\rm(G0)}--{\rm(G3)}.
Let $b_0\geq0$, $1<s\leq2$ and $r>1$.
If $U\in C(\overline{\mathbb{R}^N_+})\cap L^\infty(\mathbb{R}^N_+)$ is a nontrivial viscosity solution of \eqref{eq:half-space-problem}, then
\[U>0\quad\text{and}\quad\frac{\partial U}{\partial x_N}>0
\quad\text{in }\mathbb{R}^N_+.\]
\end{theorem}

Before proceeding to the proof of
Theorem \ref{thm:half-space-monotonicity}, we establish
some auxiliary results. In particular, by combining
an exponential transformation with the weak Harnack
inequality and the local maximum estimate, we derive
a local estimate that will play an essential role
in the normalization argument used in the moving-plane
method.
\begin{lemma}\label{lem:local-estimate}
Let $G$ satisfy {\rm(G0)}--{\rm(G1)}, $b_0\geq0$,
$1<s\leq2$ and $r>1$. Suppose that $U$ is a
nonnegative viscosity solution of
\begin{equation}\label{eq:local-problem}
-G(D^2U)+b_0|DU|^s=U^r
\quad\text{in }B_{2R}(x_0).
\end{equation}
Assume that $0\leq U\leq M$ in $B_{2R}(x_0).$ Then there exists a positive constant
$C=C(N,\lambda,\Lambda,b_0,s,r,M,R)$ such that
\begin{equation}\label{eq:local-estimate}
\sup_{B_{R/2}(x_0)}U
\leq C\inf_{B_R(x_0)}U.
\end{equation}
\end{lemma}
\begin{proof}
By {\rm(G0)} and {\rm(G1)} and using $|DU|^{s}\leq (2-s)|DU|+(s-1)|DU|^{2}$ we find that
\begin{equation}\label{eq:quadratic-growth}
\mathcal{M}^-(D^2U)-B|DU|^2-\beta|DU|\leq0~~\text{in}~~B_{2R}(x_{0}),
\end{equation}
where $B=b_0(s-1)$ and $\beta=b_0(2-s).$ Then the function 
\[
Z=\frac{1-e^{-mU}}{m}.
\]
satisfies 
\begin{align*}
\mathcal{M}^-(D^2Z)-\beta|DZ|
&\leq e^{-mU}
\left[
\mathcal{M}^-(D^2U)
-m\lambda|DU|^2-\beta|DU|
\right]\\
&\leq e^{-mU}
\left[
\mathcal{M}^-(D^2U)
-B|DU|^2-\beta|DU|
\right]\leq0.
\end{align*}
As $Z\geq0$ so by weak Harnack inequality and noting that $e^{-mM}U\leq Z\leq U.$ we find 
\begin{equation}\label{eq:weak-harnack-estimate}
\left(
\fint_{B_R(x_0)}U^{p_0}\,dx
\right)^{1/p_0}
\leq C_1e^{mM}\inf_{B_R(x_0)}U.
\end{equation}
By using the boundedness of $U$ and $(G1)$ we get $\mathcal{M}^+(D^2U)+M^{r-1}U\geq0.$ Consequently by local maximum principle we get 
\begin{equation}\label{eq:local-maximum-estimate}
\sup_{B_{R/2}(x_0)}U
\leq C_2
\left(
\fint_{B_R(x_0)}U^{p_0}\,dx
\right)^{1/p_0}.
\end{equation}
Combining \eqref{eq:weak-harnack-estimate} and
\eqref{eq:local-maximum-estimate}, we get \eqref{eq:local-estimate}.
\end{proof}
\begin{remark}
Although a general Harnack inequality is not available
for equations with superlinear growth in the gradient,
the particular structure of \eqref{eq:local-problem}
allows us to derive \eqref{eq:local-estimate} by combining
an exponential transformation, the weak Harnack inequality
and the local maximum estimate. In particular, the constant in \eqref{eq:local-estimate}
depends on the uniform bound of the original solution.
This observation will be crucial in the normalization
argument in the proof of
Theorem \ref{thm:half-space-monotonicity}.
\end{remark}
Following result is a consequence of the results in \cite{nornberg2019c1alpha}.
\begin{lemma}\label{lem:gradient-estimate}
Suppose that $G$ satisfies {\rm(G0)}--{\rm(G3)},
$b_0\geq0$, $1<s\leq2$ and $r>1$.
Let $U\in C(\overline{\mathbb{R}^N_+})$
be a bounded nonnegative $L^p$-viscosity
solution of \eqref{eq:half-space-problem},
for some fixed $p>N.$ Then there exist $\alpha\in(0,1)$ and a positive constant $C$, depending only on
$N,\lambda,\Lambda,P,b_0,s,r$ and
$\|U\|_{L^\infty(\mathbb{R}^N_+)}$, such that
$\|U\|_{C^{1,\alpha}(\overline{\mathbb{R}^N_+})}\leq C.$
In particular, $\|DU\|_{L^\infty(\mathbb{R}^N_+)}\leq C.$
\end{lemma}
\begin{proof}
Set $M:=\|U\|_{L^\infty(\mathbb{R}^N_+)}.$ We start by observing that $F(x,r,p,X)=G(X)-b_{0}|p|^{s}$ structure conditions $(SC)_{\mu}$ \cite{nornberg2019c1alpha} with $b(x)\equiv b_0s(2-s),\mu=b_0s(s-1)$ and $d(x)\equiv0.$ Moreover, $F(x,0,0,0)\equiv0$ and $H_{\theta}$ in \cite{nornberg2019c1alpha} satisfied as it is independent of $x.$ Now applying the result of \cite{nornberg2019c1alpha}, for any $x_0\in\mathbb{R}^N_+$ such that $x_{0,N}\geq 1$ we get 
\begin{equation}
\label{eq:half-space-interior-C1alpha}
\|U\|_{C^{1,\alpha_i}(B_{1/2}(x_0))}.
\leq C_1.
\end{equation}
 In particular, since $x_{0}$ is an arbitrary point with $x_{0,N}\geq 1$ we have, 
 \begin{equation}
\label{eq:half-space-interior-gradient}
\sup_{\{x_N\geq1\}}|DU(x)|\leq C_1.
\end{equation}
For any $y\in\partial\mathbb{R}^N_+,$ we can apply the results of \cite[Section 3.2]{nornberg2019c1alpha}, to $W_{y}(x)=U(y+4x)$ we find
\begin{equation}\label{eq:half-space-boundary-C1alpha}
\|U\|_{C^{1,\alpha_b}
(\overline{B_2^+(y)})}\leq C_2.
\end{equation} 
Note that $W_{y}$ satisfies the scaled equation but it will satisfies the modified $(SC)_{\mu}$ in \cite{nornberg2019c1alpha}. Observe that $C_{2}$ does not depend on $y,$ consequently for any $x\in\mathbb{R}^N_+$ with $0<x_{N}<1,$ we have $|DU(x)|\leq C_2.$ Thus, combining both the cases, we find $\|DU\|_{L^{\infty}(\mathbb{R}^N_+)}\leq C.$ By using this bound we can easly find that $\|DU\|_{C^{\alpha}(\mathbb{R}^N_+)}\leq C$ for some $\alpha$ and $C.$
\end{proof}
\begin{proof}[Proof of Theorem~\ref{thm:half-space-monotonicity}]

Set $M=\|U\|_{L^\infty(\mathbb{R}^N_+)}.$ By Lemma \ref{lem:gradient-estimate}, there exists
a positive constant $K$ such that
\begin{equation}\label{eq:uniform-gradient-bound}
\|DU\|_{L^\infty(\mathbb{R}^N_+)}\leq K.
\end{equation}
Moreover, by Lemma \ref{lem:local-estimate} and non-triviality of $U$ implies that $U>0$ in $\mathbb{R}^N_+.$
We divide the proof into several steps. For a each $h>0,$ we define 
\begin{equation*}
\left\{
\begin{aligned}
&T_h=\{x\in\mathbb{R}^N_+:x_N=h\}\\
&\Sigma_h=\{x\in\mathbb{R}^N_+:0<x_N<h\}.
\end{aligned}
\right.
\end{equation*}
For $x=(x^{\prime},x_{N})\in\Sigma_{h}$ we set
\begin{equation*}
\left\{
\begin{aligned}
&x^{h}=(x^{\prime},2h-x_{N})=Qx+2he_{N},\\
&U_{h}(x)=U(x^{h}),\\
&W_{h}(x)=U_{h}(x)-U(x),
\end{aligned}
\right.
\end{equation*}
where $Q=\text{diag}(1,1,...-1).$ In view of ration invariance of $G$ we find that 
\[-G(D^2U_h)+b_0|DU_h|^s=U_h^r\quad\text{in }\Sigma_h.\]
In view of Lemma \ref{lem:difference-viscosity}, we find that 
\begin{equation}\label{eq:reflection-inequality}
\left\{
\begin{aligned}
\mathcal{M}^-(D^2W_h)
-B_0|DW_h|+c_h(x)W_h&\leq0
\quad\text{in }\Sigma_h,\\
W_{h}&\geq0~~\text{on}~~\partial\Sigma_{h},
\end{aligned}
\right.
\end{equation}
where $B_{0}=b_{0}sK^{s-1}$ and $c_{h}(x)=r\int^{1}_{0}[(1-t)U_{h}(x)+tU(x)]^{r-1}dt$ with $0\leq c_{h}(x)\leq rM^{r-1}=C_{0}$ in $\Sigma_{h}.$ It is important to note that the constants $B_{0}$ and $C_{0}$ are independent of $h,$ therefore by Lemma \ref{lem:narrow-domain}, there exists $h_0>0$ such that $W_h\geq0$ in $\Sigma_h$ for every $h\in(0,h_0].$ We define
\[h^*=\sup\left\{h>0: W_\mu\geq0\text{ in }\Sigma_\mu
\text{ for every }0<\mu\leq h\right\}.\]
Clearly, $h^*>0$. We claim that $h^*=+\infty.$ The proof follows by method of contradiction. Suppose $h^*<\infty,$ then $W_{h}\geq0$ in $\Sigma_{h},$ so in view of $0\leq c_{h}$ we find that 
\begin{equation}\label{eq:reflection-reduced}
\mathcal{M}^-(D^2W_h)
-B_0|DW_h|\leq0\quad\text{in }\Sigma_h,
\end{equation}
Consequently, by the strong maximum principle we have $W_{h}>0$ in $\Sigma_{h}.$ Moreover by H\"{o}pf boundary point lemma we find 
\begin{equation}\label{eq:positive-derivative}
\frac{\partial U}{\partial x_N}(x',h)>0.
\end{equation}
Let $\delta>0$ be sufficiently small such that $0<\delta<\frac{h^*}{2},$ and the maximum principle in Lemma
\ref{lem:narrow-domain} holds in every strip of width at most $2\delta.$\\
\textbf{Claim:} That there exists $\varepsilon_0\in(0,\delta)$ such that
\begin{equation}\label{eq:middle-strip}
W_{h^*+\varepsilon}\geq0
\quad\text{in }
\{x\in\mathbb{R}^N_+:
\delta\leq x_N\leq h^*-\delta\}
\end{equation}
for every $\varepsilon\in(0,\varepsilon_0).$ For the time being we assume that this claim is true and and show that $h^{*}=\infty.$ For every $\varepsilon\in(0,\varepsilon_0)$,
we decompose $\Sigma_{h^*+\varepsilon}$ into
the following three regions:
\begin{equation*}
\left\{
\begin{aligned}
&\Sigma^{(1)}=\{x:0<x_N<\delta\},\\
&\Sigma^{(2)}
=\{x:\delta\leq x_N\leq h^*-\delta\},\\
&\Sigma^{(3)}
=\{x:h^*-\delta<x_N<h^*+\varepsilon\}.
\end{aligned}
\right.
\end{equation*}
By \eqref{eq:middle-strip}, we have $W_{h^*+\varepsilon}\geq0$
in $\Sigma^{(2)}.$ Moreover, $W_{h^*+\varepsilon}\geq0$
on $\partial\Sigma^{(1)}\cup\partial\Sigma^{(3)}.$ Since the widths of $\Sigma^{(1)}$ and
$\Sigma^{(3)}$ are respectively $\delta$ and
$\delta+\varepsilon<2\delta$, Lemma
\ref{lem:narrow-domain} yields
\[W_{h^*+\varepsilon}\geq0\quad\text{in }\Sigma^{(1)}\cup\Sigma^{(3)}.\]
Consequently, $W_{h^*+\varepsilon}\geq0$
in $\Sigma_{h^*+\varepsilon}$ for every $\varepsilon\in(0,\varepsilon_0).$ This contradicts the definition of $h^*.$ Therefore, $h^*=+\infty$. Finally, by \eqref{eq:positive-derivative},
\[\frac{\partial U}{\partial x_N}>0\quad\text{in }\mathbb{R}^N_+.\]
\textbf{Proof of claim:} Suppose that \eqref{eq:middle-strip} is not correct.  Then there exist
sequences $\varepsilon_k\to0^+$ and
$x_k=(x_k',t_k)$ with $\delta\leq t_k\leq h^*-\delta$ such that
\begin{equation}\label{eq:negative-difference}
W_{h^*+\varepsilon_k}(x_k)<0.
\end{equation}
Passing to a subsequence, we may assume that $t_k\longrightarrow t_0\in[\delta,h^*-\delta].$ Define
$U_k(x',x_N)=U(x'+x_k',x_N).$ Observe that $U_k$ satisfies \eqref{eq:half-space-problem} and $0<U_k\leq M$ in $\mathbb{R}^N_+.$ By the uniform local interior and boundary
$C^{1,\alpha}$ estimates, passing to a subsequence,
we obtain $U_k\longrightarrow V$ in $C^1_{\mathrm{loc}}(\overline{\mathbb{R}^N_+}),$ where $V$ is a nonnegative bounded viscosity solution of \eqref{eq:half-space-problem}. Here we have used the stability result for the viscosity solution. Moreover, in view of $W_{h^*}\geq0$ in $\Sigma_{h^*}$ and \eqref{eq:negative-difference} we get
\begin{equation}\label{eq:limit-order}
V(x',2h^*-x_N)\geq V(x',x_N)
\quad\text{in }\Sigma_{h^*}
\end{equation}
and 
\begin{equation}\label{eq:limit-contact}
V(0,2h^*-t_0)\leq V(0,t_0).
\end{equation}
We now consider two cases:\\
\textit{Case 1. $V\not\equiv0$.} By Lemma \ref{lem:local-estimate}, we have $V>0$ in $\mathbb{R}^N_+.$ Consider
\[
Z(x',x_N)=V(x',2h^*-x_N)-V(x',x_N).
\]
In view of \eqref{eq:limit-order} and \eqref{eq:limit-contact}, we have
\begin{equation*}
\left\{
\begin{aligned}
&Z\geq0\quad\text{in }\Sigma_{h^*},
\qquad Z(0,t_0)=0,\\
&\mathcal{M}^-(D^2Z)-B_0|DZ|
+\widetilde c(x)Z\leq0, 
\end{aligned}
\right.
\end{equation*}
where $c$ and $Z$ are nonnegative. Therefore, by strong maximum principle we get $Z\equiv0\quad\text{in }\Sigma_{h^*}.$ Which contradicts the positivity of $V$ as $V(0,2h^{*})=V(0,0)=0.$\\
\textit{Case 2. $V\equiv0$.} In this case, $U_k\longrightarrow0$ locally uniformly in 
$\overline{\mathbb{R}^N_+}.$ Set
\[
a_k=U_k(0,t_k)>0,\qquad
v_k(x)=\frac{U_k(x)}{a_k}.
\]
Clearly, $a_k\longrightarrow0$, $v_k(0,t_k)=1$ and 
$v_k$ satisfies
\begin{equation}\label{eq:normalized-problem}
\begin{cases}
-G(D^2v_k)+b_0a_k^{s-1}|Dv_k|^s
&=a_k^{r-1}v_k^r
~~\text{in }\mathbb{R}^N_+,\\
&v_k=0~~\text{on }\partial\mathbb{R}^N_+,
\end{cases}
\end{equation}
where we have used the positive homogeneity of $G.$ In view of Lemma \ref{lem:local-estimate} and $0\leq U_{k}\leq M$ we find that for each $B_{2R}(x_{0})\subset\mathbb{R}^N_+,$ $U_{k}$ satisfies \eqref{eq:local-estimate}, consequently, $v_{k}$ also satisfies the same inequalities. By $v_k(0,t_k)=1$ and $t_k\to t_0>0,$
a standard chain of overlapping balls contained
in $\mathbb{R}^N_+$ we find
\begin{equation}\label{eq:normalized-interior-bound}
\sup_Kv_k\leq C_K
\end{equation}
for every compact set $K\Subset\mathbb{R}^N_+.$ By using 
\[v_k(x',x_N)\leq v_k(x',2h^*-x_N)\quad\text{in }\Sigma_{h^*}\]
and \eqref{eq:normalized-interior-bound} we have 
\begin{align*}
\sup_{\substack{|x'|\leq L\\0<x_N<h^*}}v_k(x',x_N)
&\leq
\sup_{\substack{|x'|\leq L\\h^*\leq x_N\leq2h^*}}
v_k(x',x_N)\leq C_L,
\end{align*}
where $L$ is any arbitrary positive constant. Thus, $v_k$ is uniformly bounded on every compact subset of $\overline{\mathbb{R}^N_+}.$ Now, by applying the local interior and boundary $C^{1,\alpha}$ estimate to \eqref{eq:normalized-problem} we find $v_k\rightarrow v$ in 
$C^1_{\mathrm{loc}}(\overline{\mathbb{R}^N_+})$ and   
\[
\begin{cases}
-G(D^2v)=0&\text{in }\mathbb{R}^N_+,\\
v\geq0&\text{in }\mathbb{R}^N_+,\\
v=0&\text{on }\partial\mathbb{R}^N_+,
\end{cases}
\]
where we have used $b_0a_k^{s-1}\longrightarrow0$ and $a_k^{r-1}v_k^r\longrightarrow0$ locally uniformly in $\overline{\mathbb{R}^N_+}.$ Moreover, $v(0,t_0)=\lim_{k\to\infty}v_k(0,t_k)=1.$ Thus, by the strong maximum principle, $v>0$ in $\mathbb{R}^N_+.$ Again following the same technique as in the previous case we find that $v\equiv0$ which contradicts the positivity. This complete the proof of claim.
\end{proof}
\begin{corollary}\label{cor:dimension-reduction}
Let the assumptions of Theorem \ref{thm:half-space-monotonicity} hold. If \eqref{eq:half-space-problem} admits a bounded positive viscosity solution, then the equation
\[
-G(D^2V)+b_0|DV|^s=V^r\quad\text{in }\mathbb{R}^{N-1}
\]
admits a bounded positive viscosity solution.
\end{corollary}
\begin{proof}
By Theorem \ref{thm:half-space-monotonicity},
\[
\frac{\partial U}{\partial x_N}>0
\quad\text{in }\mathbb{R}^N_+.
\]
Since $U$ is bounded, for every
$x'\in\mathbb{R}^{N-1}$, the limit $V(x')=\lim_{t\to+\infty}U(x',t)$ exists. Moreover,
\[0<U(x',1)\leq V(x')\leq\|U\|_{L^\infty(\mathbb{R}^N_+)}.\]
For each positive integer $k$, consider the sequence of functions defined by $ U_k(x',x_N)=U(x',x_N+k),$ in $\{x_N>-k\}.$ By the uniform local interior $C^{1,\alpha}$ estimates and a diagonal subsequence argument, there exists a function $\widetilde V$ such that $U_k\longrightarrow\widetilde V$
in $C^1_{\mathrm{loc}}(\mathbb{R}^N).$ By the stability of viscosity solutions,
\[-G(D^2\widetilde V)+b_0|D\widetilde V|^s=\widetilde V^r\quad\text{in }\mathbb{R}^N.\]
On the other hand, by the definition of $V$, $\widetilde V(x',x_N)=\lim_{k\to\infty}U(x',x_N+k)=V(x').$
Thus, $\widetilde V$ is independent of $x_N$ and 
\[-G(D^2V)+b_0|DV|^s=V^r\quad\text{in }\mathbb{R}^{N-1}.\]
This completes the proof.
\end{proof}
\subsection{Liouville-type results in exterior domains}
\label{subsec:exterior-liouville}
Let start by considering the following problem
\begin{equation}\label{eq:exterior-critical}
-G(D^2u)+b_0|Du|^s\geq u^r
\quad\text{in } \mathbb{R}^N\setminus\overline{B}_{R_0},
\end{equation}
where $G$ satisfies $(G0)-(G3).$ Our aim is find the conditions in which the above problem does not have bounded solutions. Given a number $r>1$ in \eqref{eq:exterior-critical} we set
\begin{equation}
s:=\frac{2r}{r+1}\qquad\text{and}\qquad\alpha=\frac{2}{r-1}.
\end{equation}
It is easy to observe that $1<s<\min\{2,r\}.$ With $\alpha>0$ defined above let us consider a number defined by 
\begin{equation}\label{Aalpha}
A_G(\alpha):=\alpha G\left(\operatorname{diag}(\alpha+1,-1,\ldots,-1)\right).  
\end{equation}
With the introduction of above notation and positive homogeneity we find  
\begin{equation}\label{eq:radial-power-G}
G(D^2|x|^{-\alpha})
=A_G(\alpha)|x|^{-\alpha-2}
\quad\text{in }\mathbb R^N\setminus\{0\}.
\end{equation}
Before stating the final theorem we also need the following \begin{equation}\label{eq:critical-gradient-threshold}
b_G^*(r):=
\left(
\frac{(r+1)^{1+1/r}A_G(\alpha)}{r\alpha^2}
\right)^{\frac{r}{r+1}}.
\end{equation}
\begin{equation}\label{eq:critical-condition}
A_G(\alpha)>
\frac{r\alpha^2}{(r+1)^{1+1/r}}
b_0^{(r+1)/r}.
\end{equation}
\begin{theorem}\label{thm:exterior-critical}
Let $N\geq2$, $r>1$, $0\leq b_0<b_G^*(r),$ where $\alpha$ and $s$ are given by \eqref{Aalpha}. Suppose also that $G$ satisfies $(G0)-(G3).$
Then the inequality
\begin{equation}\label{eq:exterior-critical-theorem}
-G(D^2u)+b_0|Du|^s\geq u^r
\quad\text{in }~\mathbb{R}^N\setminus\overline{B}_{R_0}
\end{equation}
admits no bounded positive continuous viscosity supersolution.
\end{theorem}
\begin{proof}
As the proof is already given for the systems of inequalities where $G$ replaced by Laplace and Pucci's  operator in \cite{BurgosGarcia2018, Acharya2026}. Suppose, by contradiction, that $u$ is a bounded positive continuous viscosity supersolution of
\eqref{eq:exterior-critical}. For $R>R_0,$ define $m(R):=\min_{|x|=R}u(x).$ As $u$ is a positive supersolution it can not attain local minimum in $\mathbb{R}^N\setminus\overline{B}_{R_0}.$ As a consequence for every $R_0<R_1<R_2<R_3,$
\begin{equation}\label{eq:three-point-property}
m(R_2)>\min\{m(R_1),m(R_3)\}.
\end{equation}
For if the inequality does not hold then $u$ attains it minimum in the interior of $\overline B_{R_3}\setminus B_{R_1}$ which contradicts the inequality \eqref{eq:exterior-critical} as $u$ is positive. Inequality \ref{eq:three-point-property} implies that either $m$ is strictly increasing or eventually strictly decreasing. Moreover, in view of $(G0)-(G3),$ by following the similar calculation as in Lemma 3.2\cite{Acharya2026} we find 
\[
m(4R)^r
\leq C\left(
\frac{m(2R)}{R^2}
+\frac{m(2R)^s}{R^s}
\right)
\]
for all sufficiently large $R$. Replacing $2R$ by $R$ and modifying the constant
$C$, we obtain
\begin{equation}\label{eq:dyadic-minimum}
m(2R)^r
\leq C\left(
\frac{m(R)}{R^2}
+\frac{m(R)^s}{R^s}
\right)
\end{equation}
for all sufficiently large $R.$ Now we claim that there exist constants $c_1,c_2>0$ and $R_1>R_0$ such that
\begin{equation}\label{eq:two-sided-minimum}
c_1R^{-\alpha}\leq m(R)\leq c_2R^{-\alpha} \quad\text{for every }R\geq R_1.
\end{equation}
In order to establish the lower estimate choose $R_{1}\geq R_{0}$ and consider 
For $T>R_1$, consider the function
\[
\phi(x)=c_1\left(|x|^{-\alpha}-T^{-\alpha}\right)~~\text{in}~~\mathcal{A}(R_1,T).
\]
So by calculation we find, we obtain
\begin{equation}\label{super}
 -G(D^2\phi)+b_0|D\phi|^s=c_1|x|^{-\alpha-2}\left(-A_G(\alpha)+b_0\alpha^s c_1^{s-1}\right)<0~~\text{in}~~\mathcal{A}(R_1,T),   
\end{equation}
provided $b_{0}\alpha^{s}c_{1}^{s-1}<A_{G}(\alpha).$ So we can further choose $c_{1}$ such that $\phi\leq u$ on $\partial B_{R_{1}}$ as well as $\phi=0<u$ $\partial B_{T}.$ As $u$ is a supersolution so it can not touch from below in view of \eqref{super}. Consequently, we have $u(x)\geq c_{1}(|x|^{-\alpha}-T^{-\alpha})$ in $\mathcal{A}(R_1,T).$ Finally taking $T\to\infty$ we find the lower estimate. In order to prove the upper estimate we consider 
\[
z(R):=R^\alpha m(R).
\]
 With the help of above function $z,$ Equation \ref{eq:dyadic-minimum} can be rewritten as follows
\begin{align}
z(2R)^r&\leq C\left(R^{\alpha r-\alpha-2}z(R)+R^{\alpha r-(\alpha+1)s}z(R)^s\right)\\
&=C\left(z(R)+z(R)^s\right),\label{zref}
\end{align}
where we have used the relation $\alpha r-\alpha-2=0=\alpha r-(\alpha+1)s.$ Further in view of $r>s>1$ we can choose $1\leq K$ sufficiently large such that
\begin{equation*}
\left\{
\begin{aligned}
C(K+K^{s})&\leq K^{r},\\
\max_{R\in[R_1,2R_{1}]} z(R)&\leq K.
\end{aligned}
\right.
\end{equation*}
So it follows that whenever $R\geq R_{1}$ and $Z(R)\leq K$ in view of \eqref{zref} it follows that $Z(2R)\leq K.$ By induction argument we find by taking $[2^{j}R_{1}, 2^{j+1}R_{1}]$ for $j=0,1,2,...$ we find that $Z(R)\leq K$ for every $R\geq R_{1}.$ As $u$ satisfies \eqref{thm:exterior-critical}, by following the ideas of \cite{CL} we can show that $m(R)$ satisfies 
\begin{equation}\label{eq:radial-minimum-inequality}
-\mathscr{G}\left(m'',\frac{m'}{R}\right)+b_0|m'|^s\geq m^r\quad\text{in}~~(R_0,\infty)
\end{equation}
where $\mathscr{G}(a,c):=G\left(\operatorname{diag}(a,c,\ldots,c)\right)$ for $a,c\in\mathbb{R}.$ In fact if  $\varphi\in C^2((R_0,\infty))$
be such that $m-\varphi$ attains a local minimum
at some $R_*>R_0$, with $m(R_*)=\varphi(R_*).$  Then the function $\Phi(x)=\phi(|x|)$ touches $u$ form below at $x_{*}\in\partial B_{R_{*}}$ and $u(x_{*})=m(R_{*})=\Phi(x_{*})$ so we get the result by using Lemma 3.1\cite{CL}. As a result of this observation, we find the $Z$ satisfies 
\begin{equation}\label{eq:transformed-inequality}
\begin{split}
-\mathscr{G}\big(
&R^2Z''-2\alpha RZ'+\alpha(\alpha+1)Z,
RZ'-\alpha Z\big)+b_0|RZ'-\alpha Z|^s\geq Z^r~~\text{in}~~(R_{0},\infty).
\end{split}
\end{equation}
Next we claim that there exists a sequence of functions $\{\psi_{k}\}$ touching $Z$ at the sequence of points $R_{k}$ such that 
\begin{equation}\label{eq:normalized-test-limits}
\begin{cases}
Z(R_k)\rightarrow\ell,\\
R_k\psi_k'(R_k)\rightarrow0,\\
R_k^2\psi_k''(R_k)\rightarrow0.
\end{cases}
\end{equation}
Once the claim is established. Then we have 
\begin{align*}
&-\mathscr{G}\Big(
R_k^2\psi_k''(R_k)-2\alpha R_k\psi_k'(R_k)+\alpha(\alpha+1)Z(R_k),
R_k\psi_k'(R_k)-\alpha Z(R_k)\Big)\\
&+b_0|R_k\psi_k'(R_k)-\alpha Z(R_k)|^s\geq Z(R_k)^r.
\end{align*}
So passing to the sequence $R_{k}\to\infty$ and using \eqref{eq:normalized-test-limits} we find 
\begin{equation}\label{eq:normalized-algebraic-limit}
-\mathscr{G}\left(\alpha(\alpha+1)\ell,-\alpha\ell\right)
+b_0\alpha^s\ell^s\geq\ell^r.
\end{equation}
Using $\mathscr{G}\left(\alpha(\alpha+1)\ell,-\alpha\ell\right)=A_{G}(\alpha)\ell$ and dividing by $\ell>0$ we get
\begin{equation}\label{eq:algebraic-necessary}
A_G(\alpha)\leq b_0\alpha^s\ell^{s-1}-\ell^{r-1}.
\end{equation}
Let us define 
$h(\xi)=b_0\alpha^s\xi^{s-1}-\xi^{r-1}.$ We would like to find out the value of $\xi$ at which the maximum is achieved. We assume that $b_{0}>0.$ Notice that $\lim_{\xi\to0}h(\xi)=0$ and $\lim_{\xi\to\infty}h(\xi)=-\infty.$ Thus, it has a global maximum which can be obtained by solving $h^{\prime}(\xi)$ 
\[
\xi_*=
\left(\frac{b_0\alpha^s(s-1)}{r-1}\right)^{1/(r-s)}=\left(\frac{b_0\alpha^s}{r+1}\right)^{1/(r-s)},
\]
where in the second line we have used $\frac{s-1}{r-1}=(r+1)^{-1}.$
Thus, we find 
\[A_G(\alpha)\leq h(\ell)=\sup_{\ell>0}h(\ell)=\frac{r\alpha^2b_0^{(r+1)/r}}{(r+1)^{1+1/r}},
\]
which contradicts $b_{0}<b^{*}_{G}.$ Now only things remained to construct a sequence of functions $\psi_{k}$ with the above properties. Observe that
\begin{equation}\label{eq:normalized-liminf}
0<c_1\leq\ell\leq c_2<+\infty.
\end{equation}
So let us set $\ell=\liminf_{R\to\infty} Z(R).$ By the definition of the limit inferior, for each
$k\in\mathbb{N}$ there exists $A_k>R_1$ such that
\begin{equation}\label{eq:normalized-tail-lower-bound}
Z(R)\geq\ell-\frac1k\quad\text{for every }R\geq A_k.
\end{equation}
Increasing $A_k$ if necessary, we may assume that
$A_k\to+\infty.$ Again, by the definition of $\ell,$ we may choose $B_k>2A_k$ such that
\begin{equation}\label{eq:normalized-near-minimum}
Z(B_k)\leq\ell+\frac1k.
\end{equation}
\begin{equation}\label{eq:normalized-lower-test}
\begin{split}
\psi_k(R):={}&Z(R_k)+\frac{16}{k}
\left(\frac{R_k-B_k}{B_k}\right)^2
-\frac{16}{k}\left(\frac{R-B_k}{B_k}\right)^2,
\end{split}
\end{equation}
satisfies all the properties listed in \eqref{eq:normalized-test-limits}. So we have proved the theorem. 
\end{proof}
The following corollary shows that the condition
\eqref{eq:critical-condition} in Theorem
\ref{thm:exterior-critical} is sharp whenever $b_0>0$.
\begin{corollary}\label{cor:sharp-critical}
Let $N\geq2,$ $r>1$, $b_0>0$ and $R_0>0.$ Then \eqref{eq:exterior-critical} admits a bounded positive continuous viscosity supersolution if and only if $b_{G}^{*}\leq b_{0}.$
\end{corollary}
\begin{proof}
The necessity of $b^{*}_{G}\leq b_{0}$ follows from Theorem
\ref{thm:exterior-critical}. For sufficient condition let us consider
\begin{equation}\label{eq:normalized-test-limits1}
\begin{cases}
u_*(x)=C_*|x|^{-\alpha},\\
C_*=
\left(
\frac{b_0\alpha^s}{r+1}
\right)^{1/(r-s)}.\\
\end{cases}
\end{equation}
Thus, $u_*$ is a bounded positive classical
supersolution in $\mathbb{R}^N\setminus\overline{B}_{R_0}.$
\end{proof}
As an immediate consequence of Theorem
\ref{thm:exterior-critical}, we obtain the following
Liouville-type theorem in the whole space.
\begin{corollary}\label{cor:whole-space-critical}
Under the assumption of Theorem \eqref{thm:exterior-critical} the problem 
\[
-G(D^2u)+b_0|Du|^s\geq u^r
\quad\text{in }\mathbb{R}^N
\]
does not have nontrivial nonnegative bounded 
continuous supersolution. In particular, the equation
\[-G(D^2u)+b_0|Du|^s=u^r\quad\text{in }\mathbb{R}^N\]
 does not have nonnegative nontrivial bounded solution.
\end{corollary}
\begin{remark}\label{rem:pucci-critical}
In the case $G=\mathcal{M}^{\pm}_{\lambda,\Lambda}$ we have \[A_{\mathcal{M}^{+}_{\lambda,\Lambda}}(\alpha)=\Lambda\alpha(\alpha+2-\widetilde N_+)~~
~~\text{and}~~A_{\mathcal{M}^{-}_{\lambda,\Lambda}}(\alpha)
=\lambda\alpha(\alpha+2-\widetilde N_-),
\]
where $\widetilde N_+
=1+\frac{\lambda}{\Lambda}(N-1)$ and $\widetilde N_-
=1+\frac{\Lambda}{\lambda}(N-1).$
\end{remark}

\begin{lemma}\label{lem:effective-dimension}
Let $N\geq2$ and suppose that $G$ satisfies
{\rm(G0)} and {\rm(G1)}. Then there exists a unique
$\kappa_G>0$ such that
\begin{equation}\label{eq:effective-dimension-root}
G\left(
\operatorname{diag}(\kappa_G,-1,\ldots,-1)
\right)=0.
\end{equation}
Moreover, by setting $N_G:=1+\kappa_G,$ we get 
\begin{equation}\label{Ng}
  1+\frac{\lambda}{\Lambda}(N-1)\leq N_G\leq
1+\frac{\Lambda}{\lambda}(N-1)  
\end{equation}
and 
\begin{equation}\label{eq:AG-positive}
A_G(\alpha)>0\quad\Longleftrightarrow\quad\alpha>N_G-2.
\end{equation}
\end{lemma}
\begin{proof}
Define $H_G(t):=
G\left(\operatorname{diag}(t,-1,\ldots,-1)\right),$ for  $t\in\mathbb{R}.$ By uniform ellipticity we find that for $t_{1}>t_{2}$ we find 
\[
\lambda(t_1-t_2)\leq H_G(t_1)-H_G(t_2)\leq\Lambda(t_1-t_2).\]
Consequently, $H_G$ is continuous and strictly increasing. Moreover $H_{G}(0)<0$ and $H_{G}(t)\to\infty$ as $t\to\infty.$
Therefore, there exists a unique $\kappa_G>0$ satisfying \eqref{eq:effective-dimension-root}. Again by using the uniform ellipticity we find $\lambda\kappa_G-\Lambda(N-1)
\leq H_G(\kappa_G)
\leq\Lambda\kappa_G-\lambda(N-1).$ Which implies \eqref{Ng}. The equivalence \eqref{eq:AG-positive} follows by noting $A_{G}(\alpha)=\alpha H_{G}(1+\alpha).$
\end{proof}
In order to state our results which will be needed in the blow up analysis in the case $b_{0}=0$ we need to define the exponent associated with $G$ as follows:
\begin{equation}\label{eq:effective-critical-exponent}
r_G:=
\begin{cases}
\displaystyle\frac{N_G}{N_G-2},&\text{if }N_G>2,\\
+\infty,&\text{if }N_G\leq2.
\end{cases}
\end{equation}
It is also important to observe that 
\begin{equation}\label{eq:rG-equivalence}
1<r<r_G\quad\Longleftrightarrow\quad A_G(\alpha)>0.
\end{equation}
\begin{theorem}\label{thm:whole-space-subcritical}
Let $N\geq2$ and suppose that $G$ satisfies
\textnormal{(G0)}, \textnormal{(G1)} and \textnormal{(G3)}.
Assume also that $1<r<r_G.$ Then the inequality
\begin{equation}\label{eq:whole-space-subcritical-super}
-G(D^2U)\geq U^r
\quad\text{in }\mathbb{R}^N
\end{equation}
admits no nontrivial bounded nonnegative continuous
viscosity supersolution. In particular, Equation \ref{eq:whole-space-subcritical-super} does not have nontrivial nonnegative bounded solution.
\end{theorem}

\begin{proof}
By \eqref{eq:rG-equivalence}, the assumption $1<r<r_G$
implies that $A_G(\alpha)>0$ for $\alpha=2/(r-1)$.
Set $b_0=0$ and $s=s_c(r)=2r/(r+1)$.
The condition of Corollary~\ref{cor:whole-space-critical}
then reduces precisely to $A_G(\alpha)>0.$

Since the gradient term with coefficient $b_0=0$ vanishes
identically, \eqref{eq:whole-space-subcritical-super}
is a special case of the inequality in that corollary.
Thus no nontrivial bounded nonnegative continuous
viscosity supersolution exists. The nonexistence of positive
solutions follows immediately.
\end{proof}
\section{Uniform aprior estimate}\label{uniformb}
For each fixed $x\in\overline{\Omega}$ we get an operator $G_{x}(X)=F(X,0,0,x).$ Corresponding to each $G_{x}$ there is a number $r_{G_{x}}$ defined by \eqref{eq:effective-critical-exponent}. Now we set 
\begin{equation}\label{eq:frozen-critical-exponent}
r_*:=\inf_{x\in\overline\Omega}r_{G_x}.
\end{equation}
By Lemma~\ref{lem:effective-dimension}, if
$N^*:=\sup_{x\in\overline\Omega}N_{G_x}$, then
\[
1+\frac{\lambda}{\Lambda}(N-1)\leq N^*
\leq1+\frac{\Lambda}{\lambda}(N-1)<\infty.
\]
In fact, $x\mapsto N_{G_x}$ is continuous on
$\overline\Omega$. In fact, let $x_j\to x_0$ and set
$\kappa_j=\kappa_{G_{x_j}}$. By
Lemma~\ref{lem:effective-dimension}, the sequence $(\kappa_j)$
lies in a fixed compact interval of $(0,\infty)$.
Every convergent subsequence $\kappa_{j_m}\to\kappa$
satisfies, by $(F3),$
\[
0=\lim_{m\to\infty}
G_{x_{j_m}}\big(\operatorname{diag}(\kappa_{j_m},-1,\ldots,-1)\big)
=G_{x_0}\big(\operatorname{diag}(\kappa,-1,\ldots,-1)\big).
\]
The uniqueness of the root implies
$\kappa=\kappa_{G_{x_0}}$. This identifies all subsequential
limits and proves continuity. Consequently,
$N^*=\max_{\overline\Omega}N_{G_x}.$
Since $t\mapsto t/(t-2)$ is decreasing on $(2,\infty)$,
we equivalently have
\[
r_*=
\begin{cases}
\displaystyle\frac{N^*}{N^*-2},&N^*>2,\\
+\infty,&N^*\leq2.
\end{cases}
\]
In particular, $r_*>1.$ If $1<r<r_*$, then $1<r<r_{G_x}$ and
$A_{G_x}(\alpha)>0$ for every $x\in\overline\Omega$.
Furthermore, $(F3)$ implies that
$x\mapsto b_{G_x}^*(r)$ is continuous and strictly positive, here $b_{G_{x}}$ is defined by \eqref{eq:critical-gradient-threshold} by replacing $G$ by $G_{x}.$
If $b\in C(\overline\Omega)$ satisfies
\begin{equation}\label{bstar}
 b(x)<b_{G_x}^*(r)
\quad\text{for every }x\in\overline\Omega,   
\end{equation}
compactness gives $\min_{\overline\Omega}(b_{G_x}^*(r)-b(x))>0$.
The pointwise strict condition at each possible limiting point will be sufficient for our contradiction argument.\\
In view of the subsequent multiplicity result, it is convenient to consider the following auxiliary problem:
\begin{equation}\label{eq:auxiliary-problem}
(P_{\theta,\tau}) \left\{
\begin{aligned}
-F(D^2u, Du, u, x) + b(x)|Du|^s &= \theta u^{-q} + u^r + \tau && \text{in } \Omega, \\
u &> 0 && \text{in } \Omega, \\
u &= 0 && \text{on } \partial\Omega,
\end{aligned}
\right.
\end{equation}
where $\theta > 0$ and $\tau \geq 0$. Clearly, problem (1.1) corresponds to the case $\tau = 0$. 
\subsection{Proof of Theorem \ref{thm:uniform-apriori}}
\begin{proof}
The proof proceed by method of contradiction. Let there exist sequences $\theta_k>0$, $\tau_k\geq0$
and positive viscosity solutions $u_k$ of $(P_{\theta_k,\tau_k})$
such that
\begin{equation}\label{eq:blow-up-assumption}
\|u_k\|_{L^\infty(\Omega)}+\theta_k+\tau_k
\rightarrow+\infty~~~\text{as}~~k\to\infty.
\end{equation}
Let us set $M_{k}=\|u_{k}\|_{L^{\infty}(\Omega)}$ and observe that $M_{k}=u_{k}(x_{k})$ for some $x_{k}\in\Omega$ as $u_{k}>0$ in $\Omega$ and $u_{k}=0$ on $\partial\Omega.$ We also set 
\begin{equation}\label{eq:blow-up-scale}
S_k:=M_k^{r-1}+\theta_kM_k^{-q-1}
+\frac{\tau_k}{M_k},
\qquad
\rho_k:=S_k^{-1/2}.
\end{equation}
Observe that $S_{k}\to\infty$ as $k\to\infty,$ for if $S_{k}$ is bounded then in view of $r>1,$
\[M_k^{r-1}\leq S_k,\qquad\theta_k\leq S_kM_k^{q+1}~~\text{and}~~\tau_k\leq S_kM_k,
\]
$\|u_k\|_{L^\infty(\Omega)}+\theta_k+\tau_k$ also stay bounded which contradicts \eqref{eq:blow-up-assumption}. Since $\Omega$ is bounded, passing to a subsequence, we may assume that $x_k\longrightarrow x_0\in\overline{\Omega}.$ By following \cite{GidasSpruck1981,CharroPeral}, let us proceed by setting
\begin{equation*}
\left\{
\begin{aligned}
&\Omega_k:=\frac{\Omega-x_k}{\rho_k},\\
&v_k(y):=\frac{u_k(x_k+\rho_k y)}{M_k},~~\text{for}~~ y\in\overline{\Omega_k}.
\end{aligned}
\right.
\end{equation*}
Clearly,
\begin{equation}\label{eq:normalized-solution}
0<v_k\leq1\quad\text{in }\Omega_k,\qquad
v_k(0)=1,\qquad
v_k=0\quad\text{on }\partial\Omega_k.
\end{equation}
Moreover, we also have
\begin{equation}\label{eq:rescaled-problem}
\left\{
\begin{aligned}
&-F(D^2v_k,\rho_kDv_k,\rho_k^2v_k,
x_k+\rho_k y)+a_k(y)|Dv_k|^s=B_kv_k^r+C_kv_k^{-q}+D_k\quad\text{in}~~\Omega_k,\\
&\text{where}~~a_k(y):=b(x_k+\rho_k y)M_k^{s-1}S_k^{s/2-1},B_k:=\frac{M_k^{r-1}}{S_k},C_k:=\frac{\theta_kM_k^{-q-1}}{S_k}\\
&~\text{and}~~D_k:=\frac{\tau_k}{M_kS_k}.
\end{aligned}
\right.
\end{equation}
Observe also that 
\begin{equation}\label{eq:normalized-coefficients}
0\leq B_k,C_k,D_k\leq1,~~\text{and}~~
B_k+C_k+D_k=1.
\end{equation}
Our next task is to get the limiting equation. So we need to find the limiting domain domain equation.  We start by observing that $a_{k}(y)$ is uniformly bounded. Indeed, as $a_k(y)=b(x_k+\rho_k y)M_k^{s-1}S_k^{s/2-1},$ where $1<s<2.$ Note that $S_{k}\to\infty,$ so for any $1<s<2,$ we find 
\[M_{k}^{s-1}S_{k}^{\frac{s}{2}-1}\leq 1.\]
Thus, we find that $0\leq a_{k}(y)\leq \|b\|_{L^{\infty}(\Omega)}$ for all $y\in\Omega_{k}$ and sufficiently large $k.$ Consequently, in view of $b\in C(\overline{\Omega})$ and $x_{k}+\rho_{k}y\to x_{0},$ we find 
\begin{equation}\label{eq:gradient-coefficient-limit}
a_k(y)\longrightarrow a_0:=b(x_0)L
\end{equation}
locally uniformly in $y.$ Our next aim is to find the limiting domain. As we know that $x_{k}\to x_{0}\in\overline{\Omega}.$ There are two possibilities
\begin{enumerate}
 \item{} $x_{0}\in\Omega$
 In this case it is easy to see that $\Omega_{k}$ converges locally uniformly to $\mathbb{R}^{N}.$
 \item{} $x_{0}\in\partial\Omega.$ In order to find the limiting domain in this case for $y\in \Omega_{k}$ let us set 
 \[\mathscr{d}_{k}(y)=\text{dist}(x,\Omega_{k}).\] 
Observe that 
\[\mathscr{d}_{k}(y)=\frac{\text{dist}(x_{k}+\rho_{k}y,\partial\Omega)}{\rho_{k}}=\frac{d(x_{k}+\rho_{k}y)}{\rho_{k}}.\]
In this case blow up limit will again depend on the 
\[\mathscr{d}_k(0)=\frac{d(x_k)}{\rho_k}
\longrightarrow\ell\in[0,+\infty].\]
Again the blow up will depend on the following three cases:\\
\textbf{Case~$\ell=\infty$:} In this case it is easy to see that $\Omega_{k}$ will again converges locally to $\mathbb{R}^{N}.$\\
\textbf{Case~$0<\ell<\infty$:} In this case take $\xi_{k}\in\partial\Omega$ the nearest boundary point to $x_{k}.$ Using the smoothness of boundary $\partial\Omega$ we find 
\[x_{k}=\xi_{k}+d(x_{k})\nu(\xi_{k}),\]
where $\nu(\xi_k)$ denotes the inward unit normal to
$\partial\Omega$ at $\xi_k,$ see  \cite{GilbargTrudinger2001,Han2016}. Moreover, in view of $x_{k}\to x_{0}$ we also have $\xi_{k}\to x_{0}$ and $\nu(\xi_{k})\to\nu(x_{0}).$ For every fixed $R>0,$   Taylor's theorem gives
\[
\widetilde d(x_k+\rho_k y)
=d(x_k)+\rho_kD\widetilde d(x_k)\cdot y
+O(\rho_k^2|y|^2)
\]
uniformly for $y\in B_R(0)$ and all sufficiently large
$k.$ Consequently, $\Omega_{k}$ converges locally uniformly 
\begin{equation}\label{eq:limiting-half-space}
\mathcal{H}_{\ell}
:=\{y\in\mathbb{R}^N:y\cdot\nu(x_0)>-\ell\}.
\end{equation}
\textbf{Case~$\ell\not=0:$~}For this purpose, instead
of establishing a boundary estimate directly for the
singular equation \eqref{eq:rescaled-problem}, we
consider suitable truncations of $v_k$. For every fixed $\varepsilon\in(0,1)$, define $z_{k,\varepsilon}:=(v_k-\varepsilon)^+.$ Consider the open set 
$\mathcal{A}_{k,\varepsilon}
:=\{y\in\Omega_k:v_k(y)>\varepsilon\},$
Consequently, in view of $v_k^{-q}\leq\varepsilon^{-q},$ \eqref{eq:rescaled-problem},
\eqref{eq:normalized-coefficients} and $a_k\geq0,$
we obtain
\[-F(D^2v_k,\rho_kDv_k,\rho_k^2v_k,x_k+\rho_k y)\leq1+\varepsilon^{-q}~~\text{in}~~\mathcal{A}_{k,\varepsilon}.\] 
By using $(F0),(F1),$ $\rho_k\leq1$ and $0<v_k\leq1,$
we obtain
\[
\mathcal{M}^+_{\lambda,\Lambda}(D^2v_k)
+\gamma|Dv_k|
\geq-C_\varepsilon~~\text{in}~~\mathcal{A}_{k,\varepsilon}
\]
Furthermore in view of $z_{k,\varepsilon}=v_k-\varepsilon$ in $\mathcal{A}_{k,\varepsilon}$, implies 
\begin{equation}\label{sub}
\mathcal{M}^+_{\lambda,\Lambda}(D^2z_{k,\varepsilon})
+\gamma|Dz_{k,\varepsilon}|
\geq-C_\varepsilon~\text{in}~\mathcal{A}_{k,\varepsilon}.  \end{equation}
Our aim is to establish the boundary estimate for $z_{k,\varepsilon}.$ In order to obtain this we construct a smooth subsolution of \eqref{sub}. Now we observe that $\partial\Omega$ is of class $C^{2}$ and each $\partial\Omega_{k}$ is translation and scaling of $\Omega$ consequently, we can find a $\delta_{0}$ independent of $k$ such that $\mathscr{d}_{k}$ is $C^{2}$ in $\{y\in\Omega_{k}~~|~~0<\mathscr{d}_{k}<\delta_{0}\}$ and 
\begin{equation}\label{eq:distance-derivative-estimates}
|D\mathscr{d}_{k}(y)|=1,\qquad |D^2\mathscr{d}_k(y)|\leq C_\Omega\rho_k,
\end{equation}
where $C_{\Omega}$ is independent of $k.$ For a constant
$h_\varepsilon\in(0,\min\{1,\delta_0\})$, to be chosen later, consider
\[
\Psi_k(y):=\frac{2\mathscr{d}_k(y)}{h_\varepsilon}-\frac{\mathscr{d}_k(y)^2}{h_\varepsilon^2}~~\text{in}~~\mathcal{S}_{k,h_\varepsilon},
\]
where
$\mathcal{S}_{k,h_\varepsilon}:=\{y\in\Omega_k:0<d_k(y)<h_\varepsilon\}.$ It is easy to compute 
\begin{equation}\label{distance}
\left\{
\begin{aligned}
&D\Psi_k=\left(\frac{2}{h_\varepsilon}
-\frac{2d_k}{h_\varepsilon^2}\right)D\mathscr{d}_k\\
&D^2\Psi_k=
-\frac{2}{h_\varepsilon^2}D\mathscr{d}_k\otimes D\mathscr{d}_k
+\left(\frac{2}{h_\varepsilon}
-\frac{2\mathscr{d}_k}{h_\varepsilon^2}\right)D^2\mathscr{d}_k,\\
&-\mathcal{M}^+_{\lambda,\Lambda}(D^2\Psi_k)
-\gamma|D\Psi_k|\geq\frac{2\lambda}{h_\varepsilon^2}
-\frac{C\rho_k}{h_\varepsilon}-\frac{2\gamma}{h_\varepsilon},
\end{aligned}
\right.
\end{equation}
in $\mathcal{S}_{k,h_\varepsilon}.$ Thus, by choosing $h_{\epsilon}$ sufficiently small such that 
\begin{equation}\label{eq:truncated-barrier-inequality}
\left\{
\begin{aligned}
&\mathcal{M}^+_{\lambda,\Lambda}(D^2\Psi_k)
-\gamma|D\Psi_k|>C_\varepsilon~~\text{in}~~\mathcal{S}_{k,h_\varepsilon},\\
&\Psi_{k}=0~~\text{on}~~\{\mathscr{d}_{k}=0\}~~\text{and}~~\Psi_{k}=1~~\text{on}~~\{\mathscr{d}_{k}=1\}.
\end{aligned}
\right.
\end{equation}
Consequently,
\begin{equation}\label{bodlater}
z_{k,\varepsilon}(y)\leq\Psi_k(y)\leq\frac{2d_k(y)}{h_\varepsilon} 
\end{equation}
whenever $0<d_k(y)<h_\varepsilon.$ Thus taking $\epsilon=\frac{1}{4}$ and noting that $v_{k}\leq \epsilon+z_{k,\epsilon}$ we find 
\[
v_k(y)\leq\frac14+\frac{2\mathscr{d}_k(y)}{h_{1/4}}.
\]
Since $v_{k}(0)=1$ it follows that $\mathscr{d}_k(0)>\frac{h_{1/4}}{8}.$ Thus $\ell\not=0.$
Combining the preceding cases, we conclude that the limiting domain $\mathcal{D}$ is given by
\begin{equation}\label{eq:limiting-domain}
\mathcal{D}=
\begin{cases}
\mathbb{R}^N,
&\text{if }x_0\in\Omega
\text{ or }d_k(0)\to+\infty,\\[1mm]
\mathcal{H}_{\ell},
&\text{if }x_0\in\partial\Omega
\text{ and }d_k(0)\to\ell\in(0,+\infty).
\end{cases}
\end{equation}
Thus in either case, $0\in\mathcal{D}$ and every compact subset of $\mathcal{D}$ is contained in $\Omega_k$ for all sufficiently large $k$. In particular, there
exists $\delta>0$, independent of $k$, such that
\begin{equation}\label{eq:maximum-distance}
d_k(0)\geq\delta
\end{equation}
for all sufficiently large $k.$
\end{enumerate}
Next we try to get the lower estimate for the solution which is used to manage the singular term while passing the limit to get the limiting equation. We start by observing that, in view of $(F0),$ $(F1)$ and
\eqref{eq:rescaled-problem}, we find that $v_{k}$ satisfies 
\eqref{eq:rescaled-problem}, we have
\begin{align*}
&\mathcal{M}^-_{\lambda,\Lambda}(D^2v_k)-\gamma\rho_k|Dv_k|-\gamma\rho_k^2v_k
-a_k(y)|Dv_k|^s\leq-B_kv_k^r-C_kv_k^{-q}-D_k\leq0~~\text{in}~~\Omega_{k}.
\end{align*}
By using $|Dv_{k}|^s\leq(2-s)|Dv_{k}|+(s-1)|Dv_{k}|^2$ for $1\leq s\leq 2,$ boundedness of $a_{k}$ and $\rho_{k}\leq1$ we find 
\begin{equation}\label{eq:rescaled-supersolution-inequality}
\mathcal{M}^-_{\lambda,\Lambda}(D^2v_k)
-\beta|Dv_k|-\mu|Dv_k|^2-\gamma v_k
\leq0
\quad\text{in }\Omega_k,
\end{equation}
where $\beta:=\gamma+(2-s)\|b\|_{L^\infty(\Omega)},$ $\mu:=(s-1)\|b\|_{L^\infty(\Omega)}.$ Now consider 
\[
w_k:=\frac{1-e^{-mv_k}}{m},
\]
where $m>0$ such that $m\lambda\geq\mu.$ This function also satisfies 
\begin{align*}
&\mathcal{M}^-_{\lambda,\Lambda}(D^2w_k)-\beta|Dw_k|\leq\gamma w_{k}~~\text{in}~~\Omega_{k}
\end{align*}
Thus, by using weak Harnack inequality \eqref{weakh} and for $w_{k}$ and the fact that 
\begin{equation}\label{eq:exponential-comparability}
e^{-m}v_k\leq w_k\leq v_k,
\end{equation}
we find a positive constant $p_{0}>0$ and $C_{R}$ independent of $k$ such that 
\begin{equation}\label{eq:uniform-weak-harnack}
\left(\fint_{B_R(y)}v_k^{p_0}\,dx\right)^{1/p_0}
\leq C_Re^m\inf_{B_R(y)}v_k.
\end{equation}
We next establish a uniform positive lower bound
for $v_k$ in a neighbourhood of the origin. For this purpose, consider the truncated function
\[
z_k:=\left(v_k-\frac12\right)^+.
\]
It is easy to show that 
\begin{equation}\label{distance3}
\left\{
\begin{aligned}
&\mathcal{M}^+_{\lambda,\Lambda}(D^2z_k)
+\gamma|Dz_k|\geq-(1+2^q+\gamma)
\quad\text{in}~~\Omega_k,\\
&0\leq z_{k}\leq v_{k}\leq1~~\text{and}~~z_{k}(0)=\frac{1}{2}.
\end{aligned}
\right.
\end{equation}
Let us take $R_{0}:=\min\{\delta/4,1\}$ where $\delta$ is given by \eqref{eq:maximum-distance}, then $B_{4R_{0}}(0)\subset\Omega_{k}$ for sufficiently large $k.$ Applying the local maximum estimate to
\eqref{distance3}, we obtain, for
every $R\in(0,R_0]$,
\begin{equation}\label{eq:truncation-local-maximum}
\sup_{B_{R/2}(0)}z_k
\leq C_2
\left[
\left(\fint_{B_R(0)}z_k^{p_0}\,dx\right)^{1/p_0}
+C_1R^2
\right],
\end{equation}
where $C_2>0$ is independent of $k$ and
$R\in(0,R_0]$. The uniformity with respect to $R$
follows by scaling the inequality to the unit ball. Now taking into account $z_{k}(0)=1/2,$ we obtain 
\[
\frac12\leq C_2
\left[
\left(\fint_{B_R(0)}z_k^{p_0}\,dx\right)^{1/p_0}
+C_1R^2
\right].
\]
Fix $R\in(0,R_{0}]$ such that $C_1C_2R^2\leq\frac14,$  therefore, we get 
\[
\left(\fint_{B_R(0)}v_k^{p_0}\,dx\right)^{1/p_0}
\geq\frac{1}{4C_2}\geq \left(\fint_{B_R(0)}z_k^{p_0}\,dx\right)^{1/p_0}
\geq\frac{1}{4C_2}.
\]
Combining this inequality with
\eqref{eq:uniform-weak-harnack}, we obtain
\begin{equation}\label{eq:initial-positive-lower-bound}
\inf_{B_R(0)}v_k\geq\frac{1}{4C_2C_Re^m}=:c_*>0,
\end{equation}
where $c_*$ is independent of $k.$  Finally, let $K\Subset\mathcal{D}$. Since $\mathcal{D}$ is connected and contains the origin, every point of $K$ can be joined to the origin by
a finite chain of overlapping balls whose doubled
balls are compactly contained in $\mathcal{D}$. Suppose that $v_k\geq c_j>0$ in a ball $B_j$, and
that $B_{j+1}$ is another ball satisfying
$|B_j\cap B_{j+1}|>0.$ Then
\[
\left(\fint_{B_{j+1}}v_k^{p_0}\,dx\right)^{1/p_0}
\geq
c_j\left(
\frac{|B_j\cap B_{j+1}|}{|B_{j+1}|}
\right)^{1/p_0}.
\]

Applying \eqref{eq:uniform-weak-harnack} in
$B_{j+1}$, we obtain $\inf_{B_{j+1}}v_k\geq c_{j+1}>0,$ where $c_{j+1}$ is independent of $k$.
Starting from
\eqref{eq:initial-positive-lower-bound}, iterating
the preceding argument and using a finite covering
of $K$, we obtain 
\begin{equation}\label{eq:local-positive-lower-bound}
 \inf_Kv_k\geq c_K>0.   
\end{equation}
Now we find the limiting equation satisfied by $v_{k}$ in each case. Let $K\Subset\mathcal D,$ where $\mathcal D$
denotes the corresponding limiting domain. Choose bounded open sets $U$ and $U'$ such that
$K\subset U'\Subset U\Subset\mathcal D.$  $\overline U\subset\Omega_k$ for all
sufficiently large $k.$ Moreover, by \eqref{eq:local-positive-lower-bound}, there
exists $c_{\overline U}>0$, independent of $k$,
such that
\[c_{\overline U}\leq v_k\leq1\quad\text{on }\overline U.\]
Consequently, the right hand side of the rescaled equation \eqref{eq:rescaled-problem} satisfies
\begin{equation}\label{eq:local-reaction-bound}
0\leq B_kv_k^r+C_kv_k^{-q}+D_k
\leq1+c_{\overline U}^{-q}
\quad\text{on }\overline U.
\end{equation}
Thus by, using $(F0),$ $(F1),$ boundedness of $a_{k}$ and
\eqref{eq:local-reaction-bound}, we deduce that
$v_k$ satisfies the exteremal inequalities
\begin{equation}\label{eq:local-extremal-inequalities}
\begin{cases}
\mathcal M^-_{\lambda,\Lambda}(D^2v_k)
-\beta|Dv_k|-\mu|Dv_k|^2\leq L_U~~\text{in}~~U,\\
\mathcal M^+_{\lambda,\Lambda}(D^2v_k)+\beta|Dv_k|+\mu|Dv_k|^2\geq-L_U~~~\text{in}~~U
\end{cases}
\end{equation}
where $L_U>0$ is independent of $k.$ Applying the interior H\"older estimates in
\cite[Proposition 2.6]{nornberg2019c1alpha},
\[\|v_k\|_{C^\alpha(K)}\leq C'_K\]
for some $\alpha\in(0,1)$ and $C'_K>0,$ independent of $k.$ Now we are in position to apply the stability result for the viscosity solution. In order to do this let us start by observing that \eqref{eq:rescaled-problem} can be rewritten
as
\begin{equation}\label{eq:rescaled-stability-form}
-\mathcal F_k(D^2v_k,Dv_k,v_k,y)=f_k(y)~~\text{in}~~\Omega_k,
\end{equation}
where 
\begin{equation*}
\begin{cases}
&\mathcal{F}_k(X,p,z,y)
:={}-F(X,\rho_kp,\rho_k^2v_k(y),
x_k+\rho_ky)+F(0,0,\rho_k^2v_k(y),x_k+\rho_ky)+a_k(y)|p|^s,\\
&f_k(y):={}B_kv_k^r(y)+C_kv_k^{-q}(y)+D_k+F(0,0,\rho_k^2v_k(y),x_k+\rho_ky).
\end{cases}
\end{equation*}
Notice that $\mathcal{F}_k(X,p,z,y)$ satisfies all the hypothesis of \cite[Theorem 4]{Sirakov2010}. Let $B_{0}\Subset D$ be an arbitrary ball. By using \eqref{eq:local-positive-lower-bound} we find $v_{k},v\geq c_{B_{0}}$ in $\overline{B_{0}}.$ Furthermore, by using this lower estimate $(F0)$ and $(F1)$ we find 
\[f_k\longrightarrow f:=-Bv^r-Cv^{-q}-D\]
uniformly on $\overline{B_0}.$ Moreover, we can also show that \[\mathcal{F}_k(X,p,z,y)\to
\mathcal F(X,p,z,y):=G_{x_0}(X)-a_0|p|^s,\]
locally uniformly on $S^N\times\mathbb R^N
\times\mathbb R\times\mathcal D.$ Thus applying the stability result \cite[Theorem 4]{Sirakov2010} for viscosity solution we find 
\[
\mathcal F(D^2v,Dv,v,y)=f(y)\quad\text{in }B_0.
\]
Since $B_0\Subset\mathcal D$ is arbitrary,
we obtain
\begin{equation}\label{eq:common-limiting-equation}
-G_{x_0}(D^2v)+a_0|Dv|^s=Bv^r+Cv^{-q}+D\quad\text{in }\mathcal D.
\end{equation}
Now we consider the following cases depending on the location of $x_{0}.$
\begin{enumerate}
\item[(i)] Case $x_{0}\in \Omega$ in this case our limiting function $v$ satisfies the following 
\begin{equation}\label{eq:limit-interior-case}
\begin{cases}
-G_{x_0}(D^2v)+a_0|Dv|^s=Bv^r+Cv^{-q}+D
&\text{in }\mathbb R^N,\\
0<v\leq1&\text{in }\mathbb R^N,\\
v(0)=1.
\end{cases}
\end{equation}
\item[(ii)] In the case $x_{0}\in\partial\Omega$ and $\ell=+\infty$ again we get that the $v$ satisfies the following equation
\begin{equation}\label{eq:limit-boundary-infinite}
\begin{cases}
-G_{x_0}(D^2v)+a_0|Dv|^s=Bv^r+Cv^{-q}+D
&\text{in }\mathbb R^N,\\
0<v\leq1&\text{in }\mathbb R^N,\\
v(0)=1.
\end{cases}
\end{equation}
\item[(iii)] Let $x_0\in\partial\Omega$ and $0<\ell<+\infty.$ In this case limiting domain is 
\[\mathcal H_\ell=\{y\in\mathbb R^N:\ell+\nu(x_0)\cdot y>0\}.\]
Since $\ell>0$, we have $0\in\mathcal H_\ell.$ By taking
\[K_j:=\left\{y\in\overline{B_j(0)}:\ell+\nu(x_0)\cdot y\geq\frac1j\right\},\]
and applying the interior H\"older estimates in
\cite[Proposition 2.6]{nornberg2019c1alpha}
yield
\[
\|v_{k}\|_{C^\alpha(K_{j})}\leq A_{K_{j}}.
\]
Applying the Arzel\`a--Ascoli theorem successively on the nonempty sets $K_j$ and using a diagonal subsequence argument, we obtain $v\in C(\mathcal H_\ell)$ such that
\begin{equation}\label{eq:half-space-local-convergence}
v_k\longrightarrow v
\quad\text{locally uniformly in }\mathcal H_\ell.
\end{equation}
Consequently, by
\cite[Theorem 4]{Sirakov2010}, we obtain
\[
-G_{x_0}(D^2v)+a_0|Dv|^s=Bv^r+Cv^{-q}+D\quad\text{in }\mathcal H_\ell.\]
It remains to identify the boundary condition satisfied by $v.$ Note that for any $\epsilon\in(0,1),$ we can find an $h_{\epsilon}\in(0,\min{1,\delta_{0}})$ such that \eqref{bodlater} holds, that is,
\[
v_k(y)\leq\varepsilon+
\frac{2d_k(y)}{h_\varepsilon}
\]
whenever $0<d_k(y)<h_\varepsilon.$ Fix $y\in\mathcal H_\ell$ satisfying $0<\operatorname{dist}(y,\partial\mathcal H_\ell)
<h_\varepsilon.$ For all sufficiently large $k$,
$0<d_k(y)<h_\varepsilon$. Passing to the limit
in the preceding boundary estimate, we obtain
\[v(y)\leq\varepsilon+\frac{2}{h_\varepsilon}\operatorname{dist}(y,\partial\mathcal H_\ell).\]
Consequently, for every
$z\in\partial\mathcal H_\ell$,
\[0\leq\liminf_{\substack{y\to z\\y\in\mathcal H_\ell}}v(y)\leq
\limsup_{\substack{y\to z\\y\in\mathcal H_\ell}}v(y)
\leq\varepsilon.\]
Since $\varepsilon>0$ is arbitrary, we conclude
that $v$ extends continuously to
$\overline{\mathcal H_\ell}$ and
\[
v=0\quad\text{on }\partial\mathcal H_\ell.
\]
Thus, the limiting problem in this case is
\begin{equation}\label{eq:limit-boundary-finite}
\begin{cases}
-G_{x_0}(D^2v)+a_0|Dv|^s
=Bv^r+Cv^{-q}+D
&\text{in }\mathcal H_\ell,\\
0<v\leq1&\text{in }\mathcal H_\ell,\\
v=0&\text{on }\partial\mathcal H_\ell,\\
v(0)=1.
\end{cases}
\end{equation}
\end{enumerate}
Next we claim that $C,D$ appearing in all the limiting equations are $0.$\\
\textbf{Proof of claim:}~Suppose by contradiction that $c_*:=C+D>0.$ In view of $0\leq v\leq 1$ we find that 
\[-G_{x_0}(D^2v)+a_0|Dv|^s\geq c_*
\quad\text{in }\mathcal{D}.\]
Using the uniform ellipticity of $G_{x_0},$ 
$G_{x_0}(0)=0$ and $a_0t^s\leq\frac{c_*}{2}+\mu_*t^2$ for $1<s<2$ and $t\geq0,$ we find that $v$ satisfies  
\begin{equation}\label{eq:positive-forcing-inequality}
\mathcal{M}^-_{\lambda,\Lambda}(D^2v)-\mu_*|Dv|^2\leq-\frac{c_*}{2}\quad\text{in }\mathcal{D}.
\end{equation}
Let us consider
\[w:=\frac{1-e^{-m_*v}}{m_*}.\]
Then by choosing $m_*>0$ such that $m_*\lambda\geq\mu_*$
\begin{equation}\label{eq:transformed-limit-source}
\begin{cases}
-\mathcal{M}^-_{\lambda,\Lambda}(D^2w)
\geq \frac{c_*}{2}e^{-m_*}=c_{1}
\quad\text{in }\mathcal{D},\\
0<w\leq v\leq1
\quad\text{in }\mathcal{D}.
\end{cases}
\end{equation}
Since $\mathcal{D}$ is either the whole space or a half-space, it contains arbitrarily large balls. Thus, for every $R>0$, there exists $y_R\in\mathcal{D}$ such that $\overline{B_R(y_R)}\subset\mathcal{D}$
and consider 
\[\phi_R(y):=\frac{c_1}{4N\Lambda}
\left(R^2-|y-y_R|^2\right) ~\text{in}~ B_R(y_R).\]
By direct computation we find 
\begin{equation}
\begin{cases}
-\mathcal{M}^-_{\lambda,\Lambda}(D^2\phi_R)=\frac{c_1}{2}<c_1~~\text{in}~~B_{R}(y)\\
\phi_{R}=0\leq w~~\text{on}~~\partial B_{R}(y)
\end{cases}
\end{equation}
So by comparison principle we find  $1\geq w(y_R)\geq\phi_R(y_R)
=\frac{c_1}{4N\Lambda}R^2.$ Letting $R\to+\infty$, we arrive at a contradiction. As $B+C+D=1$ and $C=D=0$ we conclude that $B=1.$ Our next aim is to find the liming equation in each case and contradiction by Liouville type theorem.\\
By the definition of $B$ we find that $B_k=\frac{M_k^{r-1}}{S_k}\longrightarrow1.$ We also have information $S_{k}\to\infty$ it follows that $M_{k}\to\infty$ as $k\to\infty.$ We also notice that 
\begin{align*}
M_k^{s-1}S_k^{\frac{s}{2}-1}
&=M_k^{s-1}\left(\frac{M_k^{r-1}}{B_k}\right)^{\frac{s}{2}-1}\\
&=M_k^{\frac{s(r+1)}{2}-r}
B_k^{1-\frac{s}{2}}.
\end{align*}
Thus, in view of \eqref{eq:gradient-coefficient-limit} we obtain
\begin{equation}\label{eq:final-gradient-coefficient}
a_0=
\begin{cases}
0,&\displaystyle 1<s<\frac{2r}{r+1},\\
b(x_0),&\displaystyle s=\frac{2r}{r+1}.
\end{cases}
\end{equation}
By taking the above calculation into account we find the limiting equation in different cases are as follows \\
\textit{Case (i). $x_0\in\Omega:$}~ In this case, since $C=D=0$ and $B=1$,
the limiting problem \eqref{eq:limit-interior-case} reduces to
\begin{equation}\label{eq:reduced-interior-case}
\begin{cases}
-G_{x_0}(D^2v)+a_0|Dv|^s=v^r
&\text{in }\mathbb R^N,\\
0<v\leq1&\text{in }\mathbb R^N,\\
v(0)=1.
\end{cases}
\end{equation}
Thus, 
\begin{enumerate}
\item[i(a)]~If $1<s<2r/(r+1)$, then, by \eqref{eq:final-gradient-coefficient}, we have $a_0=0$. Consequently,
\[-G_{x_0}(D^2v)=v^r\quad\text{in }\mathbb R^N.\]
Since $1<r<r_*\leq r_{G_{x_0}}$, Theorem \ref{thm:whole-space-subcritical}
excludes the existence of such a bounded positive viscosity solution.
\item[i(b)]~On the other hand, if $s=2r/(r+1)$, then $a_0=b(x_0)$, and hence
\[-G_{x_0}(D^2v)+b(x_0)|Dv|^{\frac{2r}{r+1}}=v^r\quad\text{in }\mathbb R^N.
\]
Which again in view of $b(x_0)<b_{G_{x_0}}^*(r)$ contradicts Corollary \ref{cor:whole-space-critical}.
\end{enumerate}
\textit{Case (ii). $x_0\in\partial\Omega$ and $\ell=+\infty:$~} In this case, although $x_k\to x_0\in\partial\Omega,$ the limiting domain is again $\mathbb R^N$. Thus in this case the limiting problem \eqref{eq:limit-boundary-infinite} reduces to
\begin{equation}\label{eq:reduced-boundary-infinite}
\begin{cases}
-G_{x_0}(D^2v)+a_0|Dv|^s=v^r&\text{in }\mathbb R^N,\\
0<v\leq1&\text{in }\mathbb R^N,\\
v(0)=1.
\end{cases}
\end{equation}
Thus by \eqref{eq:final-gradient-coefficient}, the equation in
\eqref{eq:reduced-boundary-infinite} in this case takes the following form
\begin{enumerate}
\item[ii(a)] \[-G_{x_0}(D^2v)=v^r\quad\text{in }\mathbb R^N\]
if $1<s<2r/(r+1)$ and 
\item[ii(b)] \[-G_{x_0}(D^2v)+b(x_0)|Dv|^{\frac{2r}{r+1}}=v^r
\quad\text{in }\mathbb R^N\]
if $s=2r/(r+1).$
\end{enumerate}
Since the frozen operator $G_{x_0}(X)=F(X,0,0,x_0)$ satisfies {\rm(G0)}--{\rm(G3)} for every $x_0\in\overline\Omega.$ Now, in the subcritical
gradient-growth case, we obtain a contradiction to Theorem \ref{thm:whole-space-subcritical}, whereas in the critical gradient-growth case,
we obtain a contradiction to Corollary \ref{cor:whole-space-critical}. Thus, this case is also impossible.\\
\textit{Case (iii). $x_0\in\partial\Omega$
and $0<\ell<+\infty:$} In this case the limiting problem
\eqref{eq:limit-boundary-finite} reduces to
\begin{equation}\label{eq:reduced-boundary-finite}
\begin{cases}
-G_{x_0}(D^2v)+a_0|Dv|^s=v^r
&\text{in }\mathcal H_\ell,\\
0<v\leq1&\text{in }\mathcal H_\ell,\\
v=0&\text{on }\partial\mathcal H_\ell,\\
v(0)=1,
\end{cases}
\end{equation}
where $\mathcal H_\ell=\{y\in\mathbb R^N:y\cdot\nu(x_0)>-\ell\}.$
\begin{enumerate}
\item [iii(a)] Again in the case $1<s<2r/(r+1)$ the first equation in \eqref{eq:reduced-boundary-finite} reduces to 
\[-G_{x_0}(D^2v)=v^r\quad\text{in }\mathcal H_\ell.\]
\item[iii(b)] On the other hand if $s=2r/(r+1),$ then the first equation in \eqref{eq:reduced-boundary-finite} reduces to 
\[-G_{x_0}(D^2v)+b(x_0)|Dv|^{\frac{2r}{r+1}}=v^r\quad\text{in }\mathcal H_\ell.
\]
\end{enumerate}
In either case, the limiting problem is of the form \eqref{eq:reduced-boundary-finite} with $a_0\geq0.$ In order to apply the half-space nonexistence
result established in the preceding section, we transform $\mathcal H_\ell$ into the standard half-space $\mathbb R^N_+.$ For this purpose, choose an orthogonal matrix $Q$ such that $Qe_N=\nu(x_0)$ and define
\[V(z):=v(Qz-\ell\nu(x_0)),\qquad z\in\overline{\mathbb R^N_+}.\]

Since $(Qz-\ell\nu(x_0))\cdot\nu(x_0)=z_N-\ell,$ the transformation $z\longmapsto Qz-\ell\nu(x_0)$ maps $\mathbb R^N_+$ onto $\mathcal H_\ell$
and $\partial\mathbb R^N_+$ onto $\partial\mathcal H_\ell.$ By the orthogonal invariance of $G_{x_0}$ and the invariance of the Euclidean norm
under orthogonal transformations, we obtain that $V$ satisfies
\begin{equation}\label{eq:reduced-standard-half-space}
\begin{cases}
-G_{x_0}(D^2V)+a_0|DV|^s=V^r
&\text{in }\mathbb R^N_+,\\
0<V\leq1&\text{in }\mathbb R^N_+,\\
V=0&\text{on }\partial\mathbb R^N_+.
\end{cases}
\end{equation}
Moreover, $V(\ell e_N)=v(Q\ell e_N-\ell\nu(x_0))=v(0)=1.$ Since $\ell>0,$ the point $\ell e_N$ belongs to $\mathbb R^N_+$.
Thus, $V$ attains its global maximum at an interior point of $\mathbb R^N_+$. However, by Theorem
\ref{thm:half-space-monotonicity}, for every $t>0$, we have
\[V((\ell+t)e_N)>V(\ell e_N)=1,\]
which contradicts the fact that $V\leq1$ in $\mathbb R^N_+.$
\end{proof}
\section{Boundary estimates and global
\texorpdfstring{$C^{1,\alpha}$}{C1-alpha}
estimates for solutions of
\texorpdfstring{$(P_{\theta,\tau})$}{P(theta,tau)}}
\label{sec:boundary-compactness}

In this section, we investigate the boundary behaviour
and regularity of positive solutions of
\eqref{eq:auxiliary-problem}. In view of the uniform
a priori estimates established in the preceding
section, our main objective is to obtain estimates
that describe the precise rate at which positive
solutions vanish near the boundary. Since $0<q<1$, we first establish that positive
solutions are comparable to the distance function
near the boundary. These results are relied on the intuition that near the boundary singular term is dominating. Therefore, the idea of the proof is inspired by the the proof of Theorem 8\cite{felmer2012existence} and Theorem 4.2\cite{MallickVerma2025}, where authors established the similar estimate where for the equation without $u^{r}$ term.  In the case of Laplace operator without superlinear term these estimate has been established in \cite{gui1993regularity}. Combining these estimates with
the interior regularity theory for fully nonlinear
elliptic equations with natural growth in the gradient,
we subsequently derive uniform gradient estimates
and establish the compactness properties required
for the existence and multiplicity results.
\begin{theorem}\label{thm:boundary-behaviour}
Suppose that the assumptions of Theorem \ref{thm:uniform-apriori}
hold and let $d(x):=\operatorname{dist}(x,\partial\Omega)$.
There exist positive constants $c$ and $C$, independent of
$\theta$, $\tau$ and $u$, such that every positive continuous
viscosity solution $u$ of \eqref{eq:auxiliary-problem} satisfies
\begin{equation}\label{eq:two-sided-boundary-estimate}
c\theta^{\frac{1}{1+q}}d(x)\leq u(x)\leq Cd(x)
\quad\text{for every }x\in\Omega.
\end{equation}
Consequently, there exists a positive constant $C_1$,
independent of $\theta$, $\tau$ and $u$, such that
\begin{equation}\label{eq:singular-source-estimate}
\theta u^{-q}+u^r+\tau\leq C_1d(x)^{-q}
\quad\text{in }\Omega.
\end{equation}
\end{theorem}
\begin{proof}
As the domain under consideration is $C^{2}.$ So there exists $\delta_0>0$ such that the distance function $d$ belongs to $C^2(\overline{\Omega_{\delta_0}})$,
where $\Omega_{\delta_0}:=\{x\in\Omega:0<d(x)<\delta_0\}.$ Moreover,
\[|Dd(x)|=1,\qquad D^2d(x)Dd(x)=0\quad\text{in }\Omega_{\delta_0}.\]
In particular, there exists $K_0>0$ such that
\[\|D^2d(x)\|\leq K_0\quad\text{in }\Omega_{\delta_0}.\]
We first prove the upper estimate. Fix
$0<\delta<\min\{\delta_0,1\}$, to be chosen
sufficiently small later, and define
\[
\psi(t)=t-\frac{t^{2-q}}{2(2-q)\delta^{1-q}},\qquad 0\leq t\leq\delta.\]
Since $0<q<1$, we have
\begin{equation*}
\begin{cases}
&\psi'(t)=1-\frac{t^{1-q}}{2\delta^{1-q}},\\
&\psi''(t)=-\frac{1-q}{2\delta^{1-q}}t^{-q}.
\end{cases}
\end{equation*}
Consequently,
\begin{equation}\label{eq:psi-boundary-properties}
\frac{t}{2}\leq\psi(t)\leq t,\qquad\frac12\leq\psi'(t)\leq1,\qquad 0<t\leq\delta.
\end{equation}
For $A>0$, consider $W(x):=A\psi(d(x))$ for $x\in\overline{\Omega}_\delta.$
Clearly, $W=0\quad\text{on }\partial\Omega$ and by \eqref{eq:psi-boundary-properties},
\begin{equation}\label{eq:W-boundary-comparability}
\frac{A}{2}d(x)\leq W(x)\leq Ad(x)
\quad\text{in }\Omega_\delta.
\end{equation}
Our objective is to show that $u(x)\leq W(x)$ for some positive $\delta$ and sufficiently large $A.$ We proceed by observing that 
\begin{equation}\label{eq:W-Pucci-bound}
\begin{cases}
\mathcal{M}^+(D^2W)
&\leq
A\mathcal{M}^+
\big(\psi''(d)Dd\otimes Dd\big)
+A\psi'(d)\mathcal{M}^+(D^2d)\\
&=
A\lambda\psi''(d)
+A\psi'(d)\mathcal{M}^+(D^2d)\leq
-\frac{A\lambda(1-q)}{2\delta^{1-q}}d^{-q}+AK_1,
\end{cases}
\end{equation}
where $K_1>0$ depends only on $N,\lambda,\Lambda$ and the geometry of
$\Omega.$ Moreover, by choosing $\delta$ sufficiently small such that 
for $d(x)\leq\delta$ we have
\[K_1+\gamma\leq\frac{\lambda(1-q)}
{4\delta^{1-q}}d(x)^{-q}~~\text{for}~~x\in\Omega_{\delta}.\]
Combining this inequality with \eqref{eq:W-Pucci-bound} and the fact that $|DW|\leq A$ in $\Omega_{\delta},$ we get
\begin{equation}\label{eq:W-differential-bound}
-\mathcal{M}^+(D^2W)-\gamma|DW|\geq\frac{A\lambda(1-q)}{4\delta^{1-q}}d^{-q}
\quad\text{in}~~\Omega_\delta.
\end{equation}
We now choose $A\geq a$ sufficiently large such that
\begin{equation}\label{eq:choice-A-strict-boundary}
\begin{cases}
&\frac{A\delta}{2}\geq M,\\
&\text{and}\\
&\frac{A\lambda(1-q)}
{4\delta^{1-q}}>M\left(\frac{2}{A}\right)^q+\big(M^r+M+\gamma M\big)\delta^q.
\end{cases}
\end{equation}
It follows from
\eqref{eq:W-differential-bound} and
\eqref{eq:choice-A-strict-boundary} that
\begin{align}
-\mathcal{M}^+(D^2W)-\gamma|DW|-\gamma M&>
M\left(\frac{2}{A}\right)^qd^{-q}+M^r+M\notag\\
&\quad\geq\theta W^{-q}+M^r+\tau\quad\text{in }\Omega_\delta,\label{eq:strict-upper-barrier}
\end{align}
where, in the last inequality, we have used
\eqref{eq:W-boundary-comparability} and $\tau\leq M.$ We also have $u\leq W$ on $\partial\Omega_{\delta}.$ Also notice that $W\in C^{2}(\overline{\Omega}_{\delta})$ so we can use the comparison principle to get $u\leq W$ in $\Omega_{\delta}.$ Here in the comparison principle one is viscosity subsolution $u$ and other classical supersolution. Now for $x\in\Omega\setminus \Omega_{\delta}$ so by using the boundedness of $u$ we find
\[u(x)\leq \frac{M}{\delta}d(x)\]
Thus we get $u(x)\leq Cd(x)$ with $C=\max\{A,\frac{M}{\delta}\}.$\\
The lower estimate is immediate if $\theta=0.$ So without loss of generality we can assume that $\theta>0$ and set $a=1/(1+q).$
If $\theta=0$, the lower bound is immediate. Assume $\theta>0$
and set $a:=1/(1+q)$. Since $\Omega$ is a bounded $C^2$ domain,
there exists a function $\zeta\in C^2(\overline{\Omega})$ satisfying
\begin{equation}\label{eq:defining-function-comparability}
\begin{cases}
&\zeta>0\quad\text{in }\Omega,,\\
&\zeta=0\quad\text{on }\partial\Omega,\\
&c_0d(x)\leq\zeta(x)\leq C_0d(x)\quad\text{in }\Omega.
\end{cases}
\end{equation}
Let us consider the function $V(x)=t\zeta$ where $t=\varepsilon\theta^{a}.$ Now using the structure conditions on $F$ we find 
\begin{equation}\label{rewritten}
\begin{cases}
-F(D^2V,DV,u,x)+b(x)|DV|^s&\leq-\mathcal M^-(D^2V)+\gamma(|DV|+u)
+\|b\|_{L^\infty(\Omega)}|DV|^s\\
&\quad\leq tK_2+t^sK_3\leq \leq\theta^a\bigl(\varepsilon \tilde{K}+
\varepsilon^s M^{a(s-1)}\tilde{K}_{1}\bigr),
\end{cases}
\end{equation}
where $\tilde{K}=\|\mathcal{M}^-(D^2\zeta)\|_{L^\infty(\Omega)}+\gamma(\|D\zeta\|_{L^\infty(\Omega)}+\|\zeta\|_{L^\infty(\Omega)})$ and $\tilde{K}_{1}=\|b\|_{L^{\infty}(\Omega)}\|D\zeta\|_{L^\infty(\Omega)}^{s}.$
Now we choose $\epsilon\in(0,1)$ sufficiently small such that \[\bigl(\varepsilon \tilde{K}+
\varepsilon^s M^{a(s-1)}\tilde{K}_{1}\bigr)\leq(\varepsilon\|\zeta\|_{L^{\infty}})^{-q}.\]
Since $s>1,\theta\leq M$ and $1-aq=a,$ we find that \eqref{rewritten} can be rewritten as follows 
\begin{equation}\label{rewritten1}
    -F(D^2V,DV,u,x)+b(x)|DV|^s<\theta(t\|\zeta\|_{L^{\infty}(\Omega)})^{-q}.
\end{equation}
Now again by comparison between the viscosity solution and classical solution $V$
we get $u\geq V.$ Thus 
\begin{equation}\label{eq:lower-boundary-estimate}
u(x)\geq\varepsilon\theta^a\zeta(x)
\geq c\theta^a d(x),
\end{equation}
where $c=\varepsilon c_0.$ Finally, for $\theta>0,$ \eqref{eq:lower-boundary-estimate} implies that 
\[\theta u(x)^{-q}\leq c^{-q}\theta^{1-aq}d(x)^{-q}\leq c^{-q}M^a d(x)^{-q}.
\]
Notice that this bound is trivial for $\theta=0.$ As $u^r+\tau\leq M^r+M$ and $d(x)\leq\operatorname{diam}(\Omega)$,
we obtain \eqref{eq:singular-source-estimate} with $C_1:=c^{-q}M^a+(M^r+M)\operatorname{diam}(\Omega)^q.$
\end{proof}
The preceding theorem provides precise information
on the behaviour of positive solutions near the
boundary. In particular, for $\theta\geq\theta_0>0$,
the singular term $\theta u^{-q}$ is controlled
by a constant multiple of $d(x)^{-q}$.
Although this term may not belong to $L^p(\Omega)$
for any $p>N$, the restriction $0<q<1$ allows us
to control the singularity by means of a suitable
rescaling around interior points. Combining this
observation with the interior $C^{1,\alpha}$
estimates for fully nonlinear elliptic equations
with natural growth in the gradient, we next
establish a uniform global gradient estimate. The proof of these results are again inspired from \cite{MallickVerma2025,felmer2012existence}.
\subsection{Uniform gradient estimates}
\label{subsec:gradient-estimates}
\begin{theorem}\label{thm:uniform-gradient-estimate}
Suppose that the assumptions of Theorem
\ref{thm:uniform-apriori} hold. Let $\theta_0>0$.
Then there exist constants $\alpha\in(0,1)$ and
$C>0$, independent of $\theta$, $\tau$ and $u$,
such that every positive continuous viscosity
solution $u$ of \eqref{eq:auxiliary-problem}
with $\theta\geq\theta_0$ belongs to $C^{1,\alpha}_{\mathrm{loc}}(\Omega)
\cap W^{1,\infty}(\Omega)$ and satisfies
\begin{equation}\label{eq:uniform-global-gradient}
\|Du\|_{L^\infty(\Omega)}\leq C.
\end{equation}
In particular, for every $\Omega'\Subset\Omega$,
there exists a constant $C_{\Omega'}>0$,
independent of $\theta$, $\tau$ and $u$, such that
\begin{equation}\label{eq:local-C1alpha-estimate}
\|u\|_{C^{1,\alpha}(\Omega')}\leq C_{\Omega'}.
\end{equation}
The constants may depend on $\theta_0$ and the
structural data of the problem.
\end{theorem}
\begin{proof}
By Theorem \ref{thm:uniform-apriori}, there exists
a constant $M\geq1$, independent of $\theta$,
$\tau$ and $u$, such that
\begin{equation}\label{eq:uniform-bound-gradient}
\|u\|_{L^\infty(\Omega)}+\theta+\tau\leq M.
\end{equation}
Moreover, since $\theta\geq\theta_0>0$, Theorem \ref{thm:boundary-behaviour} implies that there exist constants $c_1,c_2>0,$ independent of $\theta$, $\tau$ and $u$,
such that
\begin{equation}\label{eq:boundary-estimate-gradient}
c_1d(x)\leq u(x)\leq c_2d(x)
\quad\text{for every }x\in\Omega.
\end{equation}
If we take $f(x)=\theta u^{-q} + u^r + \tau.$ So for any $\Omega^{\prime}\Subset\Omega$ we find $f\in L^{\infty}(\Omega^{\prime}),$ therefore Theorem 1.1\cite{nornberg2019c1alpha} implies that $u\in C^{1,\alpha}_{\text{loc}}(\Omega).$ Our next task is to get the gradient estimate. Fix an arbitrary point $x_{0}\in\Omega$ and set $\rho:=\frac{d(x_0)}{2}.$ Consider the rescaled solution 
\[
v(y):=\frac{u(x_0+\rho y)}{\rho},\qquad y\in B_1.
\]
Observe that 
\begin{equation}\label{eq:gradient-rescaled-problem}
\left\{
\begin{aligned}
&-F(D^2v,\rho Dv,\rho^2v,x_0+\rho y)+\rho b(x_0+\rho y)|Dv|^s=
\theta\rho^{1-q}v^{-q}+\rho^{r+1}v^r+\rho\tau\quad\text{in }B_1\\
&c_1\leq v(y)\leq3c_2
\quad\text{for every }y\in B_1,
\end{aligned}
\right.
\end{equation}
where second inequality is a consequence of \eqref{eq:two-sided-boundary-estimate}. It is important to notice that the family of operators defined by $\mathscr{F}_{\rho,x_0}(X,p,z,y)
:=
F(X,\rho p,\rho^2z,x_0+\rho y)
-\rho b(x_0+\rho y)|p|^s,$ then it satisfies all the conditions of Theorem 1.1\cite{nornberg2019c1alpha}. Furthermore in view of $\tau,\theta\leq M,$ $0<q<1$ and $0<\rho<\max\{1,\text{diam}(\Omega)\}$ we find that
\[\|v\|_{L^\infty(B_1)}+\|f_{\rho,x_0}\|_{L^{p_*}(B_1)}\leq C_1,
\]
where $f_{\rho,x_0}(y):=
\theta\rho^{1-q}v(y)^{-q}
+\rho^{r+1}v(y)^r+\rho\tau$ and $C_1>0$ is independent of $x_0,$ $\rho,$ $\theta,$ $\tau$ and $u.$ Thus, applying the interior $C^{1,\alpha}$
estimate of \cite[Theorem 1.1]{nornberg2019c1alpha} we get 
\begin{equation}\label{eq:uniform-rescaled-C1alpha}
\|v\|_{C^{1,\alpha}(B_{1/2})}\leq C_2
\end{equation}
for some $\alpha\in(0,1)$ and $C_2>0$, independent of $x_0$, $\rho$, $\theta$, $\tau$ and $u.$ Now, we get 
\[|Du(x_0)|=|Dv(0)|\leq C_2,\]
which implies \eqref{eq:uniform-global-gradient} as $x_{0}$ is an arbitrary point. In fact we can also get local $C^{1,\alpha}$ estimate also as follows. Let $\Omega^{\prime}\Subset\Omega$ and $d_{0}=\text{dist}(\Omega^{\prime},\partial\Omega)>0.$ By using the interior estimate we get for $x_{1},x_{2}\in\Omega^{\prime}$ with $0<|x_{1}-x_{2}|<\frac{d_{0}}{4}$ we get 
\[\frac{|Du(x)-Du(z)|}{|x-z|^\alpha}\leq 2^\alpha C_2d_0^{-\alpha}.\]
On the other hand when $|x_{1}-x_{2}|>\frac{d_{0}}{4},$ by using the uniform gradient bound we get  
\[\frac{|Du(x)-Du(z)|}{|x-z|^\alpha}
\leq2C_2\left(\frac{4}{d_0}\right)^\alpha.
\]
Combining both the cases we get the local $C^{1,\alpha}$ estimate.
\end{proof}
\begin{corollary}\label{cor:local-compactness-solutions}
Suppose that the assumptions of Theorem
\ref{thm:uniform-gradient-estimate} hold.
Let $\theta_0>0$ and let $\{u_k\}$ be a
sequence of positive solutions of
\eqref{eq:auxiliary-problem}, corresponding
to parameters $\theta_k\geq\theta_0$ and
$\tau_k\geq0.$ Then there exist a subsequence, still denoted
by $\{u_k\}$, a function $u\in C(\overline{\Omega})
\cap C^{1,\alpha}_{\mathrm{loc}}(\Omega)
\cap W^{1,\infty}(\Omega),$ and parameters $\theta\geq\theta_0$ and
$\tau\geq0$, such that $\theta_k\to\theta,$
$\tau_k\to\tau,$ and $u_k\to u$ uniformly as well as in $C^{1,\beta}_{\mathrm{loc}}(\Omega)$  for every $\beta\in(0,\alpha).$ Moreover, there exist constants $c_1,c_2>0$ such that
\[c_1d(x)\leq u(x)\leq c_2d(x)\quad\text{in }\Omega.\]
\end{corollary}
\begin{proof}
It is a simple consequence of global gradient estimate and Local $C^{1,\alpha}$ estimate as well as compact embedding of $C^{1,\alpha}\subset C^{1,\beta}$ for $\beta\in(0,\alpha).$
\end{proof}
The preceding theorem provides uniform control
of the gradient of positive solutions of
\eqref{eq:auxiliary-problem}. In particular,
the gradient absorption term is now uniformly
bounded, whereas the singular term satisfies $\theta u^{-q}\leq Cd(x)^{-q}$
for $\theta\geq\theta_0>0.$ These estimates allow us to regard the equation
locally as a uniformly elliptic equation with
bounded lower-order terms. In view of the
convexity of the operator with respect to the
Hessian variable, we next investigate the local
$W^{2,p}$ regularity of positive solutions.
Subsequently, we address the boundary regularity
and compactness properties required for the
existence and multiplicity arguments.
\subsection{Global\texorpdfstring{$C^{1,\alpha}$}{C1-alpha} estimate}
The proof is inspired by \cite{felmer2012existence,MallickVerma2025}. We adapt the boundary oscillation method to the singular problem in a curved domain, without flattening the boundary. Write $d(x)=\operatorname{dist}(x,\partial\Omega)$, and let $\nu(z)$ denote the inward unit normal. Set
\[
D_R(z)=\Omega\cap B_R(z),\qquad E_R(z)=B_{R/8}(z+R\nu(z)/2).
\]
In this subsection, we establish a boundary weak
Harnack inequality for nonnegative supersolutions
of uniformly elliptic inequalities with a singular
right-hand side. Our proof relies only on the interior weak Harnack
inequality and a suitable barrier constructed in
curved cylinders defined by the distance function. In particular, we do not
need to flatten the boundary.
\begin{lemma}\label{lem:singular-boundary-whi}
Let $\Omega$ be a bounded domain of class $C^2$,
$0<q<1$, and $B,\mu,K_0\ge0$. There exist constants $\chi\in(0,1/4)$, $R_0>0$, $p_0>0$ and $C>0$,
depending only on the structural constants, $q$, $B$, $\mu$, $K_0$ and $\Omega$, such that the following
assertion holds. Suppose that $z\in\partial\Omega$,
$0<R\le R_0$, and $w\in C(\overline{D_{2R}(z)})$ satisfies $0\le w\le K_0$ and is a
viscosity supersolution of
\begin{equation}\label{eq:boundary-whi-extremal}
\mathcal M_{\lambda,\Lambda}^-(D^2w)-B|Dw|-\mu|Dw|^2\le Hd(x)^{-q}\quad\text{in }D_{2R}(z),
\end{equation}
where $H\ge0.$ Then
\begin{equation}\label{eq:singular-boundary-whi}
\left(\fint_{E_R(z)}\left(\frac{w}{d}\right)^{p_0}\,dx
\right)^{1/p_0}\le C\left(
\inf_{D_{\chi R}(z)}\frac{w}{d}+HR^{1-q}
\right).
\end{equation}
\end{lemma}
\begin{proof}
Consider the function $U=\frac{1-e^{-kw}}{k}.$ It is easy to see that for $k=\max\{1,\mu/\lambda\},$ $U$ satisfies the following
\begin{equation}\label{eq1:half-space-problem}
\left\{
\begin{aligned}
&e^{-kK_0}w\le U\le w,\\
&\mathcal M^-(D^2U)-B|DU|\le Hd^{-q}~~\text{in }D_{2R}(z),
\end{aligned}
\right.
\end{equation}
By the uniform interior sphere condition and the regularity of the distance function, we may choose $R_0>0$ sufficiently small so that all the geometric
constructions below are valid uniformly with respect to $z\in\partial\Omega.$ By setting 
$x_R=z+\frac R2\nu(z)$ and  $E_R=B_{R/8}(x_R),$ we also find 
\begin{equation}\label{dl1}
\frac R4\le d(x)\le\frac{3R}{4}\quad\text{in }B_{R/4}(x_R).
\end{equation}
Applying the interior weak Harnack inequality Theorem \eqref{weakh}
to \eqref{eq1:half-space-problem},
we obtain
\begin{align*}
\left(\fint_{E_R}v^{p_0}\,dx\right)^{1/p_0}
&\le C\left(
\inf_{E_R}v
+R\|Hd^{-q}\|_{L^N(B_{R/4}(x_R))}
\right)\le C\left(
\inf_{E_R}v+HR^{2-q}
\right),
\end{align*}
where we have used \eqref{dl1}. By setting
\[
A_R:=\left(\fint_{E_R}
\left(\frac{v}{d}\right)^{p_0}\,dx
\right)^{1/p_0}.
\]
Since $d\geq R/4$ in $E_R$, we deduce that above inequality can be rewritten as follows:
\begin{equation}\label{eq:boundary-whi-interior-lower}
\inf_{E_R}v\geq cRA_R-CHR^{2-q}.
\end{equation}
Let $\zeta\in\partial\Omega\cap B_{R/2}(z)$ and set $y_\zeta=\zeta+\frac{R}{2}\nu(\zeta),$ where $\nu(\zeta)$ is the interior unit normal vector. For $R_0$ sufficiently small, the interior
tangent ball satisfies $B_a(y_\zeta)\subset D_{2R}(z).$ By using the chain of ball argument we can prove 
\begin{equation}\label{eq:boundary-whi-propagation}
\inf_{\overline{B_{a/2}(y_\zeta)}}v
\ge c_0RA_R-C_0HR^{2-q},
\end{equation}
with $c_0,C_0>0$ are independent of $R,z$ and $\zeta.$ Indeed, the points $x_R$ and $y_\zeta$ can be joined by a path of length at most $CR$
contained in the region 
\[\{x\in D_{2R}(z):d(x)\ge cR\}.\]
The number of balls in the chain is bounded independently of $R$.
Applying the interior weak Harnack inequality successively along this chain, and using the overlap of consecutive balls, we propagate
\eqref{eq:boundary-whi-interior-lower} to obtain \eqref{eq:boundary-whi-propagation}. At each application, the contribution of the
right-hand side is bounded by $CHR^{2-q}$.\\
Next step is to construct the appropriate cylinder and auxiliary subsolution. In order to discuss the construction of cylinder we take the ideas from Chapter 3\cite{Han2016}. Fix $\zeta\in\partial\Omega$ and let $\nu(\zeta)$ denote the inward unit normal at $\zeta.$ Then for every $x$ close to $\zeta$ we write 
\[x-\zeta=X+\xi\nu(\zeta),\]
where $X$ is the tangential and $\xi$ are the normal component of $x-\zeta.$ Moreover, the map is 
\[\Phi_\zeta(x)=\big(\Pi(x-\zeta),\widetilde d(x)\big).\]
is invertible and local diffeomorphism. By compactness of $\partial\Omega$ and the uniform $C^2$ bounds for the signed distance
function, the coordinate neighborhoods and the Lipschitz bounds for the inverse maps can be chosen uniformly with respect to $\zeta.$
Choose $0<\delta<1/4$, to be fixed below
depending only on the structural constants,
and set $h=\delta R$ and $r=\frac{\sqrt{\delta}R}{8}.$ In the above coordinate neighborhood, define
\[
Q=\left\{x:\ |X|<r,\quad 0<d(x)<h\right\},\]
where $X$ is the tangential component of $x-\zeta.$ The local invertibility of $\Phi_\zeta$
ensures that $Q$ is the inverse image of the
ordinary cylinder $Q.$ In particular, the boundary of $Q$ consists of
the bottom, lateral boundary and top, given respectively by
\[\Gamma_0=\{t=0,\ |X|\leq r\},~\Gamma_L=\{|X|=r,\ 0\leq t\leq h\},
\Gamma_h=\{t=h,\ |X|\leq r\}.\]
The inverse map is uniformly Lipschitz on a sufficiently small coordinate box, so $|x-\zeta|\le C(|X|+t)\le CR$ on $\overline Q$. Writing $x=\zeta+X+\xi\nu(\zeta)$, Taylor's formula gives $t=\xi+O(|x-\zeta|^2)$, hence $\xi=t+O(R^2)$ uniformly. In particular, for small $R_0$, $Q\subset D_{2R}(z)$, since $|\zeta-z|<R/2$ and $|x-\zeta|\le r+h+CR^2$.
On $\Gamma_h$ we have
\begin{align*}
|x-y_\zeta|^2&=|X|^2+(\xi-R/2)^2\le \delta R^2/64+(\delta R-R/2)^2+CR^3.
\end{align*}
After fixing $\delta$ and decreasing $R_0$, the $CR^3$ error is smaller than this difference. Thus $\Gamma_h\subset B_{(1-\delta)R/2}(y_\zeta)$. The larger concentric ball $B_{(1-\delta/2)R/2}(y_\zeta)$ lies in the tangent ball and has $d\ge\delta R/4$, by the Lipschitz property of $d.$ Furthermore in view of \eqref{eq:boundary-whi-propagation}, we have 
\[\inf_{\Gamma_h}v\ge c_\delta RA_R-C_\delta HR^{2-q}.\]
Define $\ell=\inf_{\Gamma_h}v/h\ge0$. In particular $v\ge\ell h$ on $\Gamma_h.$\\
Inspired by Proposition 5.2 \cite{MallickVerma2025}, define
\[
W=\ell t\left(1-\frac{|X|^2}{r^2}+\frac{t^{1-q}-h^{1-q}}{2h^{1-q}}\right).
\]
It is easy to verify that 
\begin{align*}
&DW=\ell[(\phi+f')Dd+tD\phi],\\
&D^2W=\ell[f''Dd\otimes Dd+(\phi+f')D^2d+Dd\otimes D\phi+D\phi\otimes Dd+tD^2\phi],\\
&\mathcal M^-(D^2W)-B|DW|\geq \ell\left[c_*h^{q-1}t^{-q}-C(1+r^{-1}+h/r^2+B(1+h/r))\right],
\end{align*}
where $\phi=1-|X|^2/r^2$ and $f(t)=\frac{t^{2-q}-h^{1-q}t}{2h^{1-q}}$ and $c_*=\lambda(2-q)(1-q)/2.$ Since $t\le h$, $h^{q-1}t^{-q}\ge h^{-1}$.
First choose $\delta$ small enough to make the terms involving $\sqrt\delta$ and $\delta$ at most $c_*/4$. Then decrease $R_0$ so that the remaining terms are at most $c_*/4$. These choices do not depend on $\ell$ or $H$. We obtain
\begin{equation}\label{eq:curved-W-lower}
\mathcal M_{\lambda,\Lambda}^-(D^2W)-B|DW|\ge (c_*/2)\ell h^{q-1}d^{-q}.
\end{equation}
To compare $W$ directly with $v$, the preceding bound would suffice if $(c_*/2)\ell h^{q-1}>H$. However, $\ell$ depends on the supersolution and on the height of the cylinder, and may be arbitrarily small. In particular, choosing $h$ small does not by itself guarantee this inequality uniformly. In order to get it let us define 
\[Z(x)=P(d(x)),\]
where $P(t)=2h^{1-q}t-t^{2-q}$ for $0\le t\le h.$ Thus $P$ is nonnegative and concave. Subtracting it lowers the barrier while introducing positive curvature. Moreover, by decreasing $R_{0}$ further if necessary we get
\begin{equation}\label{eq:curved-P-lower}
-\mathcal M^+(D^2P(d))-B|DP(d)|\ge c_*d^{-q}.
\end{equation}
This estimate is independent of $\ell$. Fix $K>1/c_*$ and define $V=W-KHP(d)$.  Notice that $KH\ge0,$ also it is important to notice that 
\begin{align*}
\mathcal M_{\lambda,\Lambda}^-(D^2V)-B|DV|&\ge\mathcal L^-[W]+KH[-\mathcal M^+(D^2P(d))-B|DP(d)|]\\
&\ge[(c_*/2)\ell h^{q-1}+KHc_*]d^{-q}.
\end{align*}
Since $Kc_*>1$, this implies
\[\mathcal M_{\lambda,\Lambda}^-(D^2V)-B|DV|>Hd^{-q},\]
whenever $\ell+H>0.$ If $\ell=H=0,$ then $V=0\le v$ directly. We also have 
\begin{enumerate}
\item On $\Gamma_0$, $t=0$ and hence $W=P=0$.
\item{}On $\Gamma_0$, $t=0$ and hence $W=P=0$. Thus $V=0\le v$. On $\Gamma_L$, $|X|=r$, so
\[
W=\ell t\frac{t^{1-q}-h^{1-q}}{2h^{1-q}}\le0.\]
Since $P\ge0$, we obtain $V\le W\le0\le v$.
\item{}On $\Gamma_h$, $t=h$, and
\[W=\ell h(1-|X|^2/r^2)\le\ell h\le v.\]
\end{enumerate}
Again $P(h)=h^{2-q}\ge0$ implies $V\le W\le v$. Consequently $V\le v$ on all of $\partial Q.$ Thus $V\le v$ throughout $Q$.\\
Dividing $v\ge V$ by $t=d(x)>0$ gives
\[
\frac vd\ge\ell\left(1-\frac{|X|^2}{r^2}+\frac{t^{1-q}-h^{1-q}}{2h^{1-q}}\right)-KH(2h^{1-q}-t^{1-q}).
\]
For $|X|\le r/2$, the first two tangential terms give at least $3/4$, while the singular fraction is at least $-1/2$. Hence
\[
\frac vd\ge\frac\ell4-2KHh^{1-q}\ge\frac\ell4-CHR^{1-q}.
\]
In particular, this holds at $x=\zeta+t\nu(\zeta)$ for every $0<t<h$, where $X=0$. The lower bound for the top obtained in part (a) implies $\ell\ge c_\delta A_R-C_\delta HR^{1-q}$, after division by $h=\delta R$. Therefore
\[
\frac{v(\zeta+t\nu(\zeta))}{t}\ge c_\delta A_R-C_\delta HR^{1-q},\qquad 0<t<h.
\]
All constants are uniform in the supersolution, since $\delta$ and $R_0$ were fixed independently of $\ell,H.$ This is the required lower bound along the inward normal. On the normal segment $x=\zeta+t\nu(\zeta)$, $0<t<h$, we have $X=0$ and $d(x)=t.$ Consequently $W/t\ge\ell/2$ and $P(t)/t\le2h^{1-q}$. Thus
\[
\frac{v(x)}{d(x)}\ge\ell/2-2KHh^{1-q}\ge c_\delta A_R-C_\delta HR^{1-q}.
\]
Put $\chi=\delta/2$. For $x\in D_{\chi R}(z)$ its nearest boundary point $\zeta$ satisfies $|\zeta-z|\le2\chi R<R/2$ and $d(x)<h$. The preceding estimate applies, giving
\[
A_R\le C\left(\inf_{D_{\chi R}(z)}v/d+HR^{1-q}\right).
\]
Finally, by \eqref{eq1:half-space-problem}, the left-hand side for $w$ is at most $e^{kK_0}$ times that for $v,$ whereas $\inf v/d\le\inf w/d$. This proves \eqref{eq:singular-boundary-whi} with a uniform constant.
\end{proof}
\begin{lemma}\label{lem:distance-quotient-holder}
Let $\Omega$ be a bounded domain of class $C^2$ and let $0<q<1$, $B,\mu,H\ge0.$ Suppose that $u\in C(\overline\Omega)$ satisfies
and the extremal inequalities
\begin{equation}\label{eq:quotient-extremal}
\begin{cases}
&\mathcal M^-(D^2u)-B|Du|-\mu|Du|^2\le Hd^{-q}~~\text{in}~~\Omega,\\
&\mathcal M^+(D^2u)+B|Du|+\mu|Du|^2\ge-Hd^{-q}~~\text{in}~~\Omega\\
&u=0~~\text{in}~~\Omega\\
&0\le u(x)\le Kd(x)\quad\text{in }\Omega.
\end{cases}
\end{equation}
Then there exist $\sigma\in(0,1-q)$ and $C>0$ such that
\begin{equation}\label{eq:quotient-oscillation}
\operatorname{osc}_{D_R(z)}
\left(\frac ud\right)\le CR^\sigma
\end{equation}
for every $z\in\partial\Omega$ and $0<R\le R_0.$ In particular, there exists a function
$a\in C^{0,\sigma}(\partial\Omega)$ such that
\begin{equation}\label{eq:weighted-boundary-expansion}
\left|\frac{u(x)}{d(x)}-a(z)\right|
\le C|x-z|^\sigma
\end{equation}
whenever $z\in\partial\Omega$ and
$x\in D_{R_0}(z)$.
\end{lemma}
\begin{proof}
Fix $z\in\partial\Omega$ and define $M(R)=\sup_{D_R(z)}\frac ud,$ $m(R)=\inf_{D_R(z)}\frac ud.$ Set
\[\omega(R)=M(R)-m(R).\]
By the assumed boundary estimate, $0\le m(R)\le M(R)\le K.$ For $R>0$ sufficiently small, consider
\[w_1=M(2R)d-u,\qquad w_2=u-m(2R)d~~\text{in}~~D_{2R}(z).\]
By the definitions of $M(2R)$ and $m(2R)$, we get $w_1,w_2\ge0$ in $D_{2R}(z).$ Moreover, by using $C^{2}$ regularity of the distance function in a tubular neighborhood of the boundary and 
\[|Dd|=1,\qquad |D^2d|\le C_\Omega,\]
we find
\begin{equation}\label{eq:oscillation-difference-inequality}
\mathcal M^-(D^2w_i)-B|Dw_i|-2\mu|Dw_i|^2\le H_1d^{-q},
\end{equation}
for $i=1,2.$ Applying Lemma~\ref{lem:singular-boundary-whi}
to $w_1$ and $w_2$, respectively, gives
\begin{align*}
&\left(
\fint_{E_R}
\left(M(2R)-\frac ud\right)^{p_0}dx
\right)^{1/p_0}\le C\left(M(2R)-M(\chi R)+H_1R^{1-q}\right)
\end{align*}
and
\begin{align*}
&\left(
\fint_{E_R}
\left(\frac ud-m(2R)\right)^{p_0}\,dx
\right)^{1/p_0}\le C\left(m(\chi R)-m(2R)+H_1R^{1-q}
\right).
\end{align*}
On the other hand,
\[\left(M(2R)-\frac ud\right)+\left(\frac ud-m(2R)\right)=\omega(2R).\]

Using the triangle inequality when $p_0\ge1$
and the corresponding quasi-triangle inequality
when $0<p_0<1$, we obtain
\begin{align*}
\omega(2R)
&\le C\big(
M(2R)-M(\chi R)+
m(\chi R)-m(2R)+H_1R^{1-q}
\big)\\&=C\left(
\omega(2R)-\omega(\chi R)+H_1R^{1-q}\right).
\end{align*}

Taking $C>1$, we conclude that
\begin{equation}\label{eq:quotient-oscillation-reduction}
\omega(\chi R)
\le\eta\omega(2R)+CR^{1-q},
\end{equation}
where $\eta=1-\frac1C\in(0,1).$ Replacing $2R$ by $r$, we obtain
\[\omega(\chi r/2)\le\eta\omega(r)+Cr^{1-q}.\]
Choose $0<\sigma<\min\left\{1-q,\frac{\log(1/\eta)}{\log(2/\chi)}\right\}.$ Then $(2/\chi)^\sigma\eta<1.$ Let $r_j=(2/\chi)^{-j}R_0$ and set $A_j=\frac{\omega(r_j)}{r_j^\sigma}.$
The preceding oscillation inequality gives
\begin{align*}
A_{j+1}&\le(2/\chi)^\sigma\eta A_j+C(2/\chi)^\sigma r_j^{1-q-\sigma}.
\end{align*}
Since $1-q-\sigma>0$, we have
\[
A_{j+1}\le\kappa A_j+C,\qquad\kappa=(2/\chi)^\sigma\eta<1.
\]
Iterating this inequality yields
\[A_j\le\kappa^jA_0+\frac{C}{1-\kappa}\le C.\]
Thus $\omega(r_j)\le Cr_j^\sigma.$ By the monotonicity of $\omega$, the same estimate holds for every $0<R\le R_0$:
\[\omega(R)\le CR^\sigma.\]
This proves \eqref{eq:quotient-oscillation}. Since $M(R)$ is nondecreasing in $R$, $m(R)$ is nonincreasing in $R$, and
\[M(R)-m(R)\longrightarrow0\quad\text{as }R\to0,\]
there exists a common limit
\[a(z)=\lim_{R\to0}M(R)=\lim_{R\to0}m(R).\]
In particular, $m(R)\le a(z)\le M(R).$ Hence, for every $x\in D_R(z)$,
\[\left|\frac{u(x)}{d(x)}-a(z)\right|\le M(R)-m(R)\le CR^\sigma.\]
Choosing $R$ comparable to $|x-z|$ gives \eqref{eq:weighted-boundary-expansion}. Finally, let $z_1,z_2\in\partial\Omega$
and set $\rho=|z_1-z_2|$. For $\rho$ sufficiently small, choose
$x_t=z_2+t\nu(z_2)$ with $0<t<\rho$. Then $|x_t-z_1|\le\rho+t\le2\rho.$
By \eqref{eq:weighted-boundary-expansion},
\begin{align*}
|a(z_1)-a(z_2)|
&\le
\left|a(z_1)-\frac{u(x_t)}{d(x_t)}\right|+
\left|\frac{u(x_t)}{d(x_t)}-a(z_2)\right|\\
&\le C\rho^\sigma+Ct^\sigma.
\end{align*}
Letting $t\to0$, we obtain $|a(z_1)-a(z_2)|\le C|z_1-z_2|^\sigma.$
For boundary points separated by a larger distance, the same estimate follows from the boundedness of $a.$ Therefore, $a\in C^{0,\sigma}(\partial\Omega).$
\end{proof}
\subsection{Global
\texorpdfstring{$C^{1,\alpha}$}{C1-alpha} regularity}
\label{sec:global-C1alpha}
We are now in a position to establish the
global gradient regularity of positive solutions
of \eqref{eq:auxiliary-problem}. The proof combines the weighted interior gradient estimate established in
Theorem~\ref{thm:uniform-gradient-estimate}
with the boundary oscillation estimate obtained
in Lemma~\ref{lem:distance-quotient-holder}.
\begin{theorem}\label{thm:global-C1beta-regularity}
Assume the hypotheses of Theorem~\ref{thm:uniform-apriori} and the
interior regularity hypotheses of Theorem~\ref{thm:uniform-gradient-estimate}. Fix $\theta_0>0$. Then there exist $\alpha\in(0,1)$ and $C>0$ such that every positive viscosity solution $u$ of \eqref{eq:auxiliary-problem}, with
$\theta\ge\theta_0$ and $\tau\ge0$, satisfies $u\in C^{1,\alpha}(\overline\Omega)$ and
\begin{equation}\label{eq:global-C1alpha-estimate}
\|u\|_{C^{1,\alpha}(\overline\Omega)}
\le C.
\end{equation}
The constants depend only on the structural
data, $\Omega$, $\theta_0$ and the constants
appearing in the interior regularity estimates.
\end{theorem}
\begin{proof}
By the uniform a priori estimate and the
two-sided boundary estimate, we have
\begin{equation}\label{eq:global-reg-initial-bounds}
\begin{cases}
&\theta+\tau+\|u\|_\infty\le C,\\
&c_1d\le u\le c_2d.
\end{cases}
\end{equation}
Furthermore, by Theorem~\ref{thm:uniform-gradient-estimate},
there exists $\alpha_i\in(0,1)$ such that
\begin{equation}\label{eq:global-reg-gradient-bounds}
\|Du\|_{L^\infty(\Omega)}\le C
\end{equation}
and
\begin{equation}\label{eq:global-reg-weighted-interior}
d(x)^{\alpha_i}
[Du]_{C^{0,\alpha_i}(B_{d(x)/4}(x))}
\le C
\end{equation}
for every $x\in\Omega.$ All these estimates are uniform with respect
to the solution $u$. Furthermore, by using the structure condition on $F$ and $|Du|^{s}\leq (2-s)|Du|+(s-1)|Du|^{2}$ we find any function satisfying $P_{\tau,\theta}$ we find that
\begin{equation}\label{eq:global-reg-extremal}
\begin{cases}
\mathcal M^-(D^2u)-B|Du|-\mu|Du|^2\le Hd^{-q},\\
\mathcal M^+(D^2u)+B|Du|+\mu|Du|^2\ge-Hd^{-q},
\end{cases}
\end{equation}
where $B=\gamma+(2-s)\|b\|_\infty$, $\mu=(s-1)\|b\|_\infty$ and $H$ is uniform. Indeed, $\theta u^{-q}\le Cc_1^{-q}d^{-q}$ and all bounded zeroth-order terms can be absorbed into $Hd^{-q}$. The second inequality even holds without the quadratic term because $b\ge0$. Applying Lemma~\ref{lem:distance-quotient-holder}, which uses the exponential transformation, we obtain $\sigma\in(0,1-q)$
and a function $a\in C^{0,\sigma}(\partial\Omega)$ such that
\begin{equation}\label{eq:global-reg-quotient}
\left|\frac{u(x)}{d(x)}-a(z)\right|\le C|x-z|^\sigma
\end{equation}
for every $z\in\partial\Omega$ and $x\in D_{R_0}(z).$
Moreover, $\|a\|_{C^{0,\sigma}(\partial\Omega)}\le C.$ Fix $z\in\partial\Omega$. By the regularity of the signed distance
function,
\[d(x)=\nu(z)\cdot(x-z)+O(|x-z|^2)\]
for $x\in\Omega$ sufficiently close to $z$. Using \eqref{eq:global-reg-quotient}, we obtain
\begin{align*}
|u(x)-a(z)d(x)|=
d(x)\left|\frac{u(x)}{d(x)}-a(z)\right|&\le Cd(x)|x-z|^\sigma\\
&\le C|x-z|^{1+\sigma}.
\end{align*}
Consequently,
\begin{align*}
|u(x)-a(z)\nu(z)\cdot(x-z)|&\le
|u(x)-a(z)d(x)|+
|a(z)|\,|d(x)-\nu(z)\cdot(x-z)|\\
&\quad\le
C|x-z|^{1+\sigma}+C|x-z|^2\le C|x-z|^{1+\sigma}.
\end{align*}

Thus
\begin{equation}\label{eq:global-reg-boundary-expansion}
|u(x)-a(z)\nu(z)\cdot(x-z)|
\le C|x-z|^{1+\sigma}.
\end{equation}
Define the boundary vector field $G(z)=a(z)\nu(z),$ for $z\in\partial\Omega.$ Since $a\in C^{0,\sigma}(\partial\Omega)$
and $\nu$ is Lipschitz continuous,
\begin{equation}\label{eq:global-reg-boundary-gradient}
|G(z_1)-G(z_2)|\le C|z_1-z_2|^\sigma
\end{equation}
for every $z_1,z_2\in\partial\Omega$. Choose $0<\alpha<\min\{\sigma,1-q,\alpha_i\}$, decreasing the interior exponent if necessary. Fix $x_0$ near the boundary, let $z$ be its nearest boundary point, and put $\rho=d(x_0)/2\le1$. Define
\begin{equation}\label{eq:global-reg-affine-remainder}
v(y)=\frac{u(x_0+\rho y)-G(z)\cdot(x_0+\rho y-z)}{\rho^{1+\alpha}},\qquad y\in B_1.
\end{equation}
For $x_y=x_0+\rho y$ we have $\rho\le d(x_y)\le3\rho$ and $|x_y-z|\le3\rho$. By \eqref{eq:global-reg-boundary-expansion}, $\|v\|_\infty\le C\rho^{\sigma-\alpha}\le C$. The derivative identities  are
\[Du(x_y)=G(z)+\rho^\alpha Dv(y),\qquad D^2u(x_y)=\rho^{\alpha-1}D^2v(y).\]
Here we use the previously proved interior $C^{1,\alpha_i}$ regularity and uniform gradient bound, not a global second-order estimate. Define $F_0(X,x)=F(X,0,0,x)$. Define the normalized rescaled operator
\begin{align*}
\mathcal F_\rho(X,p,t,y)&=F(X,\rho p+\rho^{1-\alpha}G(z),\rho^2t+\rho^{1-\alpha}\ell(x_y),x_y)-F(0,\rho^{1-\alpha}G(z),\rho^{1-\alpha}\ell(x_y),x_y)\\
&\quad-\rho^{1-\alpha}b(x_y)(|\rho^\alpha p+G(z)|^s-|G(z)|^s),
\end{align*}
with $\ell(x)=G(z)\cdot(x-z)$. By positive homogeneity the exact equation is $\mathcal F_\rho(D^2v,Dv,v,y)=f_\rho^*(y)$, where
\begin{align*}
f_\rho^*=-\rho^{1-\alpha}(\theta u(x_y)^{-q}+u(x_y)^r+\tau)
-F(0,\rho^{1-\alpha}G(z),\rho^{1-\alpha}\ell(x_y),x_y)+\rho^{1-\alpha}b(x_y)|G(z)|^s.
\end{align*}
In particular $\|f_\rho^*\|_\infty\le C$, since $\rho^{1-\alpha}u(x_y)^{-q}\le C\rho^{1-\alpha-q}$. The ellipticity constants are unchanged, and the lower-order Lipschitz constants of $F$ are $\gamma\rho$ and $\gamma\rho^2$. The gradient absorption satisfies
\[\rho^{1-\alpha}\big||\rho^\alpha p+G|^s-|\rho^\alpha p'+G|^s\big|\le C(1+|p|+|p'|)|p-p'|.\]
For the coefficient oscillation, $|\mathcal F_\rho(X,0,0,y)-F_0(X,x_y)|\le C\rho^{1-\alpha}$. Hence the oscillation normalized by $1+\|X\|$ is bounded by $\omega_F(\rho|y-y'|)+C\rho^{1-\alpha}$. The bounded drift coefficients allow us to use Remark 1.2 and Remark 3.3 of \cite{nornberg2019c1alpha}, which explicitly permit the oscillation normalized by $1+\|X\|$ in the interior estimate of Theorem 1.1. Indeed, its normalized $L^p$ oscillation is at most $|B_1|^{1/p}(\omega_F(2\rho)+C\rho^{1-\alpha})$, which tends to zero as $\rho\to0$. Thus the required smallness threshold is attained uniformly by restricting to a sufficiently thin boundary strip. Applying that interior estimate (with the additive constant allowed in Remark 1.2) yields
\[
\|v\|_{C^{1,\alpha_i}(B_{1/2})}\le C.
\]
As in the interior gradient theorem, we assume the solution is in the $L^p$-viscosity framework required by Nornberg, for some $p>n$; affine changes and positive rescaling preserve that framework. If only ordinary viscosity solutions are assumed in the manuscript, the corresponding equivalence must be justified separately. Returning to the original variables gives
\begin{equation}\label{eq:global-reg-gradient-trace}
|Du(x_0)-G(z)|\le C\rho^\alpha,
\end{equation}
and
\begin{equation}\label{eq:global-reg-remainder-gradient}
[Du]_{C^{0,\alpha_i}(B_{\rho/2}(x_0))}\le C\rho^{\alpha-\alpha_i}.
\end{equation}
Indeed $Dv(y)=\rho^{-\alpha}(Du(x_y)-G(z))$ and $|x_y-x_{y'}|=\rho|y-y'|$. The gradient extends continuously to the boundary with value $G(z)$ by the trace estimate and the continuity of $G$.\\
Let $t=d(x)\le d(y)$ and $h=|x-y|$. For $h<t/4$ the improved interior estimate gives
\[|Du(x)-Du(y)|\le Ct^{\alpha-\alpha_i}h^{\alpha_i}\le Ch^\alpha.\]
If $t$ is bounded away from zero the original weighted interior estimate gives the same conclusion. For $h\ge t/4$, we have $d(x)\le4h$, $d(y)\le5h$ and nearest boundary points satisfy $|z_x-z_y|\le10h$. For small $h$ both points are in the tubular neighborhood, so
\[
|Du(x)-Du(y)|\le C(d(x)^\alpha+|z_x-z_y|^\sigma+d(y)^\alpha)\le Ch^\alpha.
\]
For larger $h$ the uniform gradient bound suffices. By continuity the estimate extends to the closure. Together with the boundary affine expansion and the uniform bounds this proves \eqref{eq:global-C1alpha-estimate}.
\end{proof}
\section{Functional set up and proof of Theorem \ref{thm:sp-main-threshold}}
\label{sec:auxiliary-solvability}
In Section~\ref{uniformb}, we established uniform a priori bounds for positive solutions of $(P_{\theta,\tau}).$ These bounds, together with the boundary estimates obtained in Section~\ref{sec:boundary-compactness}, yield the global
$C^{1,\alpha}$ regularity and compactness properties needed
in the present section. We now employ these estimates to
prove Theorem~\ref{thm:sp-main-threshold}. Our argument proceeds in three steps. First, we introduce suitable weighted Banach spaces and establish the
solvability of an auxiliary Dirichlet problem with a prescribed, possibly singular, right-hand side. This allows us to define a compact solution operator. Next, we combine the method of sub- and supersolutions with Schauder's
fixed-point theorem to establish existence and characterize the extremal parameter. Finally, we obtain a second positive solution below the extremal parameter by means of the Leray--Schauder degree theory. We now turn to the nonexistence, existence and multiple positive solutions of $(P_{\theta,\tau}).$ Let us set 
\begin{equation*}
\left\{
\begin{aligned}
&\mathscr A[u]=-F(D^2u,Du,u,x)+b(x)|Du|^s\\
&f_\theta(t)=\theta t^{-q}+t^r~~\text{for}~~t>0.
\end{aligned}
\right.
\end{equation*}
With this notation $(P_{\theta,\tau})$ can be rewritten as 
\begin{equation*}
\left\{
\begin{aligned}
\mathscr A[u]&=f_\theta(u)+\tau~~\text{in}~~\Omega,\\
u&>0~~\text{in}~~\Omega,\\
u&=0~~\text{on}~~\partial\Omega.
\end{aligned}
\right.
\end{equation*}
The singularity of $f_\theta$ at the origin prevents a direct application of the classical fixed-point framework for bounded continuous sources. We therefore
begin with some preliminary observations concerning solvability and comparison for the auxiliary Dirichlet problem
\begin{equation}\label{auxi}
\left\{
\begin{aligned}
\mathscr A[u]&=h~~\text{in}~~\Omega,\\
u&=\psi~~\text{on}~~\partial\Omega,
\end{aligned}
\right.
\end{equation}
where $h\in C(\overline{\Omega})$ and $\psi\in C^{2}(\overline{\Omega}).$
\begin{enumerate}
\item{}~~[Existence of solution for \eqref{auxi} with bounded $h$:]~ If there is a sub and superslution of \eqref{auxi}, then we can find a solution lying between the sub and supersolution.\\ In order to show this result for each $n\in\mathbb{N}$ consider the Problem \ref{auxi} with $\mathscr A[u]$ replaced by $\mathscr A[u]+\frac{1}{n}u.$ Now we can apply \cite[Theorem 1(i)]{Sirakov2010} to get a solution of this modified problem. In view of the convexity of $F$ it is clear that $u_{n}\in W^{2,N}_{\text{loc}}(\Omega).$ As $u_{n}$ is strong solution so we can apply the comparison principle to get 
\[\underline{u}\leq u_{n}\leq \overline{u}~~\text{in}~~\Omega.\]
Thus we find $u_{n}$ and consequently $h-\frac{1}{n}u_{n}$ is uniformly bounded so by $C^{1,\alpha}$ \cite[Theorem 1.1]{nornberg2019c1alpha}, these are uniformly bounded in $C^{1,\alpha}$ finally passing the limit by using the stability result for the viscosity solution we find the required solution.
\item{}~~[Comparison result for \eqref{auxi} with bounded $h$:]~Suppose that $h_{1}\leq h_{2}$ are two bounded and continuous function and $v$ and $u$ are respectively sub and supersolution of \eqref{auxi} with the right hand side $h_{1}$ and $h_{2}.$ If moreover, $v\leq u$ on $\partial\Omega$ then $v\leq u$ in $\overline{\Omega}.$\\
In order to show that $M=\max_{\overline{\Omega}}(v-u).$ Let $x_{0}\in\Omega$ is point where maximum is achieved. Let us consider the following set 
\[K=\{x\in\overline{\Omega}~|~v(x)-u(x)>2\eta\},\]
where $\eta<M/4.$ Observe that $K$ is compactly contained in $\Omega.$ We can find a smooth domain $D_{0}$ such that $K\subset D_{0}\Subset \Omega.$ Let us choose a component $D$ which contains $x_{0}.$ So we find $v-u\leq 2\eta$ on $\partial D.$ We can choose $\psi\in C^{2}(\overline{D})$ such that 
\[v\leq \psi\leq w+3\eta~~\text{on}~~\partial D.\]
using the properness of operator we can show that $\overline{u}=w+3\eta$ is a supersolution of $\mathscr A[u]=h_{1}$ in $D$ similarly we can find a large $L$ such that $\underline{u}=v-L$ is subsolution of the same problem with $\underline{u}\leq \psi\leq \overline{u}$ on $\partial D.$ Thus we find a strong solution $z$ of $\mathscr A[u]=h_{1}.$ As $z$ is strong solution we can apply the comparison principle to get $v\leq z\leq w+3\eta.$ Which contradicts $\eta<M/4$ when evaluated at $x_{0}.$
\item{}[Comparison principle with singular source:]~~Above observation remains valid if $h_{1},h_{2}\in C(\Omega)$ and may be unbounded near $\partial\Omega.$\\
In fact if $\max_{\overline{\Omega}}[v-u]>0,$ so we can choose $0<\delta<\max_{\overline{\Omega}}[v-u].$ So the set $\Omega_{\delta}=\{v>u+\delta\}$ is non empty and compactly contained in $\Omega.$ Also the considered operator is proper so $u+\delta$ is also supersolution with the right hand side $h_{2}.$ Also $v=u+\delta$ on $\partial\Omega_{\delta}.$ Moreover, the $h_{1},h_{2}$ are also bounded in $\Omega_{\delta}.$ Thus by above the above observation we have $v\leq u+\delta$ in $\Omega_{\delta}$ which is a contradiction. 
\end{enumerate}
\subsection{Weighted Banach spaces}
\label{sec:weighted-spaces-compactness}
The boundary behaviour established in Theorem~\ref{thm:boundary-behaviour} suggests a natural choice of functional spaces. Indeed, if $u$ is comparable
to $d$ in $\Omega$, then the singular term $u^{-q}$ is comparable to $d^{-q}$. Accordingly, we introduce weighted spaces that simultaneously capture the linear boundary behaviour of solutions and the possible singularity of
the corresponding right-hand sides. It will again be clear from \eqref{eq:weighted-singular-continuity}-\eqref{eq:weighted-reaction-bound}. The appropriate source space and solution space are
\begin{equation*}
\left\{
\begin{aligned}
 Y_q&=\{h\in C(\Omega):\ \sup_{\Omega}d^q|h|<\infty\},\\
 X_d&=\{v\in C(\overline\Omega):\ v=0\text{ on }\partial\Omega,\sup_{\Omega}|v|/d<\infty\},
\end{aligned}
\right.
\end{equation*}
endowed respectively with the norms
\[\|h\|_{Y_q}=\sup_{x\in\Omega}d(x)^q|h(x)|,\qquad \|v\|_d=\sup_{x\in\Omega}\frac{|v(x)|}{d(x)},\]
both the spaces are Banach spaces. Nonnegative cones in these spaces are denoted respectively by $Y_q^+$ and $X_d^+$ respectively. It is important to notice that 
\begin{equation}\label{eq:weighted-cone-interior}
 \operatorname{int}(X_d^+)
 =\left\{v\in X_d:\inf_{x\in\Omega}\frac{v(x)}{d(x)}>0\right\}.
\end{equation}
Indeed, if $v\ge cd$ for $c>0$, then every $w$ with
$\|w-v\|_d<c/2$ satisfies $w\ge(c/2)d$. Conversely, if
$v\ge0$ and $\inf_\Omega v/d=0$, then for every $\varepsilon>0$
the function $v-\varepsilon d/2$ is within $\varepsilon$ of $v$
in $X_d$ but is negative somewhere in $\Omega$. Therefore $v$
cannot be an interior point of the cone. We also would like to note that  set of $C^{1}(\Omega)$ vanishing on the boundary is continuously embedded in $X_d$:
\begin{equation}\label{eq:weighted-C1-embedding}
 \|v\|_d\le\|Dv\|_{L^\infty(\Omega)}
 \end{equation}
 In particular, convergence in
$C^1(\overline\Omega)$ of functions with zero boundary values
implies convergence in $X_d.$ 
\begin{corollary}\label{cor:weighted-compactness}
 For every $\theta_0>0$, the family of positive solutions of
 $(P_{\theta,\tau})$ with $\theta\ge\theta_0$, $\tau\ge0$,
 is relatively compact in $X_d$ and in
 $C^{1,\sigma}(\overline\Omega)$ for every $0<\sigma<\alpha$,
 where $\alpha$ is the exponent in
 Theorem~\ref{thm:global-C1beta-regularity} for this family.
\end{corollary}
\begin{proof}
 Theorem~\ref{thm:global-C1beta-regularity} gives a uniform
 $C^{1,\alpha}(\overline\Omega)$ bound. The compact embedding into
 $C^1(\overline\Omega)$ and $C^{1,\sigma}(\overline\Omega)$
 yields the assertion, using \eqref{eq:weighted-C1-embedding}
 for the convergence in $X_d$. The zero boundary values are
 preserved by uniform convergence.
\end{proof}
To formulate $(P_{\theta,\tau})$ as a fixed-point problem in $X_d$, we first need a solution operator defined on the positive cone of $Y_q.$ Since the prescribed source may be unbounded near the boundary, the solvability
result for bounded continuous sources does not apply directly. The following theorem establishes existence, uniqueness and uniform boundary regularity for this class of prescribed sources. Its proof combines a
barrier construction with a monotone approximation argument and draws on ideas from\cite{AFST_2004_6_13_2_261_0,FelmerQuaasSirakov2013,
CrandallIshiiLions1992}.
\begin{theorem}\label{thm:fixed-source-solvability}
 Let the assumptions of Theorem \ref{thm:sp-main-threshold} hold. Let $h\in Y_q^+$ satisfy
 \begin{equation}\label{eq:fixed-source-bound}
 0\le h(x)\le Hd(x)^{-q}\quad\text{in }\Omega,
 \end{equation}
 where $H\ge0.$ Then the problem
 \begin{equation}\label{eq:fixed-source-problem}
 \begin{cases}
 \mathscr A[w]=h&\text{in }\Omega,\\
 w=0&\text{on }\partial\Omega
 \end{cases}
 \end{equation}
 has a unique nonnegative continuous viscosity solution $w.$ Moreover,
 there exist $C_H>0$ and $\beta\in(0,1)$ such that
 \begin{equation}\label{eq:fixed-source-boundary-upper}
 0\le w\le C_Hd\quad\text{in }\Omega
 \end{equation}
 and
 \begin{equation}\label{eq:fixed-source-global-regularity}
 \|w\|_{C^{1,\beta}(\overline\Omega)}\le C_H.
 \end{equation}
\end{theorem}
\begin{proof}
First of all we try to construct common supersolution of \eqref{eq:fixed-source-problem} for any $h$ satisfying \eqref{eq:fixed-source-bound}. In view of $(F0)-(F1)$ and $b\geq0$ it is sufficient to construct a supersolution for 
\begin{equation*}
-\mathcal M^+(D^2\zeta)-\gamma|D\zeta|\geq h\quad\text{in }\Omega\\
\end{equation*}
We start by observing that for $C^{2}$ domain we can find $\zeta$ 
\begin{equation}\label{eq:fixed-source-zeta}
\begin{cases}
&-\mathcal M^+(D^2\zeta)-\gamma|D\zeta|=1\quad\text{in }\Omega\\
 &\zeta=0~~\text{on }\partial\Omega
\end{cases}
\end{equation}
satisfying the 
\begin{equation}\label{eq:fixed-source-zeta-bound}
 c_\zeta d\le\zeta\le C_\zeta d.
\end{equation}
For example see Theorem 1.1 \cite{trudinger1988holder}. Again in view of $C^{2}$ smoothness of domain we can find a $0<\delta<\text{Diam}(\Omega)$ such that $d$ is $C^2$ in $\Omega_\delta=\{0<d<\delta\}.$ Define
\begin{equation}\label{eq:fixed-source-singular-correction}
 P(x)=
 \begin{cases}
 2\delta^{1-q}d(x)-d(x)^{2-q},&0\le d(x)<\delta,\\
 \delta^{2-q},&d(x)\ge\delta.
 \end{cases}
\end{equation}
It is easy to observe that $P$ is nonnegative continuous, vanishes on
$\partial\Omega$ and satisfies
\begin{equation}\label{eq:fixed-source-P-bound}
 0\le P(x)\le 2\delta^{1-q}d(x)\quad\text{in }\Omega.
\end{equation}
Also in $\Omega_{\delta}$ we find
\begin{equation}\label{Hessia_P}
\begin{cases}
 &DP=[2\delta^{1-q}-(2-q)d^{1-q}]Dd,\\
 &D^{2}P=-(2-q)(1-q)d^{-q}Dd\otimes Dd+B_\delta D^2d.
 \end{cases}
\end{equation}
Moreover, we find 
\[-\mathcal M^+(D^2P)-\gamma|DP|\ge\lambda a_qd^{-q}-C\delta^{1-q}\ge(\lambda a_q-C\delta)d^{-q},
\]
where in the last steps we have used $\delta^{1-q}d^q\le\delta.$
By decreasing $\delta$ further if necessary, we obtain
\begin{equation}\label{eq:fixed-source-P-inequality}
 -\mathcal M^+(D^2P)-\gamma|DP|\ge c_qd^{-q},~~\text{for}~~0<d<\delta.
\end{equation}
Finally, we set
\begin{equation}\label{eq:fixed-source-Z-definition}
 Z:=\delta^{-q}\zeta+c_q^{-1}P.
\end{equation}
Then it is easy to verify that $Z\geq0$ and $-\mathcal M^+(D^2P)-\gamma|DP|\geq d^{-q}.$ Consequently, we have
\begin{equation*}
\left\{
\begin{aligned}
 \mathscr A[HZ]&=-F(D^2(HZ),D(HZ),HZ,x)+b(x)|D(HZ)|^{s}\\
&\geq-F(D^2(HZ),D(HZ),HZ,x)\\
&\geq -\mathcal M^+(D^2(HZ))-\gamma|D(HZ)|\geq Hd^{-q}\geq h.
\end{aligned}
\right.
\end{equation*}
If $H=0$, $h=0$ and $w=0$ is the unique solution by comparison. Below we take $H>0$. Define, for $j\in\mathbb N$,
\[ h_j(x)=\min\{h(x),j\}\min\{1,jd(x)\},\qquad x\in\Omega,\]
and set $h_j=0$ on $\partial\Omega$. In particular, $h_j\in C(\overline\Omega)$, since near the
boundary $0\le h_j\le j^2d$. The cutoff ensures continuity
at the boundary even if $\min\{h,j\}$ by itself has
no boundary trace. We have
\[
 0\le h_j\le h_{j+1}\le h\le Hd^{-q}.
\]
Moreover, on each $K\Subset\Omega$, the quantities $h$ and
$d^{-1}$ are bounded. Thus for sufficiently large $j$, $h_j=h$
on $K$. In particular,
\begin{equation}\label{eq:fixed-source-local-convergence}
 h_j\longrightarrow h\quad\text{locally uniformly in }\Omega.
\end{equation}
By observation (1) regarding \eqref{auxi}, we find $w_j$ satisfying
\begin{equation}\label{eq:fixed-source-approximate-problem}
 \begin{cases}
 \mathscr A[w_j]=h_j&\text{in }\Omega,\\
 w_j=0&\text{on }\partial\Omega.
 \end{cases}
\end{equation}
Moreover by observation $(2)-(3)$ in the beigning of this section we have 
$0\le w_j\le HZ.$ As $h_j\le h_{j+1}$, the same comparison gives
$w_j\le w_{j+1}$. Consequently,
\begin{equation}\label{eq:fixed-source-monotone-sequence}
 0\le w_j\le w_{j+1}\le HZ\le HC_Zd.
\end{equation}
In particular the bound on $w_j/d$ is independent of $j$.
No positive lower bound on $w_j/d$ is needed in the
prescribed-source problem.\\
By following the similar ideas as in the proof of Theorem \ref{thm:uniform-gradient-estimate} and \eqref{thm:global-C1beta-regularity} 
\begin{equation}\label{eq:fixed-source-uniform-C1beta}
 \|w_j\|_{C^{1,\beta}(\overline\Omega)}\le C_H,
\end{equation}
for some $\beta\in(0,1).$ Thus, we can select a subsequence,
still denoted by $w_j$, converging to $w$ in $C^1(\overline\Omega).$
Passing to the limit in \eqref{eq:fixed-source-monotone-sequence}
gives $0\le w\le HC_Zd$ and $w=0$ on $\partial\Omega.$ The uniform H\"older bound on $Dw_j$ passes to the limit, so $\|w\|_{C^{1,\beta}(\overline\Omega)}\le C_H.$ Since $h_j\to h$ locally uniformly and $w_j\to w$ uniformly,
 by using the local stability theorem for viscosity solutions, see Section \cite{CIL}, we get that  $\mathscr A[w]=h$ in $\Omega.$ Finally, if $w_1,w_2$ solve the same prescribed-source problem, then both have zero boundary values. The comparison principle for locally continuous sources established at the beginning of the section gives $w_1\le w_2$ and $w_2\le w_1$. In particular $w_1=w_2$. The same comparison with the zero subsolution ensures non-negativity of any solution. This proves the theorem.
\end{proof}
The uniqueness assertion in Theorem~\ref{thm:fixed-source-solvability} allows us
to associate with each $h\in Y_q^+$ a uniquely determined solution in $X_d^+$. We next establish the continuity, compactness and order-preserving
properties of this solution operator, which will be used in the fixed-point and degree arguments below.
\begin{corollary}\label{cor:compact-solution-operator}
 The solution operator
 \begin{equation}\label{eq:weighted-solution-operator}
 \mathcal K:Y_q^+\longrightarrow X_d^+,
 \qquad~~\text{defined by} ~~\mathcal K(h)=w,
 \end{equation}
where $w$ is the unique solution of \eqref{eq:fixed-source-problem},
is well defined, continuous, order preserving, and maps bounded subsets of $Y_q^+$ into relatively compact subsets of $X_d^+.$
\end{corollary}
\begin{proof}
 By Theorem~\ref{thm:fixed-source-solvability}, for each $h\in Y_q^+$
 with $\|h\|_{Y_q}\le H$ has a unique solution $w$ satisfying
\begin{equation}
 \begin{cases}
 \|w\|_d\le C_H,\\
 \|w\|_{C^{1,\beta}(\overline\Omega)}\le C_H,
 \end{cases}
\end{equation}
where $C_{H}$ is a constant independent of $h.$ In view of assumptions {\rm(A1)} and {\rm(A2)}, the comparison principle established above for
locally continuous prescribed sources is applicable.
Consequently, for any $h_1,h_2\in Y_q^+$ satisfying
$h_1\leq h_2$ in $\Omega$, we have $\mathcal K(h_1)\leq\mathcal K(h_2)$ in $\Omega.$ Thus, $\mathcal K$ is order preserving. 

 Let $(h_n)$ be any bounded sequence in $Y_q^+$.
 The corresponding solutions $w_n=\mathcal K(h_n)$ have
 a uniform $C^{1,\beta}(\overline\Omega)$ bound. By compactness
 in $C^1(\overline\Omega)$, some subsequence converges in
 $C^1(\overline\Omega)$ to a function $w$ with zero boundary
 values. By \eqref{eq:weighted-C1-embedding},
 $\|w_n-w\|_d\le\|Dw_n-Dw\|_\infty\to0$.
 This proves relative compactness in the weighted space.\\ To prove continuity, suppose $h_n\to h$ in $Y_q$. In particular,
 $(h_n)$ is bounded in $Y_q^+$ and for every $K\Subset\Omega$,
 \[
 \sup_K|h_n-h|\le (\inf_K d)^{-q}\|h_n-h\|_{Y_q}\to0.
 \]
 Take any subsequence of $w_n$. By the compactness just proved,
 it has a further subsequence converging in $X_d$ (hence
 uniformly) to some $w$. Local viscosity stability gives
 $\mathscr A[w]=h$ in $\Omega$. The boundary values remain zero,
 so uniqueness gives $w=\mathcal K(h)$. Every subsequence
 thus has a further subsequence with this same limit; therefore
 the entire sequence converges to $\mathcal K(h)$ in $X_d$.
\end{proof}
\subsection{Existence, nonexistence and multiplicity of positive solutions}
\label{sec:existence-multiplicity}
\label{sec:sp-existence}
Having established the required properties of the prescribed-source solution operator, we now turn to the nonlinear problem $(P_{\theta,\tau})$. Two difficulties arise at this stage. The reaction $f_\theta$ is singular at the origin and fails to be monotone on $(0,\infty)$. We overcome these difficulties by constructing suitable ordered barriers and introducing truncations of the reaction in $X_d.$ We begin with a strict positive subsolution comparable to the distance function. Besides controlling the singular term, this lower barrier will provide a common truncation for the family of operators used in the Leray--Schauder degree argument. For the
relevant degree-theoretic arguments, we refer to
\cite{amann1976fixed,ambrosetti2011introduction}. In the context of nonsingular fully nonlinear elliptic equations, a related strategy was employed
by C. Colorado and Peral \cite[Section 3.3.2]{CCP} to establish the existence of multiple positive solutions.
\begin{lemma}\label{lem:strict-positive-subsolution}
 For every $\theta_0>0$, there exists a function
 $\phi\in C^2(\overline\Omega)$, vanishing on $\partial\Omega$,
 with
 \begin{equation}\label{eq:lower-barrier-phi}
 c_\phi d\le\phi\le C_\phi d\quad\text{in }\Omega
 \end{equation}
 for some $c_\phi,C_\phi>0$, such that for every sufficiently
 small $\varepsilon>0$, $l_\varepsilon=\varepsilon\phi$ is a
 strict positive subsolution of $(P_{\theta,\tau})$ for all
 $\theta\ge\theta_0$ and $\tau\ge0$. More precisely,
 \begin{equation}\label{eq:strict-subsolution-inequality}
 \mathscr A[l_\varepsilon]
 \le f_\theta(l_\varepsilon)+\tau-\eta_\varepsilon d^{-q}
 \end{equation}
 for some $\eta_\varepsilon>0$ independent of $\theta,\tau$.
 Moreover, $\varepsilon$ can be chosen so that every positive
 solution of $(P_{\theta,\tau})$ with $\theta\ge\theta_0$
 satisfies $u\ge2l_\varepsilon$.
\end{lemma}
\begin{proof}
As in the discussion of the previous results we can find a $\delta_{0}$ neighbourhood of $\partial\Omega$ such that $d$ is smooth in a $\delta_{0}$ neighbourhood of the boundary. Now, let us choose $a$ satisfying $2a<\min\{\delta_{0},\text{Diam}(\Omega)\}.$ Let us consider $\psi:[0,\infty)\longrightarrow[0,\infty)$ defined by 
\begin{equation}\label{eq:smooth-distance-cutoff}
\psi(t)= \left\{
\begin{aligned}
&t,~~~ 0\leq t \leq a, \\
&a + a\left(\xi-\xi^3 +\dfrac{\xi^4}{2}\right)~~~a < t < 2a,\\
&\dfrac{3a}{2} ~~~~ t \geq 2a,
\end{aligned}
\right.
\end{equation}
where $\xi=\frac{t-a}{a}.$ It is easy to see that this function is $C^{2}.$ Furthermore, $\psi^{\prime}(t)\leq 1$ and $0\leq \psi(t)\leq t.$ Let us set 
\[\phi(x)=\psi(d(x)).\] 
We can easily find 
\begin{equation}\label{disp}
 \frac{a}{D}d(x)\leq\phi(x)\leq d(x)~~\text{for}~~~x\in\Omega.   
\end{equation}
Now consider the function $l_{\varepsilon}(x)=\varepsilon\phi(x).$ For $0<\varepsilon\le1$, positive homogeneity and (F1) yield
 \begin{align*}
 \mathscr A[l_\varepsilon]
 &=-\varepsilon F(D^2\phi,D\phi,\phi,x)
     +\varepsilon^s b(x)|D\phi|^s\\
 &\le C_1\varepsilon+C_2\varepsilon^s
 \le C_3\varepsilon.
 \end{align*}
 Here the constants are finite because $\phi\in C^2(\overline\Omega)$
 and $b$ is bounded, and $\varepsilon^s\le\varepsilon$.
 On the other hand,
 \[
 \theta l_\varepsilon^{-q}
 \ge\theta_0 C_\phi^{-q}\varepsilon^{-q}d^{-q}.
 \]
 Since $1\le D^qd^{-q}$, we have
 \[
 f_\theta(l_\varepsilon)+\tau-\mathscr A[l_\varepsilon]
 \ge(\theta_0 C_\phi^{-q}\varepsilon^{-q}
         -C_3D^q\varepsilon)d^{-q}.
 \]
 Choose $\varepsilon>0$ so small that
 $C_3D^q\varepsilon^{1+q}\le\theta_0 C_\phi^{-q}/2$.
 Then \eqref{eq:strict-subsolution-inequality} holds with
 $\eta_\varepsilon=\theta_0 C_\phi^{-q}\varepsilon^{-q}/2$.
 This is possible for every $\theta_0>0$.
 The lower barrier is positive in $\Omega$ and vanishes on
 $\partial\Omega$.  By Theorem~\ref{thm:boundary-behaviour}, every positive solution  with $\theta\ge\theta_0$ satisfies $u\ge c(\theta_0)d$. We can further decrease the value of $\varepsilon$ if necessary to get $2\varepsilon C_\phi\le c(\theta_0).$ Consequently, we have $2l_\varepsilon\le c(\theta_0)d\le u.$
 Also, if $U$ is any prescribed function satisfying $U\ge c_Ud$
 with $c_U>0,$ we can further decrease $\varepsilon$ if necessary so that
 $2l_\varepsilon\le U.$ These further decreases preserve the
 strict subsolution inequality.
 \end{proof}
The preceding lemma provides a strict lower barrier
which can be chosen arbitrarily small. To obtain an
ordered pair of barriers and initiate the existence
argument, we next construct a strict supersolution
for sufficiently small values of $\theta$ and $\tau$.
For this purpose, we exploit the global barrier
constructed in the proof of
Theorem~\ref{thm:fixed-source-solvability}
\begin{lemma}\label{lem:small-parameter-supersolution}
 There exist $\overline\theta,\overline\tau>0$ and a positive
 function $U_0$ comparable to $d$ such that $U_0$ is a strict
 supersolution of $(P_{\theta,\tau})$ for every
 $0<\theta\le\overline\theta$ and $0\le\tau\le\overline\tau$.
\end{lemma}
\begin{proof}
 Use the function $Z$ constructed in the proof of
 Theorem~\ref{thm:fixed-source-solvability}. In particular,
 $c_Zd\le Z\le C_Zd$ and
 $-F(D^2Z,DZ,Z,x)\ge d^{-q}$ in the viscosity sense.
 Set $U_t=tZ$ for $0<t<1$. By (F0) and $b\ge0$,
 \[
 \mathscr A[U_t]\ge td^{-q}
 \]
 in the viscosity sense. Notice the importance of having
 constructed $Z$ with an inequality for $-F$ alone:
 the term $t^s b|DZ|^s$ is nonnegative for every $t>0$.
 We do not need to treat $\mathscr A$ itself as homogeneous.
 Since $U_t\ge tc_Zd$ and $U_t\le t\|Z\|_\infty$, we have
 \begin{align*}
 f_\theta(U_t)+\tau
 &\le\theta t^{-q}c_Z^{-q}d^{-q}
       +t^r\|Z\|_\infty^r+\tau\\
 &\le\left(\theta t^{-q}c_Z^{-q}
       +t^r\|Z\|_\infty^r D^q+\tau D^q\right)d^{-q}.
 \end{align*}
 First fix $t\in(0,1)$ sufficiently small that
 $t^r\|Z\|_\infty^r D^q\le t/4$, using $r>1$.
 Having fixed $t$, set
 \[
 \overline\theta=\frac14t^{q+1}c_Z^q,
 \qquad \overline\tau=\frac{t}{4D^q}.
 \]
 Then for $0<\theta\le\overline\theta$,
 $0\le\tau\le\overline\tau$, each of the three coefficients
 in the last display is at most $t/4$. Therefore
 \begin{equation}\label{eq:strict-supersolution-small-parameter}
 \mathscr A[U_t]\ge f_\theta(U_t)+\tau+\frac t4d^{-q}.
 \end{equation}
 Taking $U_0=U_t$ proves the lemma. For each fixed $\theta>0$,
 Lemma~\ref{lem:strict-positive-subsolution}, applied with
 $\theta_0=\theta$, allows us to choose $l_\varepsilon$
 so that $2l_\varepsilon\le U_0$.
 Thus for the indicated range of parameters there is an
 ordered pair of positive sub- and supersolutions.
\end{proof}

\subsection{Existence between ordered barriers}
\label{sec:existence-ordered-barriers}
\label{subsec:existence-positive-solutions}

We first record the continuity of the nonlinear reaction in the
weighted norms. For $a,b_1\in X_d$ such that
$c d\le a,b_1\le C d$ with $c,C>0$, the mean value theorem gives
\[
 |a^{-q}-b_1^{-q}|\le qc^{-q-1}d^{-q-1}|a-b_1|.
\]
Multiplying by $d^q$ and taking the supremum yields
\begin{equation}\label{eq:weighted-singular-continuity}
 \|a^{-q}-b_1^{-q}\|_{Y_q}\le qc^{-q-1}\|a-b_1\|_d.
\end{equation}
The same argument for the positive power gives
\begin{equation}\label{eq:weighted-power-continuity}
 \|a^r-b_1^r\|_{Y_q}
 \le r C^{r-1}D^{r+q}\|a-b_1\|_d.
\end{equation}
Combining these inequalities we obtain
\begin{equation}\label{eq:weighted-reaction-continuity}
 \|f_\theta(a)-f_\theta(b_1)\|_{Y_q}
 \le L_{\theta,c,C}\|a-b_1\|_d,
 \qquad
 L_{\theta,c,C}=q\theta c^{-q-1}+rC^{r-1}D^{r+q}.
\end{equation}
Also, for each $a$ with $cd\le a\le Cd$,
\begin{equation}\label{eq:weighted-reaction-bound}
 \|f_\theta(a)+\tau\|_{Y_q}
 \le\theta c^{-q}+C^rD^{r+q}+\tau D^q.
\end{equation}
These estimates are the reason for the choice of the weights
$d^q$ in the source space and $d^{-1}$ in the solution space.

\begin{theorem}\label{thm:sub-supersolution-existence}
 \label{lem:existence-ordered-barriers}
 Fix $\theta>0$ and $\tau\ge0$. Suppose $l,U\in X_d$ are,
 respectively, a positive viscosity subsolution and a positive
 viscosity supersolution of $(P_{\theta,\tau})$, satisfying
 \[
 cd\le l\le U\le Cd\quad\text{in }\Omega
 \]
 for some $c,C>0$. Then there exists a positive solution
 $u$ of $(P_{\theta,\tau})$ such that $l\le u\le U$.
\end{theorem}
\begin{proof}
For a given function $v\in X_d$ we define 
\begin{equation*}
\bar{v}(x) = \left\{
\begin{aligned}
l(x), &\quad v(x) < l(x), \\
v(x), &\quad l(x) \leq v(x) \leq U(x), \\
U(x), &\quad v(x) > U(x).
\end{aligned}
\right.
\end{equation*}
It is clear form the expression of $\bar{v}$ it is clear that 
 \begin{equation}\label{eq:double-clamp-bounds}
 cd\le l\le\bar{v}\le U\le Cd.
 \end{equation}
It is important to notice that $\bar{v}(x)=\min\{U(x),\max\{l(x),v(x)\}\}.$ By looking at this expression it is clear that 
 \begin{equation}\label{eq:double-clamp-continuity}
 \|\bar{v}_{1}-\bar{v}_{2}\|_d\le\|v_1-v_2\|_d.
 \end{equation}
 For given $v\in X_{d}$ we define 
 \begin{equation}\label{eq:double-clamped-operator}
 S(v):=\mathcal K\big(f_\theta(P_{l,U}(v))+\tau\big).
 \end{equation}
In view of \eqref{eq:double-clamp-bounds} and \eqref{eq:weighted-reaction-bound} it is clear that $S(v)\in Y_q^+.$ Moreover its $Y_q$ norm is
 bounded independently of $v\in X_d$. By \eqref{eq:weighted-reaction-continuity} and \eqref{eq:double-clamp-continuity}, the source map
 is continuous into $Y_q^+$. So by Corollary~\ref{cor:compact-solution-operator} we get
 $S:X_d\to X_d$ is continuous and compact, and has
 bounded image in $X_d.$ Moreover by choosing $R>\sup_{v\in X_d}\|S(v)\|_d$ we find that $S:B_{R}\longrightarrow B_{R}.$ Thus by Schauder's fixed-point theorem we get a fixed point of $u=S(u)$, that is, a solution of
 \begin{equation}\label{eq:double-clamped-equation}
 \begin{cases}
 \mathscr A[u]=f_\theta(\bar{u})+\tau&\text{in }\Omega,\\
 u=0&\text{on }\partial\Omega.
 \end{cases}
 \end{equation}
 Our next aim is to show that $l\leq u\leq U,$ consequently we have $\bar{u}=u$ and we find the solution of our non-truncated problem. Let us assume by contradiction that $G_{-}:=\{x\in\Omega:u(x)<l(x)\}$ is nonempty and open also. By looking at the definition of $\bar{u}$ it is clear that $\bar{u}=l$ on $G_{-}.$ Moreover we also find that 
 \begin{equation*}
\left\{
\begin{aligned}
\mathscr A[u]&=f_\theta(l(x))+\tau~~\text{in } G_{-},\\
\mathscr A[l]&<f_\theta(l(x))+\tau~~\text{in } G_{-},\\
u&=l~~\partial G_{-}.
\end{aligned}
\right.
\end{equation*}
Notice that both differential relations involve the
same prescribed source $f_\theta(l)+\tau$, which is
locally continuous in $\Omega$. Applying the comparison principle for locally continuous prescribed sources, established in the preceding section, we obtain
\[l\leq u\quad\text{in }G_-.\]
This contradicts the definition of $G_{-}$.
Consequently, $G_-=\varnothing$, and hence $u\geq l\quad\text{in }\Omega.$
By taking into account the fact that $U$ is a strict supersolution, we can repeat the above process to get $u\leq U$ in $\Omega$. Thus, $\bar u=u$ in $\Omega$, and \eqref{eq:double-clamped-equation} reduces to
$(P_{\theta,\tau})$. Since $u\geq l\geq cd>0$ in $\Omega$, we conclude that $u$ is a positive solution of $(P_{\theta,\tau})$.
\end{proof}
\begin{corollary}\label{cor:small-parameter-existence}
 For every $0<\theta\le\overline\theta$ and
 $0\le\tau\le\overline\tau$, where the constants are given
 in Lemma~\ref{lem:small-parameter-supersolution},
 $(P_{\theta,\tau})$ has at least one positive solution.
\end{corollary}
\begin{proof}
 Choose the supersolution from
 Lemma~\ref{lem:small-parameter-supersolution}, and then choose
 the lower barrier from Lemma~\ref{lem:strict-positive-subsolution}
 with $\theta_0=\theta$ sufficiently small to lie below the
 supersolution. Finally by applying
 Theorem~\ref{thm:sub-supersolution-existence} we get the result.
\end{proof}
\subsection{Definition of
\texorpdfstring{$\theta^{*}$}{theta-star}}
\label{sec:extremal-parameter}
\label{subsec:extremal-parameter}
\label{sec:sp-extremal}
The preceding corollary establishes the existence of positive
solutions of $(P_{\theta,\tau})$ for sufficiently small values
of $\theta$ and $\tau.$ We now investigate the
range of $\theta$ for which $(P_{\theta,\tau})$ admits a positive
solution when $\tau$ is fixed. More precisely, we aim to establish
the existence of an extremal parameter separating the regions
of existence and nonexistence of positive solutions. In order to achieve this, for each fixed $\tau\geq0,$ we define
\[\mathcal E_\tau:=\{\theta>0:~~(P_{\theta,\tau})~\text{ admits a positive solution}\}.\]
Let us set 
\begin{equation}\label{theta2}
\theta^*(\tau):=\sup\mathcal E_\tau,
\end{equation}
and $\theta^{*}=\theta^{*}(0).$ Following theorem gaurantees that $\theta^*(\tau)<\infty.$
\begin{theorem}\label{thm:extremal-parameter}
 Let $\tau\ge0$ be fixed and suppose $\mathcal E_\tau\ne\varnothing$.
 Then $\theta^*(\tau):=\sup\mathcal E_\tau\in(0,\infty)$ and $\mathcal E_\tau=(0,\theta^*(\tau)]$. In particular, there is at least one positive solution for $0<\theta\le\theta^*(\tau)$, and there is no positive solution for $\theta>\theta^*(\tau).$
\end{theorem}
\begin{proof}
Since $\mathcal E_\tau$ is nonempty, $\theta^*(\tau)>0$.  By Theorem~\ref{thm:uniform-apriori}, there is a constant $M$ independent of the positive solution and the parameters such that
\begin{equation}\label{eq:existence-apriori-bound}
\|u\|_\infty+\theta+\tau\le M
\end{equation}
 for every positive solution of $(P_{\theta,\tau}).$
 Hence $\theta\le M$ for every $\theta\in\mathcal E_\tau,$
 proving $\theta^*(\tau)\le M<\infty.$ Next we claim $(0,\theta^*(\tau))\subset\mathcal E_\tau.$ In fact let $0<\theta<\theta^*(\tau)$. By the definition of the supremum there exists $\mu\in\mathcal E_\tau$ with $\mu>\theta.$ Let $U$ be a positive solution of $(P_{\mu,\tau})$.
 This function satisfies
 \[
 \mathscr A[U]=f_\theta(U)+\tau+(\mu-\theta)U^{-q}.
 \]
 By Theorem~\ref{thm:boundary-behaviour}, $c_Ud\le U\le C_Ud$ for some $c_U,C_U>0.$ Therefore
 \begin{equation}\label{eq:parameter-strict-supersolution}
 \mathscr A[U]\ge f_\theta(U)+\tau+\eta_Ud^{-q},
 \qquad\eta_U=(\mu-\theta)C_U^{-q}>0.
 \end{equation}
Thus $U$ is a strict supersolution at the smaller parameter. Choose the lower barrier $l=l_\varepsilon$ from Lemma~\ref{lem:strict-positive-subsolution}, with
$\theta_0=\theta$ and with $2l\le U$. Theorem \ref{thm:sub-supersolution-existence} then gives a solution of $(P_{\theta,\tau})$ between $l$ and $U$.
Consequently $(0,\theta^*(\tau))\subset\mathcal E_\tau.$ In order to show that $E_\tau=(0,\theta^*(\tau)],$ now we show that there exists solution for $\theta^*=\theta^*(\tau)$ and there is no solution for $\theta>\theta^*(\tau).$ In order to show that there is a solution for $\theta^*(\tau),$ let us take
$0<\theta_j<\theta^*$ with $\theta_j\uparrow\theta^*$ and select a positive solution $u_j$ of $(P_{\theta_j,\tau})$ by $(0,\theta^*(\tau))\subset\mathcal E_\tau.$ Eventually $\theta_j\ge\theta^*/2>0.$ The preceding uniform a priori, boundary and global regularity results therefore imply
\begin{equation}\label{eq:extremal-sequence-estimates}
c_1d\le u_j\le c_2d,\qquad\|u_j\|_{C^{1,\alpha}(\overline\Omega)}\le C
\end{equation}
with constants independent of $j.$ By Corollary~\ref{cor:weighted-compactness}, after taking a subsequence, there exists $u_*\in C^1(\overline\Omega)$ such
that $u_j\to u_*$ in $C^1(\overline\Omega)$ and in $X_d$. The two-sided bound passes to the limit; in particular $u_*>0$ in $\Omega$ and $u_*=0$ on $\partial\Omega.$ The singular term also passes to the limit. Indeed,
 \eqref{eq:weighted-singular-continuity} gives
 $\|u_j^{-q}-u_*^{-q}\|_{Y_q}\to0$ and
 $\|u_j^{-q}\|_{Y_q}\le c_1^{-q}$. Consequently,
 \begin{align*}
 &\|\theta_ju_j^{-q}+u_j^r+\tau
       -(\theta^*u_*^{-q}+u_*^r+\tau)\|_{Y_q}\\
 &\quad\le |\theta_j-\theta^*|c_1^{-q}
       +\theta^*q c_1^{-q-1}\|u_j-u_*\|_d
       +r c_2^{r-1}D^{r+q}\|u_j-u_*\|_d
       \longrightarrow0 .
 \end{align*}
In particular, the right-hand sides converge locally uniformly: on every compact $K\Subset\Omega$, the weight $d^q$ is bounded below by a positive constant.
Since $u_j$ solves the corresponding equation, local viscosity stability implies $\mathscr A[u_*]=f_{\theta^*}(u_*)+\tau$. Equivalently, the same conclusion follows from the continuity of $\mathcal K$ proved above. Thus
 $\theta^*(\tau)\in\mathcal E_\tau.$\\
If $\theta>\theta^*(\tau)$ and there were a positive solution,
 then $\theta\in\mathcal E_\tau$, contradicting the definition
 of its supremum. Combining the steps proves the theorem.
\end{proof}
Our next aim is to establish the existence of a second
positive solution. As mentioned at the beginning of this
section, this will be accomplished by means of a degree
theoretic argument. Before computing the degree, we need
to show that the fixed points lying between strict lower
and upper barriers belong to the interior of the
corresponding order interval in $X_d$.

At this point, we emphasize that pointwise strict ordering
in $\Omega$ alone is not sufficient for our argument.
Indeed, two functions $v,w\in X_d$ may satisfy
$v<w$ in $\Omega$, while $\inf_{x\in\Omega}\frac{w(x)-v(x)}{d(x)}=0.$\\
 We establish the required separation by perturbing the
lower and upper barriers by a sufficiently small multiple
of a smooth positive function comparable to $d$.
This approach avoids subtracting two nonsmooth equations
and, in particular, avoids the introduction of a singular
zero-order coefficient of order $d^{-q-1}$ arising from
the linearization of the singular reaction term.

\begin{corollary}\label{cor:strict-barriers-below-extremal}
 Let $\mathcal E_\tau\ne\varnothing$ and $0<\theta<\theta^*(\tau)$.
 There exist strict barriers $l,U\in C^1(\overline\Omega)\cap X_d$
 and positive constants $c,C,\eta_l,\eta_U$ such that
 \begin{equation}\label{eq:strict-barriers-extremal-distance}
 cd\le l\le U/2,\qquad U\le Cd
 \end{equation}
 and
 \begin{equation}\label{eq:strict-barriers-extremal-lower}
 \mathscr A[l]\le f_\theta(l)+\tau-\eta_ld^{-q},
 \end{equation}
 \begin{equation}\label{eq:strict-barriers-extremal-upper}
 \mathscr A[U]\ge f_\theta(U)+\tau+\eta_Ud^{-q}.
 \end{equation}
 Moreover, $l$ can be chosen so that any positive solution
 $u$ of $(P_{\theta,\tau'})$, for any $\tau'\ge0$, satisfies
 \begin{equation}\label{eq:strict-barriers-universal-lower}
 u\ge2l.
 \end{equation}
\end{corollary}
\begin{proof}
 Choose $\mu\in(\theta,\theta^*(\tau))$ and take a solution
 $U$ of $(P_{\mu,\tau})$ from Theorem~\ref{thm:extremal-parameter}.
 Then \eqref{eq:strict-barriers-extremal-upper} follows from
 \eqref{eq:parameter-strict-supersolution}. By the global
 regularity theorem $U\in C^{1,\alpha}(\overline\Omega)$.
 Choose $l=\varepsilon\phi$ as in
 Lemma~\ref{lem:strict-positive-subsolution} with $\theta_0=\theta$,
 decreasing $\varepsilon$ to ensure $2l\le U$ and
 \eqref{eq:strict-barriers-universal-lower}.
 All the other assertions follow from the bounds in that lemma
 and Theorem~\ref{thm:boundary-behaviour}.
\end{proof}
Although strict weighted separation is usually established
by combining the strong maximum principle with the H\"{o}pf
boundary point lemma, this approach cannot be directly
employed in our setting. Indeed, the linearization of the
singular term leads to an unbounded zero-order coefficient
of order $d^{-q-1}$ near $\partial\Omega$. Moreover, deriving
an appropriate differential inequality for the difference
of two viscosity solutions requires additional justification.
To circumvent these difficulties, we employ a direct
perturbation argument using a smooth positive function
comparable to the distance function $d$.
\begin{lemma}\label{lem:strict-weighted-separation}
 Fix $\theta>0$ and $\tau\ge0$. Suppose $l,U\in C^1(\overline\Omega)
 \cap X_d$ satisfy $cd\le l\le U\le Cd$ and the strict
 inequalities \eqref{eq:strict-barriers-extremal-lower} and
 \eqref{eq:strict-barriers-extremal-upper}, with
 $\eta_l,\eta_U>0$.
 Let $u$ be any positive viscosity solution of $(P_{\theta,\tau})$
 with $l\le u\le U$ in $\Omega$. Then there exist constants
 $\kappa_0,\kappa_1>0$, independent of the particular ordered
 solution $u$, such that
 \begin{equation}\label{eq:strict-lower-separation}
 u-l\ge\kappa_0d\quad\text{in }\Omega,
 \end{equation}
 \begin{equation}\label{eq:strict-upper-separation}
 U-u\ge\kappa_1d\quad\text{in }\Omega.
 \end{equation}
 In particular,
 \begin{equation}\label{eq:strict-weighted-interior}
 u-l,\ U-u\in\operatorname{int}(X_d^+).
 \end{equation}
\end{lemma}
\begin{proof}
 Let $\phi$ be the $C^2(\overline\Omega)$ function constructed
 in Lemma~\ref{lem:strict-positive-subsolution}, so
 $c_\phi d\le\phi\le C_\phi d$ and $\phi=0$ on $\partial\Omega.$
 For $0<\varepsilon\le1$, we consider 
 \[l^\varepsilon=l+\varepsilon\phi,~~~ U^\varepsilon=U-\varepsilon\phi.\] It is important to notice that these are perturbations of the original barriers, we do not assume that they are still ordered relative to $u.$\\
Since $l,U$ have bounded gradients and $\phi\in C^2$, we claim that 
there exists a constant $C_A$ independent of $\varepsilon$ and $u$
 such that
 \begin{equation}\label{eq:separation-operator-perturbation}
 \left\{
 \begin{aligned}
 \mathscr A[l^\varepsilon]
 &\le f_\theta(l)+\tau-\eta_l d^{-q}+C_A\varepsilon,\\
 \mathscr A[U^\varepsilon]
 &\ge f_\theta(U)+\tau+\eta_U d^{-q}-C_A\varepsilon.
 \end{aligned}
 \right.
 \end{equation}
 We establish the second one, verification of firs inequality follows on the same line. Let a $C^2$ function $\psi$ touch $U^\varepsilon$ from below at an interior point $x$. Then $\psi+\varepsilon\phi$ touches $U$ from below at $x$.
Let $\psi\in C^2(\Omega)$ touch
$U^\varepsilon:=U-\varepsilon\phi$ from below at
$x\in\Omega$. Then $\psi+\varepsilon\phi$ touches
$U$ from below at $x$. Consequently, by the
supersolution inequality for $U$, we have
\begin{equation}\label{eq:upper-barrier-perturbed-test}
-F(D^2\psi+\varepsilon D^2\phi,
       D\psi+\varepsilon D\phi,U,x)+b(x)|D\psi+\varepsilon D\phi|^s\geq
f_\theta(U(x))+\tau+\eta_Ud(x)^{-q}.
\end{equation}
By the structural condition $(F1)$ and the identity
$U-U^\varepsilon=\varepsilon\phi$, we obtain
 \begin{equation}\label{eq:upper-barrier-F-perturbation}
\left\{
\begin{aligned}
&\big|F(D^2\psi+\varepsilon D^2\phi,D\psi+\varepsilon D\phi,U,x)-F(D^2\psi,D\psi,U^\varepsilon,x)\big|\\
&\leq\varepsilon\max\left\{
\left|\mathcal M^+_{\lambda,\Lambda}(D^2\phi)\right|,
\left|\mathcal M^-_{\lambda,\Lambda}(D^2\phi)\right|
\right\}+\gamma\varepsilon|D\phi|
+\gamma\varepsilon|\phi|\\
&\leq C\varepsilon\left(
\|D^2\phi\|_{L^\infty(\Omega)}
+\|D\phi\|_{L^\infty(\Omega)}
+\|\phi\|_{L^\infty(\Omega)}
\right)\\
&\quad\leq C_1\varepsilon,
\end{aligned}
\right.
\end{equation}
where $C_1>0$ is independent of $\varepsilon$, and $\psi$. Furthermore, by setting  $K:=\|DU\|_{L^\infty(\Omega)}
+\|D\phi\|_{L^\infty(\Omega)},$ we find 
\begin{equation}\label{eq:upper-barrier-gradient-perturbation}
\left\{
\begin{aligned}
b(x)\big|
|D\psi+\varepsilon D\phi|^s-|D\psi|^s
\big|&\leq
s\|b\|_{L^\infty(\Omega)}\max\{|D\psi+\varepsilon D\phi|,|D\psi|\}^{s-1}
\varepsilon|D\phi|\\
&\quad\leq
s\|b\|_{L^\infty(\Omega)}
K^{s-1}\|D\phi\|_{L^\infty(\Omega)}\varepsilon\\
&\quad\leq C_2\varepsilon,
\end{aligned}
\right.
\end{equation}
where $C_2>0$ is again independent of $\varepsilon$,
and $\psi.$ Therefore by \eqref{eq:upper-barrier-perturbed-test},
\eqref{eq:upper-barrier-F-perturbation} and
\eqref{eq:upper-barrier-gradient-perturbation}, we get
\begin{equation*}
\left\{
\begin{aligned}
-F(D^2\psi,D\psi,U^\varepsilon,x)
+b(x)|D\psi|^s&\geq
-F(D^2\psi+\varepsilon D^2\phi,
   D\psi+\varepsilon D\phi,U,x)\\
&\qquad
+b(x)|D\psi+\varepsilon D\phi|^s
-(C_1+C_2)\varepsilon\\
&\quad\geq
f_\theta(U(x))+\tau+\eta_Ud(x)^{-q}
-(C_1+C_2)\varepsilon.
\end{aligned}
\right.
\end{equation*}
Since $\psi$ is an arbitrary lower test function for
$U^\varepsilon$, setting $C_3:=C_1+C_2$, we find the second inequality holds. Taking the sum of these two bounds gives $C_A\varepsilon$.
Hence every lower test function for $U^\varepsilon$ satisfies the second inequality in \eqref{eq:separation-operator-perturbation}. For the first inequality, use upper test functions for $l^\varepsilon$ and subtract $\varepsilon\phi$ to get upper test functions for $l$.\\
Our next aim is to show that there exists a sufficiently small
$\varepsilon>0$, independent of the particular ordered
solution $u$, such that $u\leq U^\varepsilon:=U-\varepsilon\phi
\quad\text{in }\Omega.$ It is also important to notice
\begin{equation}\label{eq:perturbed-upper-positivity}
U^\varepsilon\geq\frac{c}{2}d>0
\quad\text{in }\Omega,
\end{equation}
provided $0<\varepsilon\leq
\min\left\{1,\frac{c}{2C_\phi}\right\}.$  Also $U^{\epsilon}=0$ on $\partial\Omega.$\\
We now claim that $u\leq U^\varepsilon$ throughout
$\Omega$ for all sufficiently small $\varepsilon>0.$
Suppose, by contradiction, that the set
\[
G_\varepsilon^+:=\{x\in\Omega:u(x)>U^\varepsilon(x)\}\]
is nonempty. By the definition of $G_\varepsilon^+$ and the original
ordering $u\leq U$ in $\Omega,$ we have $U-\varepsilon\phi=U^\varepsilon<u\leq U$
in $G_\varepsilon^+.$ Moreover by using $\phi\leq C_\phi d$ we can rewrite the above inequality as follows
\begin{equation}\label{eq:upper-separation-violation-bound}
0\leq U-u<\varepsilon\phi
\leq\varepsilon C_\phi d
\quad\text{in }G_\varepsilon^+.
\end{equation}
By using the second equation in \eqref{eq:separation-operator-perturbation} we claim that
\[ \mathscr A[U^\varepsilon]\ge f_\theta(u(x))+\tau+\frac{\eta_U}{2} d^{-q}~~\text{in}~~G^{+}_{\epsilon}.\]
Having assumed that the claim is proved we can use $\mathscr A[u]= f_\theta(u(x))+\tau$ in $G^{+}_{\epsilon}$ and $u=U^{\epsilon}$ on $\partial G^{+}_{\epsilon}.$ Applying the comparison principle for locally continuous prescribed sources, established previously, we conclude
that
\[u\leq U^\varepsilon\quad\text{in }G_\varepsilon^+.\]
This contradicts the definition of $G_\varepsilon^+.$\\
In order to prove claim we need to calculate the difference $f_{\theta}(U)-f_{\theta}(u)$ and find the lower bound. Let us start by observing that $U\geq u$ so we have 
\begin{equation}\label{eq:upper-separation-reaction-difference}
\begin{aligned}
f_\theta(U)-f_\theta(u)
&=\theta(U^{-q}-u^{-q})+(U^r-u^r)\\
&\geq\theta(U^{-q}-u^{-q}).
\end{aligned}
\end{equation}
By using the Mean value theorem, for $U(x)>u(x)$ we find 
\begin{equation}\label{eq:upper-separation-singular-difference}
\theta(U^{-q}-u^{-q})
\geq
-q\theta c^{-q-1}d^{-q-1}(U-u)
\quad\text{in }G_\varepsilon^+.
\end{equation}
It is also clear that same inequality continue to hold on $u(x)=U(x).$ Finally by using $U(x)-u(x)\geq C_{\phi}\varepsilon d$ setting $L=q\theta c^{-q-1}C_\phi$ we get
\begin{equation}\label{eq:upper-separation-reaction-estimate}
f_\theta(U)\geq f_\theta(u)-L\varepsilon d^{-q}
\quad\text{in }G_\varepsilon^+.
\end{equation}
Using \eqref{eq:upper-separation-reaction-estimate} in the second inequality of \eqref{eq:separation-operator-perturbation} we get
\begin{equation}\label{eq:upper-separation-prescribed-inequality}
\mathscr A[U^\varepsilon]
\geq f_\theta(u)+\tau+
\big[\eta_U-(L+C_AD^q)\varepsilon\big]d^{-q}
\quad\text{in }G_\varepsilon^+.
\end{equation}
Finally by decreasing $\varepsilon$ if necessary such that 
\begin{equation}\label{eq:upper-separation-epsilon-choice}
(L+C_AD^q)\varepsilon\leq\frac{\eta_U}{2},
\end{equation}
we get claim. In order the establish the positive lower bound. Let us 
rearrange this inequality and using the lower bound
$\phi\geq c_\phi d$, we arrive at
\[
U-u\geq\varepsilon\phi
\geq\varepsilon c_\phi d
\quad\text{in }\Omega.
\]
Finally, observe that all the restrictions imposed on
$\varepsilon$ are satisfied by choosing
\[
\varepsilon=
\min\left\{
1,\,
\frac{c}{2C_\phi},\,
\frac{\eta_U}{2(L+C_AD^q)}
\right\}.
\]
This choice depends only on the fixed upper barrier,
the structural constants, the common distance bounds
and the strictness margin $\eta_U$, and not on the
particular ordered solution $u$. Therefore, setting $\kappa_U:=\varepsilon c_\phi>0$,
we obtain
\[U-u\geq\kappa_Ud\quad\text{in }\Omega.\]
This proves \eqref{eq:strict-upper-separation}. Proof of the other case is similar so we omit it.
\end{proof}
\subsection{The Leray--Schauder degree argument}
\label{sec:degree-argument}
\label{sec:sp-multiplicity}
We are now in a position to establish multiplicity. The strict weighted separation obtained in Lemma~\ref{lem:strict-weighted-separation} allows
us to compute the Leray--Schauder degree on an open order interval, while the uniform a priori estimates ensure that the associated homotopy
has no fixed points on the boundary of a sufficiently large ball in $X_d.$ More precisely, we show that the degree is equal to one on the open order interval and vanishes on the larger ball. The additivity property of the
degree then yields a second positive solution
outside the closure of the order interval. For the relevant properties of the Leray--Schauder degree, we refer to \cite{amann1976fixed,ambrosetti2011introduction}.
\begin{theorem}\label{thm:singular-multiplicity}
Under the preceding hypotheses, let $\tau\ge0$ be fixed and
suppose that $\mathcal E_\tau\ne\varnothing$. For every
$0<\theta<\theta^*(\tau)$, problem $(P_{\theta,\tau})$
admits at least two distinct positive viscosity solutions.
\end{theorem}
\begin{proof}
Fix $0<\theta<\theta^*(\tau)$ and choose the strict
lower and upper barriers $l$ and $U$ as in
Corollary~\ref{cor:strict-barriers-below-extremal}.
In particular, we have  $cd\leq l\leq U/2,~~ U\leq Cd$ in $\Omega$ and $l$ and $U$ satisfy the strict subsolution and
supersolution inequalities, respectively. We employ the Leray--Schauder degree in the Banach space $X_d.$ We define a family of  one sided truncation operator as follows. For $a\geq0,$ we define
\begin{equation}\label{eq:degree-homotopy-operator}
T_a(v):=\mathcal K\big(f_\theta(Q(v))+\tau+a\big),
\end{equation}
where $v\in X_d$ and $Q(v)(x):=\max\{l(x),v(x)\}.$ It is easy to see that this operator is well defined. In fact for $v\in X_{d}$ we have 
$|v(x)|\leq Ld(x)$ for $x\in \Omega,$ consequently
\begin{equation*}
\left\{
\begin{aligned}
&c d(x)\leq Q(v(x))\leq M_{L} d(x)~~\text{in}~~\Omega\\
&\text{and}\\
& d^{q}[f_{\theta}(Q(v(x))+\tau+a)\leq \theta c^{-q}+M_{L}^{r}D^{r+q}+(\tau+a)D^{q},]
\end{aligned}
\right.
\end{equation*}
where $D=\|d\|_{L^{\infty}(\Omega)},$ $M_{L}=\{\|l\|_{d}, L\}.$ Thus, $f_\theta(Q(v))+\tau+a\in Y_q^+$ and in view of the definition of $\mathcal K$ $T_{a}$ is well defined. Moreover, 
\begin{align*}
\|f_\theta(Q(v_1))+\tau+a_1
   -f_\theta(Q(v_2))-\tau-a_2\|_{Y_q}&\leq
C_L\|Q(v_1)-Q(v_2)\|_d
+D^q|a_1-a_2|\\
&\leq
C_L\|v_1-v_2\|_d+D^q|a_1-a_2|.
\end{align*}
Consequently, the map $(a,v)\longmapsto f_\theta(Q(v))+\tau+a$ is continuous from $[0,\infty)\times X_d$ into
$Y_q^+$ and maps bounded sets into bounded sets. Therefore by Corollary~\ref{cor:compact-solution-operator},
the prescribed-source solution operator $\mathcal K$
is continuous and compact on bounded subsets of
$Y_q^+$. Therefore, the map
\[
(a,v)\longmapsto T_a(v)
\]
is jointly continuous and maps bounded subsets of
$[0,\infty)\times X_d$ into relatively compact
subsets of $X_d.$ Let $a\geq0$ and suppose the $u=T_a(u).$ By \eqref{eq:degree-homotopy-operator} and the definition of $\mathcal K,$ we have
\[
\begin{cases}
\mathscr A[u]=f_\theta(Q(u))+\tau+a
&\text{in }\Omega,\\
u=0&\text{on }\partial\Omega.
\end{cases}
\]
Using the comparison principle we get $u\geq l.$ Consequently, $u$ is a solution of $(P_{\theta,\tau+a}).$ Conversely, if $u$ is a positive solution of $(P_{\theta, \tau+a})$ so in view of Theorem~\ref{thm:boundary-behaviour} we get $u\in X_{d}.$ Moreover, by the universal lower barrier property
\eqref{eq:strict-barriers-universal-lower},
we have $u\geq2l$ in $\Omega.$ In particular,
$Q(u)=u$. Therefore, uniqueness for the
prescribed-source problem gives $u=\mathcal K(f_\theta(u)+\tau+a)=T_a(u).$
Let us consider the following open set of $X_{d}$
\begin{equation}\label{eq:degree-open-order-interval}
\mathcal O:=
\left\{
v\in X_d:
\inf_{x\in\Omega}\frac{v(x)-l(x)}{d(x)}>0,\quad
\inf_{x\in\Omega}\frac{U(x)-v(x)}{d(x)}>0
\right\}.
\end{equation}
It is easy to verify that $\mathcal O$ is nonempty. In particular $v_{0}=\frac{l+U}{2}\in \mathcal O.$ Furthermore, it is also clear $l\leq v\leq U$ in $\Omega$ for every $v\in\overline{\mathcal O}.$ Thus, for $v\in \overline{\mathcal O}$ we find 
\begin{equation}\label{equivalence}
 S(v)=T_{0}(v), 
\end{equation}
where $S$ is defined by \eqref{eq:double-clamped-operator}. As we have already seen that every fixed point $u$ of $S$ is a positive solution of $(P_{\theta,\tau})$ satisfying $l\leq u\leq U$ in $\Omega.$ Moreover, by Lemma~\ref{lem:strict-weighted-separation}, $u\in\mathcal O.$ Thus, every fixed point of $T_{0}=S$ belongs to $\mathcal O.$ As a result we have
\begin{equation}\label{eq11}
 S(v)=T_{0}(v)\not=v~~~\forall~~~v\in\partial\mathcal O. 
\end{equation}
By using the boundedness of $\mathcal O,$  we find $\overline{\mathcal O}\subset B_{R},$ provided $R>\max\{\|U\|_{d},\sup_{v\in X_{d}}\|S(v)\|_{d}\}.$ Consider the Homotopy $H:[0,1]\times\overline{B}_{R}\rightarrow X_{d}$ defined by 
\[H(t,v)=tS(v).\]
Moreover, we can also show that $v\not=tS(v)$ for all $v\in\partial B_{R}$ and $t\in [0,1].$ Thus, 
\begin{align*}
\deg(I-S,B_R,0)
=\deg(I-H(1,\cdot),B_R,0)
&=\deg(I-H(0,\cdot),B_R,0)\\
&=\deg(I,B_R,0)=1,
\end{align*}
where we have used the homotopy invariance and normalization
properties of the Leray--Schauder degree. Furthermore, as all the fixed points of $S$ in $B_{R}$ lies in $\mathcal O,$ so by excision properties of the degree we have 
\begin{equation}\label{excision}
\deg(I-T_{0},\mathcal O,0) =\deg(I-S,\mathcal O,0)
=\deg(I-S,B_R,0)=1.   
\end{equation}
Now we compute the degree of the family of operators $\{T_{a}\}$ to show the existence of multiple solution. We start by observing that every fixed point of $T_{a}$ is a solution of $(P_{\theta,~\tau+a}).$ Thus, by 
Theorem~\ref{thm:uniform-apriori} we get
\begin{equation}\label{eq:degree-homotopy-apriori}
\|u\|_{L^\infty(\Omega)}
+\theta+\tau+a\leq M,
\end{equation}
where $M>0$ is independent of the particular solution $u$ and the parameter $a.$ Therefore, we can find a large value of $a_{0}$ so that $T_{a_{0}}$ does not have a fixed point in $X_{d}.$ Moreover, as $\theta>0$ is fixed, so by
Theorem~\ref{thm:boundary-behaviour}, there exists a constant $C_*>0$, independent of $u$ and $a\in[0,a_0]$, such that every fixed point
$u$ of $T_a$ satisfies $0<u(x)\leq C_*d(x)$ in $\Omega,$ that is $\|u\|_{d}\leq C_{*}.$ Now, let us consider the ball $B_{L}\subset X_{d}$ with $\max\{C_{*},\|U\|_{d}\}<L.$ Thus we find $\overline{\mathcal O}\subset B_{L}$ and $v\not=T_{a}(v)$ for all $v\in \partial B_{L}$ and $0\leq a\leq a_{0}.$ Thus if we define $K:[0,a_{0}]\times \overline{B}_{L}\to X_{d}$ by 
\[ K(a,v)=T_{a}(v)\]
is continuous and compact. Also as $T_{a_{0}}$ has no fixed point in $X_{d}$ so by homotopy invariance of degree we get
\begin{equation}\label{eq:degree-outer}
\deg(I-T_0,B_L,0)=\deg(I-T_{a_0},B_L,0)=0.
\end{equation}
 Furthermore, by \eqref{excision}, we have
\[
\deg(I-T_0,\mathcal O,0)=1\neq0.
\]
Consequently, there exists a fixed point $u_1\in\mathcal O$ of $T_0.$ Moreover, $u_1$ is a positive solution of $(P_{\theta,\tau}).$ In order to show the existence of second fixed point of $T_{0}.$ From our above computation we know that $I-T_{0}$ has no zero on $\partial\mathcal O\cup\partial B_{L}.$ By the additivity property of the Leray--Schauder
degree, we obtain
\begin{align*}
\deg(I-T_0,B_L,0)
&=\deg(I-T_0,\mathcal O,0)+\deg(I-T_0,B_L\setminus\overline{\mathcal O},0).
\end{align*}
Combining \eqref{excision} and \eqref{eq:degree-outer}, we deduce that
\begin{align*}
\deg(I-T_0,B_L\setminus\overline{\mathcal O},0)=-1.
\end{align*}
Thus there exists a fixed point of $T_{0}$ in $u_2\in B_L\setminus\overline{\mathcal O},$ which in turn the solution of $(P_{\theta,\tau}).$ Thus we find two positive solutions $(P_{\theta,\tau})$ for all $0<\theta<\theta^{*}(\tau).$
\end{proof}
\begin{proof}[Proof of Theorem~\ref{thm:sp-main-threshold}]
Taking $\tau=0$ in Corollary~\ref{cor:small-parameter-existence},
we obtain $\mathcal E_0\ne\varnothing$. Consequently, Theorem~\ref{thm:extremal-parameter} yields an extremal parameter
$\theta^*=\theta^*(0)\in(0,\infty)$ such that \eqref{eq:sp-problem} admits at least one positive solution for $\theta=\theta^*$ and no positive
solution for $\theta>\theta^*$. Finally, Theorem~\ref{thm:singular-multiplicity},
applied with $\tau=0$, guarantees the existence of at least two distinct positive solutions for every $0<\theta<\theta^*$. This completes the proof.
\end{proof}
\section{Appendix}
The following lemma is a standard difference result
for viscosity solutions, which can be established
using the doubling-of-variables technique.
We shall use this result in the proof of the
half-space monotonicity theorem. In view of
Lemma \ref{lem:gradient-estimate}, the solutions
under consideration and their gradients are
uniformly bounded. This allows us to truncate
the superlinear Hamiltonian and apply
Proposition 2.1 of \cite{DaLioSirakov2007}.
For completeness, we provide the details below.

\begin{lemma}\label{lem:difference-viscosity}
Let the assumptions of Theorem \ref{thm:half-space-monotonicity} hold. Let $\mathcal{D}\subseteq\mathbb R^N$ be a domain, $u_{i}\in C(\overline{\mathcal{D}})\cap C^{1}(\mathcal{D})$ be bounded nonnegative viscosity solutions of
\begin{equation}
\label{eq:difference-original-equation}
-G(D^2u)+b_0|Du|^s=u^r
\quad\text{in }\mathcal{D}.
\end{equation}
Assume further that there exist constants $M,K>0$ such that
$\|u_i\|_{L^\infty(\mathcal{D})}\leq M$ $\|Du_i\|_{L^\infty(\mathcal{D})}\leq K.$ Then the function $w:=u_2-u_1$ satisfies
\begin{equation}
\label{eq:difference-pucci-inequality}
\mathcal M^-_{\lambda,\Lambda}(D^2w)
-B_0|Dw|+c(x)w\leq 0
\quad\text{in }\mathcal{D}
\end{equation}
in the viscosity sense, where $B_0:=b_0sK^{s-1}$ and
\begin{equation}
\label{eq:difference-zero-order-coefficient}
c(x):=r\int_0^1\big((1-t)u_1(x)+tu_2(x)\big)^{r-1}dt.
\end{equation}
In particular, $c\in C(\mathcal{D})$ and $0\leq c(x)\leq rM^{r-1}=:C_0$ in $\mathcal{D}.$
\end{lemma}

\begin{proof}
The proof is based on Proposition 2.1 of
\cite{DaLioSirakov2007}. Let us consider  
\[
H_K(p):=b_0\min\{|p|^s,K^s\},\qquad p\in\mathbb R^N.
\]
Observe that this function is globally Lipschitz continuous. It is also easy to verify that both $u_{i}$ satisfies 
\begin{equation}
\label{eq:truncated-difference-equation}
G(D^2u)-H_K(Du)+(u^+)^r=0\quad\text{in }\mathcal D,
\end{equation}
in the viscosity sense. Furthermore, the operator $F_{k}(D^{2}u,Du,u,x)=G(D^2u)-H_K(Du)+(u^+)^r$ satisfies $(H1)-(H2)$ of \cite{DaLioSirakov2007}. Therefore, by Proposition 2.1 of
\cite{DaLioSirakov2007}, together with the
ellipticity and gradient Lipschitz bounds
established in Step 3, the function
$w=u_2-u_1$ satisfies
\begin{equation}
\label{eq:difference-local-inequality}
\mathcal M^-_{\lambda,\Lambda}(D^2w)
-B_0|Dw|+\widetilde c(x)w\leq0
\quad\text{in }B_\rho(x_0)
\end{equation}
in the viscosity sense, where the zero-order
coefficient, as given in the proof of that
proposition, is
\[
\widetilde c(x):=
\begin{cases}
\displaystyle
\frac{u_2(x)^r-u_1(x)^r}
{u_2(x)-u_1(x)},
&\text{if }u_2(x)\neq u_1(x),\\[3mm]
0,
&\text{if }u_2(x)=u_1(x).
\end{cases}
\]
Here, we have used the fact that the zero-order
dependence of $\mathcal F_K$ is separated
from its Hessian and gradient dependence.

By the fundamental theorem of calculus,
\begin{align*}
u_2(x)^r-u_1(x)^r
&=
\int_0^1\frac{d}{dt}
\big((1-t)u_1(x)+tu_2(x)\big)^r\,dt\\
&=
r(u_2(x)-u_1(x))
\int_0^1
\big((1-t)u_1(x)+tu_2(x)\big)^{r-1}\,dt.
\end{align*}
Thus, by setting
\[
c(x):=
r\int_0^1
\big((1-t)u_1(x)+tu_2(x)\big)^{r-1}\,dt,
\]
we have $\widetilde c(x)w(x)=c(x)w(x)=u_2(x)^r-u_1(x)^r$ for every $x\in\mathcal D.$ Notice that although $\widetilde c$ and $c$ may differ at points where $u_1=u_2$, their products with $w$ coincide everywhere. Consequently,
\eqref{eq:difference-local-inequality} becomes
\[
\mathcal M^-_{\lambda,\Lambda}(D^2w)
-B_0|Dw|+c(x)w\leq0
\quad\text{in }B_\rho(x_0)
\]
in the viscosity sense. Since $x_0\in\mathcal D$ is arbitrary and
the viscosity inequality is a local property,
we conclude that
\[
\mathcal M^-_{\lambda,\Lambda}(D^2w)
-B_0|Dw|+c(x)w\leq0
\quad\text{in }\mathcal D
\]
in the viscosity sense. Finally, since $u_1,u_2$ are continuous and
$0\leq u_i\leq M$ in $\mathcal D$, $i=1,2$,
it follows directly from
\eqref{eq:difference-zero-order-coefficient} that
$c\in C(\mathcal D)$ and
$0\leq c(x)\leq rM^{r-1}=:C_0$ in $\mathcal D.$
\end{proof}

\section{Acknowledgement}
Dr. Ram Baran Verma is supported by National Board of Higher Mathematics grant no. 02011/36/\\2025/NBHM/RP/9466 and Anusandhan National Research Foundation-ANRF/ARGM/2025/002357/\\MTR. 
\subsection*{Data Availability}
This study does not use any generated data. All results are obtained through mathematical analysis. 
\subsection*{Conflict of Interest}
The authors declare that they have no conflict of interest.
\bibliographystyle{plain}
\bibliography{ref}
\end{document}